\pdfoutput=1
\PassOptionsToPackage{usenames,dvipsnames,table}{xcolor}
\ifdefined\journalversion
	\documentclass[review,hidelinks,onefignum,onetabnum]{siamart250211}
\else
	\documentclass[10pt]{article}
\fi

\makeatletter

	\PassOptionsToPackage{nameinlink,capitalize}{cleveref}
	\PassOptionsToPackage{noend}{algpseudocode}
	\PassOptionsToPackage{table}{xcolor}

	\usepackage{booktabs}
	\usepackage{colortbl}
	\usepackage{pifont}
	\usepackage[normalem]{ulem}%
	\usepackage[%
		arxiv,
		noload={txfonts},
		alglinenumber,
		eqreset=section,
		thmreset=section,
	]{myPreamble}
	\newif\ifarxiv
	\ifarticle\arxivtrue\fi
	\ifarxiv
		\renewcommand{\includetikz}[2][]{\includegraphics[#1]{Pics/Tikz/#2.pdf}}%
	\fi

	\allowdisplaybreaks
	\newcommand{\algnamefont}{\sffamily} %
	\newcommand{\BRFname}{{\algnamefont BRF}}%
	\newcommand{\BRRname}{{\algnamefont BR\textsuperscript{2}}}%
	\newcommand{\FastBRRname}{{\algnamefont FastBR\textsuperscript{2}}}%
	\newcommand{\BRF}{\texorpdfstring{\protect\hyperref[Alg:Rosen]{\BRFname}}{BRF}}%
	\newcommand{\BRR}{\texorpdfstring{\protect\hyperref[Alg:Korp]{\BRRname}}{BR2}}%
	\newcommand{\FastBRR}{\texorpdfstring{\protect\hyperref[Alg:Korp:LS:K]{\FastBRRname}}{FastBR2}}%
	\newcommand{\refBRF}{\BRF\@ifstar{}{\ (\cref{Alg:Rosen})}}%
	\newcommand{\refBRR}{\BRR\@ifstar{}{\ (\cref{Alg:Korp})}}%
	\newcommand{\refFastBRR}{\FastBRR\@ifstar{}{\ (\cref{Alg:Korp:LS:K})}}%
	\newcommand{\AlgBRF}{\cref{Alg:Rosen} (\BRF)}%
	\newcommand{\AlgBRR}{\cref{Alg:Korp} (\BRR)}%
	\newcommand{\AlgFastBRR}{\cref{Alg:Korp:LS:K} (\FastBRR)}%
	\ifsiam
		
	\else
		
	\fi

	\let\@proofsection\subsection\relax
	\ifsiam
		\renewcommand{\proofitemizelabeli}{}
	\fi

	\ifarxiv\else
		\let\thedummythm\thetheorem
		\Crefname{assumption}{Assumption}{Assumptions}
		\setlist*[proofitemize,1]{itemindent=\parindent}
	\fi

	\crefname{figure}{Figure}{Figures}
	\crefname{ALG@line}{step}{steps}
	\AtBeginEnvironment{proof}{%
		\crefname{lemma}{Lem.}{Lems.}%
		\crefname{theorem}{Thm.}{Thms.}%
		\crefname{proposition}{Prop.}{Props.}%
		\crefname{corollary}{Cor.}{Cors.}%
		\crefname{remark}{Rem.}{Rems.}%
		\crefname{example}{Ex.}{Exs.}%
		\crefname{assumption}{Assum.}{Assums.}%
		\crefname{enumeratassi}{Assum.}{Assums.}%
	}
	\counterwithout{algorithm}{section}%
	\renewcommand{\thealgorithm}{\Roman{algorithm}}

	\newcommand{\claimscounter}{\thedummythm}
	\newlist{claims}{enumerate}{1}
	\setlist[claims,1]{
		label={\it Claim \claimscounter.\oldstylenums{\arabic*}:},
		ref={\claimscounter.\oldstylenums{\arabic*}},
		itemindent=\widthof{\it \claimscounter.Claim \oldstylenums{3}: },
		partopsep=0pt,
		parsep=0pt,
		itemsep=3pt,
		leftmargin=*,
	}
	\Crefname{claimsi}{Claim}{Claims}

	\newlist{conditions}{enumerate}{1}
	\setlist[conditions,1]{
		label={\it Condition \oldstylenums{\arabic*}.},
		ref={\oldstylenums{\arabic*}},
		partopsep=0pt,
		parsep=0pt,
		itemsep=3pt,
		leftmargin=*,
	}
	\crefname{conditionsi}{condition}{conditions}

	\renewcommand{\S}{\mathcal S} %
	\newcommand{\D}{\mathcal D} %
	\DeclareMathOperator{\Jac}{Jac}%

	\newcommand{\defineSubSupVariable}[2]{%
		\@namedef{#1}{%
			\@ifnextchar_{%
				\@nameuse{#1@sub}%
			}{%
				\@ifnextchar^{%
					\@nameuse{#1@sup}%
				}{%
					\text{\blue\huge{\ensuremath{#2}}}%
				}%
			}%
		}%
		\expandafter\def\csname #1@sub\endcsname_##1{#2^{(##1)}}%
		\expandafter\def\csname #1@sup\endcsname^##1{#2^{(##1)}}%
	}%

	\newcommand{\defineStarVariable}[2]{%
		\@namedef{#1}{\@ifstar{\@nameuse{@@#1}}{\@nameuse{@#1}}}%
		\@namedef{@#1}{\@ifnextchar_{\@nameuse{@#1@subscript}}{#2_k}}%
		\@namedef{@@#1}{\@ifnextchar_{\@nameuse{@@#1@subscript}}{#2_{k+1}}}%
		\expandafter\def\csname @#1@subscript\endcsname_##1{#2_{k,##1}}%
		\expandafter\def\csname @@#1@subscript\endcsname_##1{#2_{k+1,##1}}%
	}%

\newcommand{\Ftwo}{\mathcal F}
\newcommand{\Ftwoval}[2]{\Ftwo\!(#1,#2)}
\newcommand{\Fdiag}{F}
\newcommand{\Fval}[1]{\Fdiag\!(#1)}
\newcommand{\Top}{T}

\newcommand{\Ttwoval}[1]{\Top_{#1}}

\newcommand{\Res}{R}
\newcommand{\Resbar}{\tilde\Res}

\NewDocumentCommand{\Resval}{O{\xk,\bxk}}{\Res(#1)}
\NewDocumentCommand{\Resbarval}{O{}}{\Resbar^k}

\newcommand{\enlarge}[2]{#1^{#2}}

\newcommand{\X}{X}

\newcommand{\without}[2]{%
  {\mathchoice
    {\mbox{$#1_{\smallsetminus #2}$}}   %
    {\mbox{$#1_{\smallsetminus #2}$}}   %
    {\mbox{$#1_{\smallsetminus #2}$}}   %
    {\mbox{$#1_{\smallsetminus #2}$}}   %
  }%
}
	\NewDocumentCommand{\newkvar}{smm}{%
		\IfBooleanTF{#1}{%
			\NewDocumentCommand{#2}{s t' t' e{_^}}{%
				#3%
				\IfBooleanTF{##1}{^{k+1}}{%
					\IfBooleanF{##2}{%
						\IfValueF{##5}{^{k}}%
					}%
				}%
				\IfBooleanT{##2}{%
					\IfBooleanTF{##3}{^{k-2}}{^{k-1}}%
				}%
				\IfValueT{##4}{_{##4}}%
				\IfValueT{##5}{^{##5}}%
			}%
		}{%
			\NewDocumentCommand{#2}{s t' t' e{_^}}{%
				#3%
				\IfBooleanTF{##1}{_{k+1}}{%
					\IfBooleanF{##2}{%
						\IfValueF{##4}{_{k}}%
					}%
				}%
				\IfBooleanT{##2}{%
					\IfBooleanTF{##3}{_{k-2}}{_{k-1}}%
				}%
				\IfValueT{##4}{_{##4}}%
				\IfValueT{##5}{^{##5}}%
			}%
		}%
	}
	\newkvar{\Ak}{A}
	\newkvar{\Bk}{B}
	\newkvar{\Ck}{C}
	\newkvar{\Dk}{D}
	\newkvar{\ak}{\alpha}
	\newkvar{\bk}{\beta}
	\newkvar{\delk}{\delta}
	\newkvar*{\epsk}{\xi}
	\newkvar{\gamk}{\gamma}
	\newkvar{\Hk}{H}
	\newkvar{\lamk}{{\lambda}}
	\newkvar{\lk}{\ell}
	\newkvar{\Lk}{L}
	\newkvar{\muk}{\varepsilon}
	\newkvar{\Pk}{P}
	\newkvar{\pik}{\pi}
	\newkvar*{\rhok}{\rho}
	\newkvar{\thetk}{\vartheta}
	\newkvar{\tk}{t}
	\newkvar*{\vk}{v}
	\newkvar*{\xk}{x}
	\newkvar*{\bxk}{\bar x}
	\newkvar*{\bvk}{\bar v}
	\newkvar*{\zk}{z}
	\newkvar{\alphk}{\alpha}
	\newkvar{\betk}{\beta}
	\newkvar{\Vk}{V}
	\newkvar{\Uk}{\mathcal U}
	\newkvar*{\uk}{u}
	\newkvar*{\yk}{y}
	\newkvar*{\byk}{\bar y}

	\newkvar*{\wk}{w}
	\newkvar*{\bwk}{\bar w}

\pgfplotsset{compat=1.18}
\usepgfplotslibrary{fillbetween}
\usetikzlibrary{patterns}

\usepackage{mdframed}

	\usepackage{marginnote}
	\usepackage{pifont}
	\AtEndPreamble{
		\ifshownotes
			\usepackage{mparhack}%
		\fi
	}

	\newcommand{\xmark}{{\color{Red}\ding{55}}}%
	
	\newcommand{\red}{\disablecolorlinks\color{red}}
	\newcommand{\blue}{\disablecolorlinks\color{blue}}

	\newif\ifshowchanges\showchangestrue

	\newif\ifshowold\showoldtrue
	
	\newcommand{\gray}{\disablecolorlinks\color{gray!50}}
	\newif\ifcolorarxref\colorarxreffalse%
	\newcommand{\arxcolor}{\ifcolorarxref\disablecolorlinks\color{Violet}\fi}
	\DeclareRobustCommand{\arxref}[1]{{\arxcolor\ifarxiv\cref{#1}\else\cref*{ax-#1} of \cite{latafat2026correcting}\fi}}

	\colorlet{TTcolor}{MidnightBlue}
	\colorlet{PLcolor}{Orange}
	\colorlet{ABcolor}{Brown}

	\newif\ifshownotes\shownotestrue

	\NewDocumentCommand{\note}{d<> m}{{\IfValueTF{#1}{\color{#1color}}{\color{red}}\sf\textbf{[}#2\textbf{]}}}

	\renewcommand*{\marginfont}{\sf\tiny}
	\def\thissidenotecolor{\red}
	\newif\ifsidenoteright\sidenoterightfalse
	\NewDocumentCommand{\sidenote}{s o d<> m O{1.5cm}}{{%
		\ifshownotes
			\ifsidenoteright
				\reversemarginpar
				\global\sidenoterightfalse
				\def\thissymbol{\blacktriangleright}%
			\else
				\global\sidenoterighttrue
				\def\thissymbol{\blacktriangleleft}%
			\fi
			\IfValueF{#2}{\unskip}%
			\IfValueT{#3}{%
				\def\thissidenotecolor{\color{#3color}}%
				\def\thissymbol{\@nameuse{#3symbol}}%
			}%
			{\thissidenotecolor\IfValueT{#2}{#2}\rlap{\(^{\thissymbol}\)}}%
			\marginnote{\thissidenotecolor%
				\hspace*{0pt}{\llap{\(^{\thissymbol}\)}}%
				\IfBooleanT{#1}{\smash}{\IfBooleanT{#1}{\rotatebox{90}}{%
					\parbox[t]{#5}{%
						\marginfont\raggedright#4%
					}%
				}}%
			}%
		\else
			\IfValueTF{#2}{#2}{\ignorespaces}%
		\fi
	}}

	\newcommand{\ITEM}{\@ifnextchar\item{}{\item}}
	\patchcmd{\enit@setresumekeys}{\def}{\gdef}{}{}
	\patchcmd{\enit@setresumekeys}{\def}{\gdef}{}{}

	\newlist{todolist}{enumerate}{2}
	\setlist[todolist]{%
		label=\xmark\thesection(\alph*),
		ref=\thesection(\alph*),
		resume,
		leftmargin=!,
		itemsep=0pt,
		parsep=0pt,
		partopsep=0pt,
	}
	\preto\chapter{\restartlist{todolist}}
	\preto\section{\restartlist{todolist}}
	\Crefname{todolisti}{{\sc todo}}{{\sc todo}}
	\crefname{todolisti}{{\sc todo}}{{\sc todo}}

	\newif\ifshowDiscussions\showDiscussionstrue
	\newif\ifshowResolvedDiscussions\showResolvedDiscussionstrue

	\newcommand{\disablecolorlinks}{\def\HyColor@UseColor##1{}}

	\NewDocumentCommand{\TT}{g}{\IfNoValueTF{#1}{\color{TTcolor}\item[\tt TT:]}{{\disablecolorlinks\color{blue}TT: #1}}}%
	\NewDocumentEnvironment{discussion}{s +b}{%
		\ifshowDiscussions
			\IfBooleanTF{#1}{%
				\ifshowResolvedDiscussions
					\tiny\rm
					\hspace*{0pt}\hfill
					\color{ForestGreen}\llap{\checkmark}%
					\fcolorbox{ForestGreen}{white}{%
						\begin{minipage}[t]{0.7\linewidth}
							\begin{itemize}
							#2
							\end{itemize}
						\end{minipage}
					}%
				\else
					\ignorespacesafterend
				\fi
			}{%
				\tiny\rm
				\hspace*{0pt}\hfill
				\color{Red}%
				\fcolorbox{Red}{white}{%
					\begin{minipage}[t]{0.7\linewidth}
						\begin{itemize}
						#2
						\end{itemize}
					\end{minipage}
				}%
				\rlap{<<<<<<<<<<<<<<<<<<}%
			}%
		\fi
	}{}%

\makeatother

	\makeatletter
	\def\XR@@dURL#1#2#3#4#5\\{%
		\if\relax\detokenize{#4}\relax
			\unexpanded{{#1}{#2}}%
		\else
			\unexpanded{{#1}{#2}{#3}{#4}}{\XR@URL}%
		\fi
	}%
	\makeatother

\AtBeginDocument{%
	\let\origincludegraphics\includegraphics
	\renewcommand{\includegraphics}[2][]{%
		\IfFileExists{#2}{\origincludegraphics[#1]{#2}}{%
			\PackageWarning{Preamble}{Missing figure file #2, using placeholder}%
			\fbox{\parbox[c][4cm][c]{\dimexpr\linewidth-2\fboxsep-2\fboxrule}{\centering Missing figure: \texttt{\detokenize{#2}}}}}}%
}

\newif\ifarxiv
\ifdefined\journalversion\arxivfalse\else\arxivtrue\fi
\ifarxiv\else
\fi
\ifarxiv\fi%
\makeatletter
\ifarxiv%
	\AtBeginEnvironment{thebibliography}{\small\appto\@listi{\setlength\itemsep{0pt}\setlength\parsep{0pt}}}%
\fi
\makeatother

\newcommand{\TheTitle}{Correcting best responses: Decision-dependent proximal point methods for
	monotone games}
\newcommand{\TheShortTitle}{Monotone GNEPs via decision-dependent proximal points}
\newcommand{\TheShortAuthors}{P. Latafat, T. Tatarenko, and A. Bemporad}
\newcommand{\TheAddressIMT}{%
	DYSCO (Dynamical Systems, Control, and Optimization), IMT School for Advanced Studies Lucca,
		Piazza San Francesco 19, 55100 Lucca, Italy%
}
\newcommand{\TheAddressTUDa}{%
	Technische Universit\"at Darmstadt, Darmstadt, Germany%
}
\newcommand{\TheKeywords}{%
	generalized Nash equilibrium problems, variational inequalities, proximal point method,
		extragradient method, forward-backward-forward splitting, Nikaido-Isoda function, Anderson
		acceleration%
}
\newcommand{\TheSubjclass}{%
	91A10, 47H05, 49J40, 65K15, 90C33%
}
\newcommand{\TheFunding}{%
	This work was funded by the European Union (ERC Advanced Research Grant COMPACT, No.~101141351).
	Views and opinions expressed are however those of the authors only and do not necessarily
		reflect those of the European Union or the European Research Council.
	Neither the European Union nor the granting authority can be held responsible for them.
	P. Latafat is a member of the Gruppo Nazionale per l'Analisi Matematica, la Probabilit\`a e le
		loro Applicazioni (GNAMPA - National Group for Mathematical Analysis, Probability and their
		Applications) of the Istituto Nazionale di Alta Matematica (INdAM - National Institute of
		Higher Mathematics).
	The work of the second author was funded by the Deutsche Forschungsgemeinschaft (DFG, German
		Research Foundation), project number 528033031.
}
\author{%
	Puya Latafat\thanks{\TheAddressIMT}%
	\and
	Tatiana Tatarenko\thanks{\TheAddressTUDa}%
	\and
	Alberto Bemporad\footnotemark[2]%
}

\ifsiam
	\headers{\TheShortTitle}{\TheShortAuthors}
	\title{\TheTitle\thanks{Submitted to the editors \today.\ifarxiv\funding{\TheFunding}\fi}}
\fi
\ifarxiv
	\title{%
	\TheTitle\thanks{\TheFunding}%
	}
	\date{}
\fi

\date{}

\showgrayfalse

\showoldfalse

\begin{document}
	\maketitle

	\begin{abstract}
		Iterating regularized best responses can fail to converge to a variational solution of a
			jointly convex generalized Nash equilibrium problem, even when the pseudo-gradient is
			monotone.
		We view the regularized best response as a decision-dependent proximal point step, in which
			the rivals' decisions are frozen at the current iterate.
		Correcting the error caused by this freezing gives two methods, whose stepsizes are limited
			only by the coupling between players and not by the curvature of their own costs.
		The first method, a forward correction, converges under monotonicity alone.
		The second, a resolvent correction, computes a second best response and requires an
			additional linearization condition that holds for instance for convex-concave minimax
			problems.
		For this method, we show that the regularized Nikaido-Isoda gap is a computable Lyapunov
			function and that it vanishes at the last-iterate rate
			\(o(1/k)\).
		A linesearch on this gap incorporates fast directions without losing global convergence, and
			gives superlinear convergence when the directions are suitably chosen.
	\end{abstract}

	\begin{keywords}
		\TheKeywords
	\end{keywords}

	\ifsiam
		\begin{MSCcodes}
			\TheSubjclass
		\end{MSCcodes}
	\else
		\begin{AMS}
			\TheSubjclass
		\end{AMS}
	\fi

	\section{Introduction}\label{sec:introduction}

We study a class of generalized Nash equilibrium problems (GNEPs) with $N$ players.
We denote by $x_i$ the $i$th player’s decision variable and by $\without{x}{i}$ the decisions of the
	other players.
Each player solves
\begin{equation}\label{eq:Rosen_intro}
   \minimize_{w_i \in X_i(\without{x}{i})} f_i(w_i, \without{x}{i}),\quad i \in
   	[N]\coloneqq\{1,\ldots,N\}.
\end{equation}
Here, $f_i:\R^n \to \R$ is differentiable and convex as a function of the $i$th block variable (see
	\cref{ass:main:GNEP} for details).
The set-valued operator $X_i:\R^{n-n_i} \rightrightarrows \R^{n_i}$, with $n \coloneqq \sum_{i \in
	[N]} n_i$, is defined as
\[
X_{i}(\without{x}{i}) \coloneqq \{ x_i \in \mathcal Z_i \subseteq \R^{n_i} \mid (x_i,
	\without{x}{i}) \in \Omega \subseteq \R^n\},
\]
where $\mathcal Z_i$ and $\Omega$ are nonempty, closed, and convex sets that model the local
	constraints and the coupling constraints of the players, respectively.
The set $\Omega$ is the same for all players.
This type of constraint was originally studied by Rosen in \cite{rosen1965existence}.
The corresponding GNEP is commonly referred to as a ``jointly convex GNEP''
	\cite{facchinei2007generalized}.
We denote the players' joint decision set by \(X\coloneqq\mathcal Z\cap\Omega\), where \(\mathcal Z
	\coloneqq \mathcal Z_1 \times\cdots\times \mathcal Z_N\).

A \emph{generalized Nash equilibrium} (GNE) is a joint decision
\(x^\star = (x_1^\star, \ldots, x_N^\star)\in X\) such that, for each \(i \in [N]\),
\(
    f_i(x_i^\star, \without{x^\star}{i}) \leq f_i(w_i, \without{x^\star}{i})
    \quad \forall\, w_i \in X_i(\without{x^\star}{i}).
\)
In the convex setting, GNE solutions correspond to a quasi-variational inequality
	\cite{harker1991generalized,facchinei2007generalized}, whose feasible set depends on the
	solution, which makes it generally hard to solve.
Penalty and augmented Lagrangian methods remove this dependence by moving the coupling constraints
	into the players' objectives, and solve a sequence of games without coupling constraints (see
	\cite{facchinei2010penalty,kanzow2016augmented,facchinei2011partial} and the references therein).

A particularly tractable subclass of solutions in the jointly convex GNEP introduced above can be
	characterized via variational inequality (VI) theory. To define this subclass, we introduce the
	notion of the \emph{pseudo-gradient}
\(\Fval{\cdot} :\R^n \to \R^n\) as
\[
    \Fval{x} \coloneqq \big(\nabla_1 f_1(x),\, \ldots,\, \nabla_N f_N(x)\big),
\]
where \(\nabla_i f_i(x) \coloneqq \nabla_{x_i} f_i(x_i, \without{x}{i})\).
Throughout the analysis, we assume that \(\Fdiag\) is monotone.
A \emph{variational equilibrium} (v-GNE), also called a variational solution, is any \(x^\star\in X\) that solves the variational
	inequality
\begin{equation}\label{eq:IP}
\langle \Fval{x^\star}, x-x^\star\rangle \geq 0 \quad \forall x\in X.
\end{equation}%
In general, the v-GNEs form only a subset of the GNEs \cite{facchinei2007generalized}.
Under a constraint qualification, they are the GNEs at which the players' optimality conditions
	hold with a common normal vector to \(\Omega\).

A classical approach for solving \eqref{eq:IP} exploits the game structure through the Nikaido-Isoda
	function \cite{nikaido1955note} and its regularized version
	\cite{gurkan2009approximations,vonheusinger2009optimization}.
Under mild convexity conditions, \(x^\star\) is a v-GNE if and only if it is a fixed point of the
	regularized best response operator, for any \(\gamma>0\)
	\cite[Prop.~3.4]{vonheusinger2009optimization},
\begin{equation}\label{eq:PPA:Rosen}
		p_\gamma(x) \coloneqq \argmin_{w\in X} \set{\sum_{i\in [N]} f_i(w_i,\without{x}{i})+
			\tfrac1{2\gamma} \|w-x\|^2}.
\end{equation}
Evaluating \(p_\gamma\) amounts to a single (strongly) convex program, in which each player responds to the current decisions of its rivals, while the shared
	constraint is enforced jointly.
This observation suggests iterating \(\xk*=p_{\gamma}(\xk)\), or the \emph{relaxation method}
\begin{equation}\label{eq:relaxation}
	\xk*=\xk+t_k\bigl(p_{\gamma}(\xk)-\xk\bigr),
	\qquad t_k\in(0,1].
\end{equation}
The relaxation method was introduced in \cite{uryasev1994relaxation,krawczyk2000relaxation} with the
	unregularized best response, that is, \eqref{eq:PPA:Rosen} without the proximal term, and
	extended to \(p_\gamma\) in \cite{vonheusinger2009relaxation}, with \(t_k\) either diminishing
	\cite{uryasev1994relaxation}, which can be slow in practice, or
	chosen by a search on a Nikaido-Isoda merit function at the cost of one best response per trial
	\cite{krawczyk2000relaxation,vonheusinger2009relaxation}.
None of these analyses covers every game with a monotone pseudo-gradient.
Those of \cite{uryasev1994relaxation,krawczyk2000relaxation} assume that \(X\) is compact and impose
	a strict monotonicity-type condition on the Nikaido-Isoda function.
That of \cite{vonheusinger2009relaxation} drops compactness but assumes the inequality
	\(\sum_{i\in[N]}\langle\nabla f_i(x)-\nabla f_i(y_i,\without{x}{i}),x-y\rangle>0\) with
	\(y=p_\gamma(x)\) whenever \(y\neq x\) \cite[Asm.~3.1]{vonheusinger2009relaxation}.
For quadratic games, this inequality reads \(\langle\Fval{x}-\Fval{y},x-y\rangle>0\), which
	already fails for bilinear games (see \cref{ex:NI:bilinear}).

Our starting point is the observation that, by convexity, the update \(\xk*=p_{\gamma}(\xk)\) is
	equivalently characterized by the inclusion
\begin{equation}\label{eq:GNEP:MPPA:2}
	    0 \in \tfrac1{\gamma}(\xk* - \xk) + \Ftwoval{\xk*}{\xk} + N_{X}(\xk*),
\end{equation}
where \(N_X\) denotes the normal cone operator of \(X\), and \(\Ftwo:\R^n\times \R^n \to \R^n\) is
	defined by
\begin{equation}\label{eq:F:xy}
	    \Ftwoval{\bar x}{x} = \big(\nabla_1f_1(\bar x_1,\without{x}{1}),\ldots, \nabla_Nf_N(\bar
	    	x_N,\without{x}{N}) \big).
\end{equation}
Since \(\Ftwoval{x}{x}=\Fval{x}\), the inclusion \eqref{eq:GNEP:MPPA:2} can be viewed as a proximal
	step in which the rivals' decisions are frozen at \(\xk\).
Iterating \(\xk*=p_{\gamma}(\xk)\) is thus the proximal point algorithm applied to the operator
	\(\Ttwoval{x}(y)=N_X(y)+\Ftwoval{y}{x}\) with \(x=\xk\), \ie,
\begin{equation}\label{eq:DD-PPA:Intro}
	    \xk* = (\id + \gamma \Ttwoval{\xk})^{-1}\xk.
\end{equation}
The classical analysis of the proximal point method \cite{rockafellar1976monotone} does not apply,
	since the operator \(\Ttwoval{x}\) depends on the current iterate \(x\). We refer to this
	structure as \emph{decision-dependent}.
This dependence can indeed break convergence.
In a bilinear game, \eqref{eq:DD-PPA:Intro} diverges for every \(\gamma>0\), and relaxing it as in
	\eqref{eq:relaxation} does not help for any choice of \(t_k\) (see \cref{ex:NI:bilinear}).

This paper proposes two convergent variants of \eqref{eq:DD-PPA:Intro}, both of
	which keep the best response \(\bxk=p_{\gamma}(\xk)\) and replace the relaxation step in
	\eqref{eq:relaxation} by a forward step or by a second best response.

		\subsection{A decision-dependent proximal point approach}\label{sec:intro:DDPPA}

A v-GNE problem is an instance of the monotone inclusion problem of finding \(x^\star\in\R^n\) such
	that
\begin{equation}\label{eq:VI}
    0 \in T(x^\star)\coloneqq\Fval{x^\star} + A(x^\star),
\end{equation}
where \(A:\R^n\rightrightarrows\R^n\) and \(\Fdiag:\R^n\to\R^n\).
Indeed, with \(A=N_X\) and \(\Fdiag\) the pseudo-gradient, \eqref{eq:VI} is equivalent to
	\eqref{eq:IP}, so its solutions are the v-GNEs.
We assume that \(\Fdiag\) is induced by a two-variable mapping \(\Ftwo:\R^n\times\R^n\to\R^n\) via
	the diagonal representation
\begin{equation}\label{eq:diag:rep}
    \Fval{x} = \Ftwoval{x}{x}.
\end{equation}
Given \(x\in\R^n\), we define the parametric operator \(\Ttwoval{x}:\R^n\rightrightarrows\R^n\) by
\[
    \Ttwoval{x}(y) \coloneqq A(y) + \Ftwoval{y}{x},
\]
so that \(\Ttwoval{x}(x)=T(x)\).
The diagonal representation \eqref{eq:diag:rep} admits many choices of \(\Ftwo\), and the choice
	decides which part of \(\Fdiag\) the \emph{decision-dependent resolvent} \((\id+\gamma\Ttwoval{x})^{-1}x\)
	treats implicitly.
At one end, the choice \(\Ftwoval{y}{x}=\Fval{y}\) gives the proximal point step \((\id+\gamma T)^{-1}x\).
At the other end, \(\Ftwoval{y}{x}=\Fval{x}\) gives the forward-backward step \((\id+\gamma
	A)^{-1}(x-\gamma\Fval{x})\).
For GNEPs, the choice \eqref{eq:F:xy} lies between the two and gives the best response
	\eqref{eq:PPA:Rosen}.
Unless \(\Ftwo\) is fully implicit, however, \(\Ttwoval{x}\) depends on \(x\), which is why
	iterating the resolvent as in \eqref{eq:DD-PPA:Intro} can fail.
The methods below correct for this dependence.

The first method follows the resolvent with a forward correction,
\begin{subequations}\label{eq:Intro:MPPA}
\begin{align}
    \bxk ={}& (\id + \gamma \Ttwoval{\xk})^{-1}\xk,
    \label{eq:Intro:MPPA:1}\\
    \xk* ={}& \xk - \gamma \Res(\xk,\bxk),
    \label{eq:Intro:MPPA:2}
\end{align}
\end{subequations}
where
\begin{equation}\label{eq:Intro:residual}
    \Res(\xk,\bxk) \coloneqq \tfrac{1}{\gamma}
    \left(
        \xk - \bxk
        + \gamma \Ftwoval{\bxk}{\bxk}
        - \gamma \Ftwoval{\bxk}{\xk}
    \right).
\end{equation}
For GNEPs, \eqref{eq:Intro:MPPA:1} is the regularized best response at \(\xk\), \ie,
	\(\bxk=p_{\gamma}(\xk)\), by \eqref{eq:GNEP:MPPA:2}.
The update \eqref{eq:Intro:MPPA:2} moves along the \emph{residual} \eqref{eq:Intro:residual}, which
	is a measure of optimality since \(\Resval\in T(\bxk)\).
Equivalently, \eqref{eq:Intro:MPPA:2} corrects \(\bxk\) by
\(\gamma(\Ftwoval{\bxk}{\xk}-\Ftwoval{\bxk}{\bxk})\),
hence the name forward correction.
For GNEPs, it corrects the error caused by freezing the rivals' decisions at \(\xk\) in
	\eqref{eq:Intro:MPPA:1}.
In this setting, we call the method \AlgBRF{}, short for best response with a forward correction.

The second method keeps the first step of \eqref{eq:Intro:MPPA} and replaces the second by a
	resolvent of the parametric operator with parameter \(\bxk\) at the same point \(\xk\),
\begin{subequations}\label{eq:Korp:intro}
\begin{align}
    \bxk ={}& (\id + \gamma \Ttwoval{\xk})^{-1}\xk,
    \\
    \xk* ={}& (\id + \gamma \Ttwoval{\bxk})^{-1}\xk.
\end{align}
\end{subequations}
The update \eqref{eq:Korp:intro} can be viewed as a two-step approximation of the proximal point
	step \((\id+\gamma T)^{-1}\xk\) by resolvents of the parametric operator (see
	\cref{sec:conv:resolvent}).
For GNEPs, \((\id+\gamma\Ttwoval{z})^{-1}x\) is the regularized best response \eqref{eq:PPA:Rosen}
	with proximal center \(x\) when the rivals' decisions are frozen at \(z\), which we denote by
	\(p_\gamma(x,z)\), so that \(p_\gamma(x)=p_\gamma(x,x)\).
In this setting, we call the method \AlgBRR{} because it computes two best
	responses per iteration.

The choice of \(\Ftwo\) also decides what limits the stepsize \(\gamma\) in \eqref{eq:Intro:MPPA} and \eqref{eq:Korp:intro}.
Only the part of \(\Fdiag\) that the resolvent treats explicitly limits it, and we measure this part by a constant \(L\) that bounds the variation of \(\Ftwoval{y}{x}\) in its second argument.
For the fully implicit choice \(\Ftwoval{y}{x}=\Fval{y}\), \(L=0\) and the stepsize is unrestricted, but the resolvent is the proximal point step, which is in general no easier than \eqref{eq:VI}.
For the explicit choice \(\Ftwoval{y}{x}=\Fval{x}\) and \(A=N_X\), the resolvent is a projection onto \(X\), \eqref{eq:Intro:MPPA} is Tseng's method \cite{tseng2000modified}, \eqref{eq:Korp:intro} is Korpelevich's extragradient method \cite{korpelevich1976extragradient} (see \cref{rem:connection:PPA:FBF,rem:Korp:V:instances}), and \(L\) is the Lipschitz constant \(L_F\) of \(\Fdiag\).
For GNEPs, the choice \eqref{eq:F:xy} lies between the two.
Its resolvent is the best response \eqref{eq:PPA:Rosen}, and since each player's own decision enters only through the first argument, \(L\) measures only the coupling between players and not the curvature of their own costs.
In particular, \(L\) can be finite when \(\Fdiag\) is not Lipschitz continuous (see \cref{ex:GNEP:L}).
In that case \refBRF*{} and \refBRR*{} run with a constant stepsize, whereas Tseng's and Korpelevich's methods need a backtracking linesearch.

We show that, under different assumptions, both methods satisfy a Fej\'er inequality with the same
	coefficient \(1-\gamma^2L^2\) and hence converge for every \(\gamma\in(0,1/L)\) (see
	\cref{thm:main,thm:Korp:conv}).
For \eqref{eq:Intro:MPPA}, monotonicity of \(T\) suffices, and \(L\) only needs to bound the
	discrepancy \(\Ftwoval{z}{x}-\Ftwoval{z}{z}\).
For \eqref{eq:Korp:intro}, \(L\) must bound \(\Ftwoval{w}{y}-\Ftwoval{w}{y'}\) uniformly in \(w\),
	and monotonicity is replaced by a stronger linearization condition (see
	\cref{ass:Korp:gen:E}).
In the explicit case, this condition reduces to monotonicity of \(\Fdiag\), so we recover the
	classical Fej\'er analyses.
Beyond the explicit case, \cref{prop:Korp:E:gen} gives sufficient conditions (see
	also \cref{prop:Korp:E} for GNEPs).

		\subsection{A Lyapunov function and fast directions}\label{sec:intro:Lyapunov}

Fej\'er monotonicity measures progress by the distance to the solution set, which cannot be
	evaluated.
An evaluable Lyapunov function, in contrast, can guide a linesearch and thus admit steps other than
	the nominal one.
For \eqref{eq:Korp:intro} with \(A=\partial g\) for a proper, lower semicontinuous, and convex
	\(g\), we identify such a function for every \(\Ftwo\) whenever \(\Ftwoval{\cdot}{x}\) is
	the gradient of a convex function (see \cref{ass:Korp:gen:phi} and \cref{rem:Korp:potential}), namely a regularized gap
	function \(V_\gamma\) built from \(\Ftwo\) (see \cref{sec:Korp:V}).
It is the gap function of \cite{vonheusinger2009optimization} for GNEPs and that of
	\cite{fukushima1992equivalent} in the explicit case, where \eqref{eq:Korp:intro} is
	Korpelevich's method (see \cref{rem:Korp:V:instances}).

For GNEPs, \(V_\gamma\) is given by
\begin{equation}\label{eq:Vgamma}
	V_\gamma(x)\coloneqq\max_{y\in
		X}\set{\sum_{i\in[N]}\bigl(f_i(x)-f_i(y_i,\without{x}{i})\bigr)-\tfrac1{2\gamma}\|x-y\|^2},
\end{equation}
which is nonnegative on \(X\) and vanishes exactly at the v-GNEs
	\cite[Thm.~3.3]{vonheusinger2009optimization}.
Its maximizer is the regularized best response \(p_\gamma(x)\).
Under the linearization condition, which holds for several classes of games, including
	convex-concave minimax problems (see
	\cref{prop:Korp:E}), \(V_\gamma\) decreases along \eqref{eq:Korp:intro} and
	\(V_\gamma(\xk)=o(1/k)\) (see \cref{sec:Korpelevich}).
Under mere monotonicity, however, neither the Fej\'er inequality nor this descent need hold (see
	\cref{ex:Korp:E:fejer}).
This descent is specific to the resolvent correction.
Indeed, \(V_\gamma\) need not decrease along \eqref{eq:Intro:MPPA}, even when it reduces to Tseng's
	method (see \cref{ex:proj:V}), and we know of no evaluable Lyapunov function for
	\eqref{eq:Intro:MPPA} in general.

For Korpelevich's method, an evaluable Lyapunov function was recently proposed in
	\cite{upadhyaya2026lyapunov}, which shows the last-iterate rate \(o(1/k)\)
	(see \cref{rem:Korp:explicit} for earlier results).
	Our analysis gives this guarantee for a decision-dependent \(\Ftwo\), and when
	\eqref{eq:Korp:intro} reduces to Korpelevich's method, \(V_\gamma\) is equivalent to the
	function of \cite{upadhyaya2026lyapunov} up to constants and a shift by one iteration (see
	\arxref{prop:gap:compare}).

The gap functions of \cite{vonheusinger2009optimization} and \cite{fukushima1992equivalent} have so
	far served as objectives to be minimized
	\cite{fukushima1992equivalent,peng1999hybrid,vonheusinger2009optimization,vonheusinger2009relaxation}, which needs stronger assumptions than monotonicity to exclude stationary points that are not solutions, such as a positive definite Jacobian of \(\Fdiag\) \cite[Thm.~3.3]{fukushima1992equivalent} or strict monotonicity-type conditions \cite[Thm.~3.6]{vonheusinger2009optimization}.
In contrast, here the convergence of \eqref{eq:Korp:intro} follows from a Fej\'er inequality, and \(V_\gamma\) is a computable Lyapunov function that refines this analysis with a last-iterate rate.

Since \(V_\gamma\) can be evaluated and decreases along \eqref{eq:Korp:intro}, it can guide a
	linesearch in which \eqref{eq:Korp:intro} is the nominal step and a fast candidate is pulled
	toward this step until \(V_\gamma\) decreases sufficiently.
In the resulting method \AlgFastBRR{}, the fast candidate can be built from any direction, such as
	Anderson acceleration \cite{walker2011anderson}.

For monotone equations and complementarity problems, \cite{solodov1999globally,solodov2000truly}
	globalized a regularized Newton method by projecting the iterate onto a halfspace that separates
	it from the solution set.
For finding fixed points of nonexpansive operators, \cite{themelis2019supermann} proposed
	SuperMann, a hybrid scheme that admits general directions but whose analysis relies on a
	similar projection.
Our linesearch instead requires a nominal step that decreases an evaluable merit function, without such a halfspace or a descent direction.
PANOC \cite{stella2017simple} and ZeroFPR \cite{themelis2018forward} use the forward-backward
	envelope in this way for nonsmooth, possibly nonconvex, composite minimization, where \(\Fdiag\) is the gradient of the smooth term (see \cref{rem:Korp:V:envelope}).
For monotone inclusions, \cite{upadhyaya2026lyapunov} takes the same approach for Korpelevich's
	method with its Lyapunov function. Our results with \(V_\gamma\) extend this to the decision-dependent
	\(\Ftwo\) (see \cref{sec:Korp:LS}).

		\subsection{Contributions and organization}

Our first contribution is the interpretation of the regularized best response as a
	decision-dependent resolvent.
For the general inclusion \eqref{eq:VI}, the choice of \(\Ftwo\) decides which parts of \(\Fdiag\)
	are treated implicitly, with the proximal point step and the forward-backward step as the two
	extremes and the regularized best response \eqref{eq:PPA:Rosen} between them.
This view yields two corrections that make the iterated decision-dependent resolvent converge, and that
	reduce to Tseng's and Korpelevich's methods in the explicit case.

The first, the forward correction, converges whenever \(T\) is maximally monotone and the coupling
	discrepancy satisfies a Lipschitz-type bound (see \cref{thm:main}).
For the second, the resolvent correction, we construct a regularized gap function \(V_\gamma\)
	from \(\Ftwo\), which is the gap function of \cite{vonheusinger2009optimization} for GNEPs and
	that of \cite{fukushima1992equivalent} in the explicit case.
Under a linearization condition, which holds for instance for convex-concave minimax problems (see
	\cref{prop:Korp:E:cvx}), \(V_\gamma\) decreases along \eqref{eq:Korp:intro} and vanishes at
	the last-iterate rate \(o(1/k)\) (see \cref{thm:Korp:descent}).
In the explicit case, where the linearization condition reduces to monotonicity, this gives the
	descent of the gap function of \cite{fukushima1992equivalent} along Korpelevich's method.
For GNEPs, the two corrections give \AlgBRF{} and \AlgBRR{}, whose stepsize is limited only by the
	coupling between players, not by the curvature of their own costs.
In particular, both run with a constant stepsize even when \(\Fdiag\) is not Lipschitz continuous
	(see \cref{ex:GNEP:L}).

Finally, since \(V_\gamma\) decreases and can be evaluated, we propose a linesearch on it that
	incorporates fast directions (see \cref{sec:Korp:LS}).
For GNEPs, this gives \AlgFastBRR{}, which we test with type-II Anderson acceleration directions
	\cite{walker2011anderson} (see \cref{sec:numerics}).

\Cref{sec:problem_setup_and_proposed_algorithm} presents the methods for GNEPs,
	\cref{sec:convergence_analysis_a_modified_proximal_type_method} analyzes them for general
	inclusions, and \cref{sec:numerics} reports numerical simulations.
Omitted proofs are in \cref{sec:appendix:proofs}, and \cref{sec:appendix:counterexamples} gives a counterexample.
\ifarxiv The remaining appendices give linesearches under local coupling bounds, inexact subproblem
	solutions, and details of the numerical experiments.\else Linesearches under local coupling
	bounds, inexact subproblem solutions, and details of the numerical experiments are in the
	extended version \cite{latafat2026correcting}.\fi

		\subsection{Notation and preliminaries}\label{sec:notation}%

We write \(\N\coloneqq\{0,1,2,\ldots\}\), \(\R_+\coloneqq[0,\infty)\), and
	\(\Rinf\coloneqq\R\cup\{\infty\}\), we set \(1/0\coloneqq\infty\), and \(\R^n\) carries the
	standard inner product \(\langle\cdot,\cdot\rangle\) and norm \(\|\cdot\|\).
For \(w=(w_1,\ldots,w_N)\in\R^n\), \(w_i\in\R^{n_i}\) is its \(i\)th block.
For an operator \(A:\R^n\rightrightarrows\R^n\), \(\dom A\), \(\graph A\), and \(\zer A\) denote its
	domain, graph, and set of zeros, and \(J_A\coloneqq(\id+A)^{-1}\) its resolvent.
\(A\) is monotone if \(\langle x-x',y-y'\rangle\geq0\) for all \((x,y),(x',y')\in\graph A\), and
	maximally monotone if its graph is not properly contained in the graph of another monotone
	operator.
Proper lower semicontinuous functions are as in \cite{bauschke2017convex}.
For a nonempty closed convex set \(Y\subseteq\R^n\), \(\indicator_{Y}\), \(N_{Y}\), \(\proj_{Y}\),
	and \(\dist(\cdot,Y)\) denote its indicator function, normal cone, with \(N_{Y}(x)=\emptyset\)
	for \(x\notin Y\), projection, and distance function.
A sequence \(\seq{w^k}\subseteq\R^n\) converges to \(w^\star\) \emph{Q-superlinearly} if \(\|w^{k+1}-w^\star\|=o(\|w^k-w^\star\|)\), and \emph{R-superlinearly} if \(\|w^k-w^\star\|\) is bounded by
	a sequence that converges to zero Q-superlinearly.

	\section{Problem setup and proposed algorithms}\label{sec:problem_setup_and_proposed_algorithm}

In this section, we assume the following.

\begin{assumption}\label{ass:main:GNEP}
In problem \eqref{eq:Rosen_intro} the following hold.
  \begin{enumerate}
    \item\label{ass:main:GNEP:cvx} Each \(f_i(\cdot,\without{x}{i})\) is convex and differentiable
    	for every \(\without{x}{i}\), and \(\nabla_if_i\) is continuous on
    	\(\R^n\).
    \item\label{ass:main:GNEP:monotone} The pseudo-gradient operator
    \(
      \Fval{x} = (\nabla_{x_1}f_1(x),\ldots, \nabla_{x_N}f_N(x))
    \)
    is monotone.

    \item\label{eq:GNEP:Lipschitz}
    With \(\Ftwo\) defined by
    \begin{equation}\label{eq:F:xy:2}
	\Ftwoval{\bar x}{x}
	=
	\bigl(\nabla_1f_1(\bar x_1,\without{x}{1}),\ldots,\nabla_Nf_N(\bar x_N,\without{x}{N})\bigr),
    \end{equation}
    there exists \(L\geq0\) such that
    \begin{equation}
      \|\Ftwoval{w}{y}-\Ftwoval{w}{y'}\|
      \leq L\|y-y'\|
      \qquad\text{for all }w,y,y'\in\R^n.
    \end{equation}
    \item\label{ass:main:GNEP:exist} \(X\subseteq\R^n\) is nonempty, closed, and convex, and the set
    	\(\S^\star\) of v-GNEs is nonempty.
  \end{enumerate}
\end{assumption}

\Cref{ass:main:GNEP:monotone} is standard in the analysis of first-order methods for
variational inequalities. When $\Fdiag$ is continuously differentiable, it is equivalent
to the symmetric part of the Jacobian $\Jac \Fval{x}$ being positive semidefinite
everywhere.
Whereas \cref{ass:main:GNEP:monotone} involves the whole Jacobian of \(\Fdiag\),
	\cref{eq:GNEP:Lipschitz} involves only how the players' partial gradients vary with the rivals'
	decisions, so it can hold even when \(\Fdiag\) is not Lipschitz continuous, as the following
	example shows.
\begin{example}\label{ex:GNEP:L}
	Let \(f_i(x)=\varphi_i(x_i)+\langle x_i,\sum_{j\neq i}C_{ij}x_j\rangle\) with each
		\(\varphi_i\) convex and differentiable, and let \(C\) be the block matrix with off-diagonal
		blocks \(C_{ij}\) and zero diagonal blocks.
	For instance, \(\Fdiag\) is not Lipschitz continuous for \(\varphi_i(x_i)=\|x_i\|^4\).
	Nevertheless, \(\Ftwoval{w}{y}-\Ftwoval{w}{y'}=C(y-y')\), so \cref{eq:GNEP:Lipschitz} holds with
		\(L=\|C\|\), and \(\Fval{x}=(\nabla\varphi_i(x_i))_{i\in[N]}+Cx\) is monotone if \(C\) is
		skew-symmetric.
\end{example}

		\subsection{The forward correction}\label{sec:GNEP:proj}

Iterating the decision-dependent proximal
point map directly may diverge, and so may the relaxation method \eqref{eq:relaxation}, as the
	following example shows.
\begin{example}\label{ex:NI:bilinear}
	Let \(f_1(x)=x_1x_2\), \(f_2(x)=-x_1x_2\), and \(X=\R^2\), so that \(\Fval{x}=Cx\) with
		\(C=\left(\begin{smallmatrix}0&1\\-1&0\end{smallmatrix}\right)\), \(\Fdiag\) is monotone,
		\(x^\star=0\) is the unique v-GNE, and \(p_\gamma(x)=(I-\gamma C)x\).
	Hence \(\|p_\gamma(x)\|^2=(1+\gamma^2)\|x\|^2\), and \eqref{eq:DD-PPA:Intro} diverges for every
		\(\gamma>0\) and \(x^0\neq0\).
	The relaxation method \eqref{eq:relaxation} of \cite{vonheusinger2009relaxation} gives
		\(\|\xk*\|^2=\|(I-t_k\gamma C)\xk\|^2=(1+t_k^2\gamma^2)\|\xk\|^2\), so from \(x^0\neq0\) it
		cannot converge to the v-GNE for any choice of \(t_k\in(0,1]\).
\end{example}
To remedy this, the proposed scheme appends a correction
step based on the residual operator
\begin{equation}\label{eq:Resval}
  \Resval
  \coloneqq
  \tfrac{1}{\gamma}
  \!\left(
    \xk - \bxk + \gamma\bigl(\Ftwoval{\bxk}{\bxk} - \Ftwoval{\bxk}{\xk}\bigr)
  \right)\!,
\end{equation}
which adds to the displacement \(\xk-\bxk\) the discrepancy in the pseudo-gradient induced by the
	change in rivals'
decisions from $\without{\xk}{i}$ to $\without{\bxk}{i}$, and vanishes at a v-GNE, see
	\eqref{eq:Res:inclusion:GNEP} below.

We state \refBRF* with a constant stepsize \(\gamma\in(0,1/L)\), where \(L\) is the constant of
	\cref{eq:GNEP:Lipschitz}, which by \eqref{eq:F:xy:2} reads
\begin{equation}\label{eq:L:GNEP}
	\sum_{i\in[N]}\|\nabla_if_i(w_i,\without{y}{i})-\nabla_if_i(w_i,\without{y'}{i})\|^2
	\leq
	L^2\|y-y'\|^2
	\qquad\text{for all }w,y,y'\in\R^n,
\end{equation}
so \(L\) bounds how strongly the players' partial gradients react to the rivals' decisions, with
	each player's own decision fixed.
If \(\|\nabla_if_i(w_i,\without{y}{i})-\nabla_if_i(w_i,\without{y'}{i})\|\leq
	L_i\|\without{y}{i}-\without{y'}{i}\|\) for all \(w,y,y'\in\R^n\) and \(i\in[N]\), then
	\eqref{eq:L:GNEP} holds with \(L=(\sum_{i\in[N]}L_i^2)^{1/2}\).
When \(L\) is unknown or only the local form of \cref{eq:GNEP:Lipschitz} holds, the stepsize can
	instead be found by a linesearch (see \arxref{sec:appendix:LS:GNEP:proj}).

\begin{algorithm}[h!]
\caption{\BRFname{} (best response with a forward correction) for finding a v-GNE of
	\eqref{eq:Rosen_intro}}
\label{Alg:Rosen}
\begin{algorithmic}[1]
\Initialize
	\(x^0\in\R^n\), \(\gamma\in(0,1/L)\)\hfill {\footnotesize\gray (\(L\) as in \eqref{eq:L:GNEP})}
\item[\algfont{Repeat} for \(k=0,1,\ldots\)]

\State\label{state:GNEP:barz}%
	\(
	\bxk
	={}
	\argmin_{w\in X} \Bigl\{
	    \sum_{i\in [N]} f_i(w_i,\without{\xk}{i})
	    + \tfrac1{2\gamma} \|w-\xk\|^2
	\Bigr\}
	\)

\State\label{state:GNEP:z+}%
	\(
	\xk*
	={}
	\xk - \gamma \Resval
	\)\hfill {\footnotesize\gray (\(\Resval\) as in \eqref{eq:Resval})}
\end{algorithmic}
\end{algorithm}

The residual \eqref{eq:Resval} also gives a termination criterion.
The optimality condition of \cref{state:GNEP:barz},
	\(0\in\Ftwoval{\bxk}{\xk}+\tfrac1{\gamma}(\bxk-\xk)+N_X(\bxk)\), is equivalent to
\begin{equation}\label{eq:Res:inclusion:GNEP}
	\Resval\in\Fval{\bxk}+N_X(\bxk),
	\qquad
	\bxk\in X.
\end{equation}
The test \(\|\Resval\|\leq\mathrm{tol}\) thus certifies that \(\bxk\) is feasible and satisfies
	\(\dist\bigl(0,\Fval{\bxk}+N_X(\bxk)\bigr)\leq\mathrm{tol}\), and it uses only quantities
	computed for the update.
\Cref{thm:main:exact:GNEP} gives the convergence of \refBRF* and certifies that a tolerance \(\mathrm{tol}>0\) is reached within \((1+\gamma
	L)\dist(x^0,\S^\star)^2/((1-\gamma L)\gamma^2\mathrm{tol}^2)\) iterations.

\begin{theorem}\label{thm:main:exact:GNEP}
    Suppose that \cref{ass:main:GNEP} holds, and consider the iterates generated by \refBRF* with
    	\(\gamma\in(0,1/L)\). Then, for every \(k\in\N\) and \(x^\star\in\S^\star\),
    \begin{equation}\label{eq:GNEP:Fejer}
        \|\xk*-x^\star\|^2\leq\|\xk-x^\star\|^2-(1-\gamma^2L^2)\|\xk-\bxk\|^2,
    \end{equation}
    so the sequence \(\seq{\xk}\) is Fej\'er monotone with respect to \(\S^\star\), and the
    	following hold.
    \begin{enumerate}
        \item\label{thm:main:exact:GNEP:conv} Both \(\seq{\xk}\) and \(\seq{\bxk}\) converge to some
        	\(x^\star\in\S^\star\).
        \item\label{thm:main:exact:GNEP:rate} For every \(K\geq1\),
        \[
            \min_{0\leq k<K}\|\Resval\|^2\leq\tfrac{(1+\gamma L)\dist(x^0,\S^\star)^2}{(1-\gamma
            	L)\gamma^2K}.
        \]
    \end{enumerate}
\end{theorem}

In \cref{thm:main:exact:GNEP}, \cref{eq:GNEP:Lipschitz} can be weakened to \cref{ass:F:2}, which
	replaces \eqref{eq:L:GNEP} by
	\(\sum_{i\in[N]}\|\nabla_if_i(z_i,\without{x}{i})-\nabla_if_i(z)\|^2\leq L^2\|x-z\|^2\) for all
	\(x,z\in\R^n\), so that each player's own decision stays at the reference point \(z\).
However, \refBRR{} below needs the uniform form \eqref{eq:L:GNEP}, so for simplicity of presentation we impose it on
	\refBRF* as well.

		\subsection{The resolvent correction}\label{sec:Korpelevich}

The regularized gap function \(V_\gamma\) of \eqref{eq:Vgamma} is nonnegative on \(X\) and vanishes
	exactly at the v-GNEs, so it is a merit function.
However, the following example shows that \(V_\gamma\) need not decrease along \refBRF*.
\begin{example}\label{ex:proj:V}
	Consider the game of \cref{ex:NI:bilinear} on \(X=\R\times[0,1]\).
	Then \(\Ftwoval{y}{x}=\Fval{x}=(x_2,-x_1)\), so \refBRF* is Tseng's method, \(\Fdiag\) is
		monotone, and \cref{eq:GNEP:Lipschitz} holds with \(L=1\).
	Let \(\gamma=\tfrac12\) and \(x^0=(2,1)\).
	Then \(\bar x^0=(\tfrac32,1)\) and \(x^1=(\tfrac32,\tfrac34)\), both in \(X\), whereas
		\(V_\gamma(x^0)=\tfrac14<\tfrac{29}{64}=V_\gamma(x^1)\).
\end{example}
This subsection therefore presents \refBRR*, along which \(V_\gamma\) decreases under a
	linearization condition (see \cref{thm:Korp:GNEP}).
Its analysis uses the Nikaido-Isoda function \(\Psi\)
	\cite{nikaido1955note,gurkan2009approximations,vonheusinger2009optimization} and the gap function
	\eqref{eq:Vgamma}, which in terms of \(\Psi\) reads
\begin{equation}\label{eq:NI:Vgamma}
	\Psi(x,y)\coloneqq\sum_{i\in[N]}\bigl(f_i(x)-f_i(y_i,\without{x}{i})\bigr),
	\qquad
	V_\gamma(x)=\max_{y\in X}\set{\Psi(x,y)-\tfrac1{2\gamma}\|x-y\|^2}.
\end{equation}
The maximizer in \(V_\gamma(x)\) is the regularized best response \(p_\gamma(x)\) of
	\eqref{eq:PPA:Rosen}.
To state the method, we overload this notation and, for \(x,z\in\R^n\) and \(\gamma>0\), let
\begin{equation}\label{eq:Korp:p}
	p_\gamma(x,z)
	\coloneqq
	\argmin_{w\in X}\set{\sum_{i\in[N]}f_i(w_i,\without{z}{i})+\tfrac1{2\gamma}\|w-x\|^2}
\end{equation}
be the regularized best response with proximal center \(x\) to the rivals' decisions \(z\).
Then \(p_\gamma(x)=p_\gamma(x,x)\) and \(p_\gamma(x,z)=J_{\gamma\Ttwoval{z}}(x)\).
\refBRR* states the method with a constant stepsize \(\gamma\in(0,1/L)\).
When \(L\) is unknown or only the local form of \cref{eq:GNEP:Lipschitz} holds, a linesearch variant
	applies (see \arxref{sec:appendix:LS:GNEP:Korp}).

\begin{algorithm}[h!]
\caption{\BRRname{} (two best responses) for finding a v-GNE of \eqref{eq:Rosen_intro}}
\label{Alg:Korp}
\begin{algorithmic}[1]
\Initialize
	\(x^0\in X\), \(\gamma\in(0,1/L)\)\hfill {\footnotesize\gray (\(L\) as in \eqref{eq:L:GNEP})}
\item[\algfont{Repeat} for \(k=0,1,\ldots\)]
\State \(\bxk=p_\gamma(\xk,\xk)\)
\State \(\xk*=p_\gamma(\xk,\bxk)\)
\end{algorithmic}
\end{algorithm}
The convergence of \refBRR* rests on the condition \(E\geq0\), where
\[
	E(x,y)\coloneqq\Psi(x,y)-\langle\Fval{y},x-y\rangle.
\]
The condition \(E\geq0\), which we call the linearization condition, states that \(\Psi(\cdot,y)\)
	lies above its linearization at \(y\) with slope \(\Fval{y}\).
\Cref{prop:Korp:E} below gives sufficient conditions for it.
In \cref{ex:proj:V}, this condition holds with \(E(x,y)=\langle\Fval{x}-\Fval{y},x-y\rangle=0\),
	since \(\Psi(x,y)=\langle\Fval{x},x-y\rangle\) and \(\Fdiag\) is a skew-symmetric linear map.

The linearization condition is at least as strong as monotonicity of \(\Fdiag\), because
	\(\Psi(x,\cdot)\) is concave with \(\Psi(x,x)=0\) and gradient \(-\Fval{x}\) at \(x\), so that
	\(\Psi(x,y)\leq\langle\Fval{x},x-y\rangle\).
Monotonicity alone does not suffice for this analysis, since neither the Fej\'er inequality nor the
	descent of \(V_\gamma\) need hold under it (see \cref{ex:Korp:E:fejer}).
The next theorem summarizes the convergence of \refBRR* under this condition.

\begin{theorem}\label{thm:Korp:GNEP}
	Suppose that \cref{ass:main:GNEP:cvx,eq:GNEP:Lipschitz,ass:main:GNEP:exist} hold and that
		\(E(x,y)\geq0\) for all \(x,y\in X\).
	Then the sequences \(\seq{\xk}\) and \(\seq{\bxk}\) generated by \refBRR* converge to some
		\(x^\star\in\S^\star\), the Fej\'er inequality \eqref{eq:GNEP:Fejer} holds for every
		\(k\in\N\) and \(x^\star\in\S^\star\), and, with \(V_\gamma\) as in \eqref{eq:Vgamma}, for every \(k\in\N\) the following hold.
	\begin{enumerate}

		\item\label{thm:Korp:GNEP:descent} \(V_\gamma(\xk*)\leq
			V_\gamma(\xk)-\tfrac{1-\gamma^2L^2}{2\gamma}\|\xk*-\bxk\|^2\).
		\item\label{thm:Korp:GNEP:rate} %
		\(\tfrac1{2\gamma}\|\xk*-\bxk*\|^2\leq V_\gamma(\xk*)\leq\tfrac{(1+\gamma
			L+\gamma^2L^2)^2}{2\gamma(1-\gamma^2L^2)}\,\tfrac{\dist(x^0,\S^\star)^2}{k+1}\), and
			\(V_\gamma(\xk)=o(1/k)\).
	\end{enumerate}
\end{theorem}
Compared with \cref{thm:main:exact:GNEP}, \cref{thm:Korp:GNEP} requires more than monotonicity,
	but in return its rate holds for the last iterate and is measured by \(V_\gamma\), which, unlike the
	distance to \(\S^\star\), can be evaluated, so its descent can guide a linesearch (see
	\cref{sec:Korp:fast}).

The following proposition states these sufficient conditions in terms of the players' costs.
\begin{proposition}\label{prop:Korp:E}
	Each of the following conditions implies \(E(x,y)\geq0\) for all \(x,y\in X\).
	\begin{enumerate}
		\item\label{prop:Korp:E:coupling} (Monotone coupling)
			\(\sum_{i\in[N]}\langle\nabla_if_i(y_i,\without{x}{i})-\nabla_if_i(y),x_i-y_i\rangle\geq0\) for all \(x,y\in X\).
		\item\label{prop:Korp:E:cvx} (Convex Nikaido-Isoda function) \(\Psi(\cdot,y)\) is convex on
			\(X\) for every \(y\in X\), which holds in particular if \(\sum_{i\in[N]}f_i\) is convex
			on \(X\) and \(x\mapsto f_i(y_i,\without{x}{i})\) is concave on \(X\) for every
			\(i\in[N]\) and \(y\in X\).
	\end{enumerate}
\end{proposition}
For games with bilinear coupling, \(f_i(x)=\varphi_i(x_i)+\langle
	x_i,\sum_{j\neq i}C_{ij}x_j\rangle\) as in \cref{ex:GNEP:L}, \cref{prop:Korp:E:coupling} reads
	\(\langle C(x-y),x-y\rangle\geq0\) whatever the own costs \(\varphi_i\).
It therefore holds whenever \(C\) is skew-symmetric, as in the bilinear game of
	\cref{ex:NI:bilinear,ex:proj:V} and the quadratic games of \cref{sec:sim:stepsize}.
Conversely, if \(X\) has nonempty interior, skew-symmetry is also necessary, since \(C+C^\top\) has zero
	diagonal blocks.

\Cref{prop:Korp:E:cvx} can cover nonlinear coupling.
For instance, it holds for two-player zero-sum GNEPs, where \(f_1=K=-f_2\) with \(K\) convex-concave.
It also holds for Cournot games, where \(f_i(x)=\varphi_i(x_i)-x_ip(s)\) with
	\(s=\sum_{j\in[N]}x_j\) and \(x_i\geq0\), whenever each cost \(\varphi_i\) is convex, the price
	\(p\) is convex and nonincreasing, and the revenue \(s\mapsto sp(s)\) is concave, whereas such
	games violate \cref{prop:Korp:E:coupling} in general.
For quadratic games, we compare linearization with monotonicity and
	\cref{prop:Korp:E:coupling,prop:Korp:E:cvx}.
\begin{example}\label{ex:Korp:E:quad}
	Consider the games of \cref{ex:GNEP:L} with \(\varphi_i(x_i)=\tfrac12\langle
		x_i,Q_ix_i\rangle+\langle q_i,x_i\rangle\), where each \(Q_i\) is symmetric positive
		semidefinite, and let \(Q\) be the block diagonal matrix with blocks \(Q_i\).
	Then,
	\[
		E(x,y)=\langle x-y,\bigl(\tfrac12Q+\tfrac12(C+C^\top)\bigr)(x-y)\rangle,
	\]
	so for \(X=\R^n\) the linearization condition is \(Q+C+C^\top\succeq0\), whereas monotonicity of
		\(\Fdiag\) is \(2Q+C+C^\top\succeq0\).
	Hence the two conditions coincide for \(Q=0\), but the linearization condition can be strictly
		stronger when the own costs are curved.
	For \cref{prop:Korp:E:cvx},
	\(
		\nabla^2_{xx}\Psi(x,y)=Q+C+C^\top.
	\)
	Thus convexity of \(\Psi(\cdot,y)\) is equivalent to the linearization condition.
	As discussed above, \cref{prop:Korp:E:coupling} requires \(C\) to be skew-symmetric.
	\Cref{prop:Korp:E:cvx} therefore allows the curvature of the own costs to compensate for
		coupling that violates \cref{prop:Korp:E:coupling}.
\end{example}

		\subsection{An extension with fast directions}\label{sec:Korp:fast}

This subsection extends \refBRR* to use fast directions, such as quasi-Newton and Anderson
	acceleration directions.
To state the method, we write
\[
	\mathcal K_\gamma(y)\coloneqq p_\gamma\bigl(y,p_\gamma(y,y)\bigr)
\]
for one step of \refBRR* from \(y\). Hence, \refBRR* reads \(\xk*=\mathcal K_\gamma(\xk)\).
Each iteration of \refFastBRR* chooses a direction \(d^k\) and forms the candidate \(\hat
	y^k=\mathcal K_\gamma(\xk+d^k)\) in \(X\), so that \(d^k=0\) recovers \refBRR*.
\begin{algorithm}[h!]
\caption{\FastBRRname{} (\BRR{} with a linesearch on \(V_\gamma\) and fast directions) for finding a
	v-GNE of \eqref{eq:Rosen_intro}}
\label{Alg:Korp:LS:K}
\begin{algorithmic}[1]
\Initialize
	\(x^0\in X\), \(\nu\in(0,1)\), \(\gamma\in(0,\nu/L]\), \(\omega,\chi,\bar\eta\in(0,1)\), \(\bar
		l\in\N\)\hfill {\footnotesize\gray (\(L\) as in \eqref{eq:L:GNEP})}
\item[\algfont{Repeat} for \(k=0,1,\ldots\)]
\State \(\bxk=p_\gamma(\xk,\xk)\)
\State Choose a direction \(d^k\in\R^n\) and set \(\hat y^k=\mathcal K_\gamma(\xk+d^k)\)
\If{\(V_\gamma(\hat y^k)\leq\omega V_\gamma(\xk)\)}\hfill {\footnotesize\gray (\(V_\gamma\) as in \eqref{eq:NI:Vgamma})}
	\State \(\tau_k=1\) and \(\xk*=\hat y^k\)
\Else
	\State \(w^k=p_\gamma(\xk,\bxk)\)
	\State\label{state:Korp:LSK:ls}%
		\(\xk*=(1-\tau_k)w^k+\tau_k\hat y^k\), where \(\tau_k\) is the largest element of
			\(\{\bar\eta,\bar\eta^2,\ldots,\bar\eta^{\bar l},0\}\) with
		\[
			V_\gamma(\xk*)\leq V_\gamma(\xk)-\chi\tfrac{1-\nu^2}{2\gamma}\|w^k-\bxk\|^2
		\]
\EndIf
\end{algorithmic}
\end{algorithm}

The next iterate interpolates between the nominal step and a fast candidate, in the spirit of PANOC \cite{stella2017simple} and ZeroFPR \cite{themelis2018forward} for composite minimization and of Prox-FLEX \cite{upadhyaya2026lyapunov} for monotone inclusions, whose nominal step is Korpelevich's method.
Like \cref{Alg:Korp:LS:K}, Prox-FLEX first tests the candidate with a factor \(\omega\), but its candidate is \(\xk+d^k\), whereas ours is \(\mathcal K_\gamma(\xk+d^k)\), which lies in \(X\), where \(V_\gamma\) is a merit function.
\refFastBRR* first tries the candidate \(\hat y^k\).
If \(\hat y^k\) reduces \(V_\gamma\) by the factor \(\omega\), it becomes the next iterate, and
	the nominal step \(w^k\) of \refBRR* is never computed.
Such an iteration solves two convex programs for \(\hat y^k\) and one for \(V_\gamma(\hat y^k)\),
	whose maximizer \(\bar x^{k+1}\) the next iteration reuses, so it costs one program more than
	\refBRR*.
Otherwise, \cref{state:Korp:LSK:ls} falls back on \(w^k\), which decreases \(V_\gamma\) by
	\cref{thm:Korp:GNEP:descent} since \(\gamma L\leq\nu\), and moves from it toward \(\hat y^k\) as far
	as \(V_\gamma\) keeps the fraction \(\chi<1\) of this decrease, so the search stops at \(w^k\) at the
	latest.
Each such iteration costs one convex program for \(w^k\) and one for each tested \(\tau_k\).

Every iteration therefore decreases \(V_\gamma\), either by the factor \(\omega\) or by a
	fraction of the decrease of the nominal step.
Since the linesearch enforces this descent, the following theorem assumes that the directions are summable but not that \(d^k\) is a descent direction for \(V_\gamma\). The rate, however, depends on the directions (see \cref{sec:Korp:superlinear}).
\begin{theorem}\label{thm:Korp:LSK:GNEP}
	Suppose that the assumptions of \cref{thm:Korp:GNEP} hold, let \(\seq{\xk}\) be generated by
		\refFastBRR*, and suppose that \(\sum_{k\in\N}\|d^k\|<\infty\).
	Then \(\seq{V_\gamma(\xk)}\) is nonincreasing, and \(\seq{\xk}\) and \(\seq{\bxk}\) converge to
		some \(x^\star\in\S^\star\).
\end{theorem}

Summability is an assumption on the generated directions, but two safeguards can replace it for
	arbitrary directions.
First, each nonzero direction can be scaled as \(d^k\gets\min\set{1,c_d\|\xk-\bxk\|/\|d^k\|}d^k\)
	for a fixed \(c_d>0\).
The scaling only shortens directions that are long relative to \(\|\xk-\bxk\|\), so \(c_d\) can be taken large.
Second, the linesearch in \cref{state:Korp:LSK:ls} can test only those \(\tau\) with
	\(\tau\|d^k\|\leq\varepsilon_{n_k}\), where \(\seq{\varepsilon_j}[j\in\N]\subset\R_+\) is
	summable and \(n_k\) is the number of iterations \(i<k\) that ended in \cref{state:Korp:LSK:ls}
	with \(\tau_i>0\).
Together, they keep the directions bounded and make \(\sum_{k\in\N}\tau_k\|d^k\|\)
	finite, so convergence follows from \cref{thm:Korp:LSK}.
In our experiments, the safeguards did not noticeably change the behavior of
	\refFastBRR*, so we omit them.

		\subsubsection{Superlinear directions}\label{sec:Korp:superlinear}

Our main interest is in directions of quasi-Newton type,
\[
	d^k=-H_kR_\gamma(\xk),
	\qquad
	R_\gamma(x)\coloneqq x-p_\gamma(x),
\]
where \(R_\gamma\) is the fixed-point residual, whose zeros are the v-GNEs, with \(R_\gamma(\xk)=\xk-\bxk\), and \(H_k\) approximates the inverse Jacobian of \(R_\gamma\) and is
	built from earlier iterates and their best responses.
These directions cost no additional convex program, because \(\bxk\) is computed in every iteration
	anyway.
For instance, \(H_k\) can be generated by Broyden's method \cite{dennis1977quasi}, or by Anderson
	acceleration \cite{anderson1965iterative}, which is closely related to quasi-Newton methods
	\cite{zhang2020globally}.
The theory requires two conditions on the directions.
The first bounds the directions by the residual, in the sense that \(\|d^k\|\leq c_d\|\xk-\bxk\|\)
	for some \(c_d>0\) and all sufficiently large \(k\).
It holds whenever \(\seq{\|H_k\|}\) is bounded, and it is standard in the globalization of
	quasi-Newton methods \cite[Asm.~2]{themelis2019supermann}, \cite[Thm.~5.7.A3]{ahookhosh2021bregman}.

The second condition concerns the accuracy of the directions.
We use the classical notion \cite[Sec.~7.5]{facchinei2003finite}, under which \(\seq{d^k}\) is
	superlinear if \(\xk\to x^\star\in\S^\star\) and
\begin{equation}\label{eq:Korp:superlinear:dir}
	\|\xk+d^k-x^\star\|=o(\|\xk-x^\star\|).
\end{equation}
If \(R_\gamma\) is strictly differentiable at \(x^\star\) with nonsingular Jacobian, quasi-Newton
	directions are superlinear if and only if they satisfy the Dennis-Mor\'e condition for
	\(R_\gamma\) \cite{dennis1977quasi}, \cite[Sec.~7.5]{facchinei2003finite}.
Under these two conditions, the linesearch preserves local superlinear accuracy, since it eventually
	accepts every candidate, and the iterates inherit the rate of the directions.
\begin{theorem}\label{thm:Korp:LSK:GNEP:superlinear}
	Suppose that the assumptions of \cref{thm:Korp:GNEP} hold, and let \(\seq{\xk}\) be generated by
		\refFastBRR* with \(\xk\notin\S^\star\) for all \(k\).
	Suppose that \(\|d^k\|\leq c_d\|\xk-\bxk\|\) for some \(c_d>0\) and all sufficiently large
		\(k\), and that \(\seq{d^k}\) is superlinear, with \(\xk\to x^\star\in\S^\star\) and
		\eqref{eq:Korp:superlinear:dir}.
	Then the candidate \(\hat y^k\) is accepted, \ie, \(\xk*=\hat y^k\), for all sufficiently large
		\(k\), and \(V_\gamma(\xk) \to 0\) and \(\xk\to x^\star\in\S^\star\), both Q-superlinearly.
\end{theorem}
In \cref{thm:Korp:LSK:GNEP:superlinear}, superlinearity of the directions can be replaced by
	the weaker condition
\begin{equation}\label{eq:Korp:superlinear:V}
	\lim_{k\to\infty}\frac{V_\gamma\bigl(\mathcal K_\gamma(\xk+d^k)\bigr)}{V_\gamma(\xk)}=0,
\end{equation}
which superlinear directions satisfy but which does not presuppose that \(\seq{\xk}\) converges.
Under \eqref{eq:Korp:superlinear:V} and the bound on \(\|d^k\|\), the conclusions of
	\cref{thm:Korp:LSK:GNEP:superlinear} remain valid, except that the convergence of \(\seq{\xk}\) becomes a
	conclusion and its rate R-superlinear (see \cref{thm:Korp:LSK:ratio}).

\Cref{thm:Korp:LSK:GNEP:superlinear} applies to any directions that are superlinear in the
	classical sense.
For GNEPs, \(R_\gamma\) is in general nonsmooth, so the Dennis-Mor\'e characterization does not
	apply, but regularized semismooth Newton directions satisfy the bound on \(\|d^k\|\) and are
	superlinear whenever \(\xk\to x^\star\), \(R_\gamma\) is semismooth, and every element of \(\partial R_\gamma(x^\star)\)
	is nonsingular \cite[Thms.~7.5.2 and 7.5.8]{facchinei2003finite} (see also
	\cite[Cor.~VI.5]{themelis2019supermann}).
For quasi-Newton directions such as Broyden's, superlinearity is classical when the full steps \(\xk+d^k\) are taken
	\cite{dennis1977quasi}.
For Krasnosel'ski\u{\i}-Mann iterations, the hybrid scheme SuperMann \cite{themelis2019supermann}
	shows that it persists under globalization, since its iterates eventually take these steps.
In \refFastBRR*, the accepted iterate is instead \(\mathcal K_\gamma(\xk+d^k)\), a step of
	\refBRR* from \(\xk+d^k\).
We expect Broyden directions to remain superlinear along these iterates, but proving it is beyond
	the scope of this work.
The same question arises for the type-II Anderson acceleration used in
	\cref{sec:numerics}, which is closely related to Broyden's second method \cite{fang2009two}.

	\section{Convergence analysis}\label{sec:convergence_analysis_a_modified_proximal_type_method}

This section analyzes the forward correction \eqref{eq:Intro:MPPA} and the resolvent correction \eqref{eq:Korp:intro} for finding a point of \(\S^\star\coloneqq\zer T\) in \eqref{eq:VI} with general operators \(A\) and \(\Fdiag\), not only those of a GNEP, so the results of \cref{sec:problem_setup_and_proposed_algorithm} follow as special cases.
Both methods are determined by the choice of the mapping \(\Ftwo\) in \cref{sec:intro:DDPPA}, so the assumptions below are conditions on \eqref{eq:VI} together with this choice.
Throughout this section, we make the following assumption.
\begin{assumption}\label{ass:AnF}
	Problem \eqref{eq:VI} and the mapping \(\Ftwo\) satisfy the following.
	\begin{enumeratass}
		\item\label{ass:AnF:diag} (diagonal representation) \(\Ftwoval{x}{x}=\Fval{x}\) for every \(x\in\R^n\).
		\item\label{ass:AnF:mono} \(A\colon\R^n\rightrightarrows\R^n\) is maximally monotone, and \(\Ftwoval{\cdot}{x}\) is continuous and monotone for all \(x\in\R^n\).
	\end{enumeratass}
\end{assumption}
Its second item makes the parametric operator \(\Ttwoval{x}\) maximally monotone for every \(x\), so its resolvent is single-valued with full domain.
We first study this resolvent and then analyze each method under its own additional assumptions in \cref{sec:conv:proj,sec:conv:Korp}.

	\subsection{The decision-dependent resolvent}\label{sec:conv:resolvent}

We begin by studying the parametric resolvent and the decision-dependent map obtained by
	evaluating it at its own parameter.
The fixed points of this map are the zeros of \(T\), but unlike \(J_{\gamma T}\), it need not be
	nonexpansive.
The next lemma therefore bounds how the parametric resolvent depends on its point and
	parameter, which quantifies the effect of freezing it.
\begin{lemma}[the parametric resolvent]\label{lem:DD:fixed}
	Suppose that \cref{ass:AnF} holds. Let \(x,x',z,z'\in\R^n\) and \(\gamma>0\), and let
		\(p\coloneqq J_{\gamma\Ttwoval{z}}(x)\) and \(p'\coloneqq J_{\gamma\Ttwoval{z'}}(x')\).
	\begin{enumerate}
		\item\label{lem:DD:wp} \(J_{\gamma\Ttwoval{z}}\) is single-valued and has full domain.
		\item\label{lem:DD:fixed:char} The point \(z\) satisfies \(z=J_{\gamma\Ttwoval{z}}(x)\) if
			and only if \(z\in J_{\gamma T}(x)\).
		In particular, the fixed points of \(y\mapsto J_{\gamma\Ttwoval{y}}(y)\) are the points of
			\(\zer T\).
		\item\label{lem:resolvent:fne}
			\(\|p-p'\|\leq\|x-x'\|+\gamma\|\Ftwoval{p'}{z}-\Ftwoval{p'}{z'}\|\).
	\end{enumerate}
	If, in addition, there exists \(L\geq0\) such that \(\|\Ftwoval{w}{y}-\Ftwoval{w}{y'}\|\leq
		L\|y-y'\|\) for all \(w,y,y'\in\R^n\), then
	\begin{enumerate}[resume]
		\item\label{lem:DD:fixed:contr} \(\|p-p'\|\leq\|x-x'\|+\gamma L\|z-z'\|\).
		\item\label{lem:DD:picard} \(z\mapsto J_{\gamma\Ttwoval{z}}(x)\) is \(\gamma L\)-Lipschitz
			continuous and \(y\mapsto J_{\gamma\Ttwoval{y}}(y)\) is \((1+\gamma L)\)-Lipschitz
			continuous.
	\end{enumerate}
\end{lemma}

\Cref{lem:DD:fixed} shows that the proximal point step \(J_{\gamma T}(x)\) is the limit of the
	Banach fixed-point iteration \(z^{j+1}=J_{\gamma\Ttwoval{z^j}}(x)\) from \(z^0=x\), which keeps
	the point \(x\) fixed and updates only the parameter, provided that its coupling bound holds with
	\(\gamma L<1\).
Indeed, the map \(z\mapsto J_{\gamma\Ttwoval{z}}(x)\) is then a \(\gamma L\)-contraction by
	\cref{lem:DD:picard}, and its fixed points are the points of \(J_{\gamma T}(x)\) by
	\cref{lem:DD:fixed:char}, so the Banach fixed point theorem shows that \(J_{\gamma T}(x)\) is a
	singleton and that \(\|z^j-J_{\gamma T}(x)\|\leq(\gamma L)^j\|x-J_{\gamma T}(x)\|\).
With \(x=\xk\), the first iterate \(z^1\) is the decision-dependent resolvent \(\bxk\).
The resolvent correction \eqref{eq:Korp:intro} takes a second step, \(\xk*=z^2\), which deviates
	from the proximal point step by at most \((\gamma L)^2\|\xk-J_{\gamma T}(\xk)\|\).
The forward correction \eqref{eq:Intro:MPPA} instead takes only one step and then corrects
	\(\bxk\) by a forward step, analyzed next.

	\subsection{The forward correction}\label{sec:conv:proj}

This subsection analyzes the forward correction \eqref{eq:Intro:MPPA}, of which \cref{Alg:Rosen} is
	the GNEP instance, under the following assumption.
\begin{assumption}\label{ass:main}
	In addition to \cref{ass:AnF}, problem \eqref{eq:VI} satisfies the following.
	\begin{enumeratass}
		\item\label{ass:T} The operator \(T\) is maximally monotone, and \(\S^\star\) is nonempty. 
		\item\label{ass:F:2} (coupling bound)
		There exists \(L\geq0\) such that \(\|\Ftwoval{z}{x}-\Ftwoval{z}{z}\|\leq L\|x-z\|\) for all
			\(x,z\in\R^n\).
	\end{enumeratass}
\end{assumption}
The forward step of \eqref{eq:Intro:MPPA} moves \(\bxk\) along the coupling discrepancy,
	since \eqref{eq:Intro:MPPA:2} and
	\eqref{eq:Intro:residual} give
\begin{equation}\label{eq:proj:move}
	\xk*-\bxk=\gamma\bigl(\Ftwoval{\bxk}{\xk}-\Ftwoval{\bxk}{\bxk}\bigr).
\end{equation}
The coupling therefore enters the analysis only through this discrepancy, and the next lemma shows that it controls the only
	term that can increase the distance from \(\xk*\) to \(\S^\star\).
\begin{lemma}\label{lem:resolvent}
	Suppose that \cref{ass:AnF,ass:T} hold, and consider one step of \eqref{eq:Intro:MPPA} from \(\xk\) with stepsize \(\gamma>0\).
	Then the residual \eqref{eq:Intro:residual} satisfies \(\Resval\in T(\bxk)\), and for every \(x^\star\in\S^\star\), the following hold.
	\begin{enumerate}
		\item\label{lem:resolvent:K}
			\(\|\xk*-x^\star\|^2\leq\|\xk-x^\star\|^2-\|\xk-\bxk\|^2+\gamma^2\|\Ftwoval{\bxk}{\xk}-\Ftwoval{\bxk}{\bxk}\|^2\).
	\end{enumerate}
	If, in addition, \cref{ass:F:2} holds, then
	\begin{enumerate}[resume]
		\item\label{lem:resolvent:L} \(\|\xk*-\bxk\|\leq\gamma L\|\xk-\bxk\|\) and \((1-\gamma
			L)\|\xk-\bxk\|\leq\gamma\|\Resval\|\leq(1+\gamma L)\|\xk-\bxk\|\).
	\end{enumerate}
\end{lemma}
\begin{proof}
	By definition, \(\tfrac1{\gamma}(\xk-\bxk)-\Ftwoval{\bxk}{\xk}\in A(\bxk)\), and adding
		\(\Fval{\bxk}\) gives \(\Resval\in T(\bxk)\).

	\ref{lem:resolvent:K}:
	Let \(x^\star\in\S^\star\).
	Expanding \(\|\xk*-x^\star\|^2\) and \(\|\xk-x^\star\|^2\) around \(\bxk\) and using
		\(\xk-\xk*=\gamma\Resval\) give
	\[
		\|\xk*-x^\star\|^2
		=
		\|\xk-x^\star\|^2-\|\xk-\bxk\|^2+\|\xk*-\bxk\|^2-2\gamma\langle\Resval,\bxk-x^\star\rangle.
	\]
	The inner product is nonnegative by monotonicity of \(T\), since \(\Resval\in T(\bxk)\) and
		\(0\in T(x^\star)\), so \eqref{eq:proj:move} gives the claim.

	\ref{lem:resolvent:L}:
	By \eqref{eq:proj:move} and \cref{ass:F:2}, \(\|\xk*-\bxk\|\leq\gamma L\|\xk-\bxk\|\), and the
		bounds on \(\gamma\|\Resval\|\) follow from \(\gamma\Resval=(\xk-\bxk)-(\xk*-\bxk)\) and the
		triangle inequality.
\end{proof}
The next theorem states the Fej\'er inequality given by the two parts of \cref{lem:resolvent}.
\begin{theorem}\label{thm:main}
	Suppose that \cref{ass:main} holds, and consider \eqref{eq:Intro:MPPA} with a
		constant stepsize \(\gamma>0\).
	\begin{enumerate}
		\item\label{thm:main:Fejer} For every \(k\in\N\) and \(x^\star\in\S^\star\),
			\(\|\xk*-x^\star\|^2\leq\|\xk-x^\star\|^2-(1-\gamma^2L^2)\|\xk-\bxk\|^2\).
	\end{enumerate}
	If, in addition, \(\gamma<1/L\), then
	\begin{enumerate}[resume]
		\item\label{thm:main:bounded} \(\seq{\xk}\) is Fej\'er monotone with respect to
			\(\S^\star\), and
			\(\sum_{k\in\N}\|\xk-\bxk\|^2\leq\dist(x^0,\S^\star)^2/(1-\gamma^2L^2)\).
		\item\label{thm:main:rate} \(\min_{0\leq
			k<K}\|\Resval\|^2\leq\theta_\gamma\dist(x^0,\S^\star)^2/(\gamma^2K)\) for every
			\(K\geq1\), where \(\theta_\gamma\coloneqq\tfrac{1+\gamma L}{1-\gamma L}\).
		\item\label{thm:main:sequential} \(\seq{\xk}\) and \(\seq{\bxk}\) converge to some
			\(x^\star\in\S^\star\).
	\end{enumerate}
\end{theorem}

Two features of \cref{lem:resolvent} extend the forward correction beyond the constant stepsize.
Because the last term in \cref{lem:resolvent:K} can be evaluated, a backtracking linesearch on a
	test that bounds it replaces the constant stepsize when \(L\) is unknown or the bound holds only
	on compact sets (see \arxref{sec:appendix:backtracking:proj}).
Because \(\Resval\in T(\bxk)\), the update \eqref{eq:Intro:MPPA:2} is also a relaxed projection onto
	a halfspace that separates \(\xk\) from \(\S^\star\), which extends the method to inexact
	solutions of \eqref{eq:Intro:MPPA:1} under a relative error criterion, with no externally
	prescribed tolerance sequence (see \arxref{sec:inexact}).
\begin{remark}[relation to known methods]\label{rem:connection:PPA:FBF}
	\begin{enumerate}
		\item (Proximal point method)
		If \(\Ftwoval{y}{x}=\Fval{y}\), then \(\Ttwoval{x}=T\) and \(\Resval=\tfrac1{\gamma}(\xk-\bxk)\), so the method is the proximal point method \(\xk*=\bxk=J_{\gamma T}(\xk)\).
		\item (Tseng's method) If \(\Ftwoval{y}{x}=\Fval{x}\), then \(\bxk=J_{\gamma A}(\xk-\gamma\Fval{\xk})\) and \(\xk*=\bxk-\gamma\bigl(\Fval{\bxk}-\Fval{\xk}\bigr)\), which is Tseng's forward-backward-forward method \cite{tseng2000modified}.
		\item\label{rem:NOFOB} (Nonlinear kernel) With
			the kernel \(M_k\coloneqq\gamma^{-1}\id+\Ftwoval{\cdot}{\xk}-\Fdiag\), the
			decision-dependent resolvent reads \(\bxk=(M_k+T)^{-1}M_k\xk\), and
			\(M_k\xk-M_k\bxk=\Resval\).
		Hence \eqref{eq:Intro:MPPA} can be viewed as an instance of the nonlinear forward-backward
			method with projection correction (NOFOB) of \cite{giselsson2021nonlinear} with kernel
			\(M_k\).
		The general analysis of \cite{giselsson2021nonlinear} is stated for kernels that
			are strongly monotone and Lipschitz continuous \cite[Assump.~3.2]{giselsson2021nonlinear}.
		For the particular kernel \(M_k\) above, \cref{thm:main} needs neither property, since
			\cref{ass:F:2} with \(\gamma L<1\) gives the coercivity inequality \(\langle
			M_k\xk-M_k\bxk,\xk-\bxk\rangle\geq\tfrac{1-\gamma L}{\gamma}\|\xk-\bxk\|^2\) at the
			pairs \((\xk,\bxk)\) (see \cref{lem:resolvent:L}).
	\end{enumerate}
\end{remark}

	\subsection{The resolvent correction}\label{sec:conv:Korp}

For \eqref{eq:Korp:intro}, we first establish a Fej\'er inequality.
We then show that an evaluable gap function decreases along the iterates.
Together, the two estimates give a last-iterate rate.
The analysis requires the following assumption.
\begin{assumption}\label{ass:Korp:gen}
	In addition to \cref{ass:AnF}, problem \eqref{eq:VI} satisfies the following.
	\begin{enumeratass}
		\item\label{ass:Korp:gen:g} \(A=\partial g\) for a proper, lower semicontinuous, and convex
			function \(g:\R^n\to\Rinf\).
		\item\label{ass:Korp:gen:phi} There exists \(\Psi:\R^n\times\R^n\to\R\) such that, for every
			\(x\in\R^n\), \(\Psi(x,x)=0\) and \(\Psi(x,\cdot)\) is concave and differentiable with
			gradient \(-\Ftwoval{\cdot}{x}\).
		\item\label{ass:Korp:gen:Lc} (coupling bound) There exists \(L\geq0\) such that
			\(\|\Ftwoval{w}{y}-\Ftwoval{w}{y'}\|\leq L\|y-y'\|\) for all \(w,y,y'\in\R^n\).
		\item\label{ass:Korp:gen:E} (linearization condition) \(E(x,y)\geq0\) for all \(x,y\in\dom g\), where
		\[
			E(x,y)\coloneqq\Psi(x,y)-\langle\Fval{y},x-y\rangle.
		\]
		\item\label{ass:Korp:gen:S} The set \(\S^\star\) is nonempty.
	\end{enumeratass}
\end{assumption}
\Cref{ass:Korp:gen:g} restricts \(A\) to subdifferentials.
This cannot be relaxed to a general maximally monotone \(A\), as already for Korpelevich's
	method (the explicit case \(\Ftwoval{y}{x}=\Fval{x}\)) both the convergence of
	\eqref{eq:Korp:intro} and its Lyapunov analysis fail for some maximally monotone \(A\)
	\cite[Ex.~B.2]{upadhyaya2026lyapunov}.

\Cref{ass:Korp:gen:phi} is a condition on \(\Ftwo\) alone, since once \(\Ftwo\) is chosen, there is
	no choice left in \(\Psi\).
Indeed, since \(\Psi(x,x)=0\), integrating the gradient along the segment from \(x\) to \(y\) gives
	\(\Psi(x,y)=\int_0^1\langle\Ftwoval{x+t(y-x)}{x},x-y\rangle\,dt\), so \(\Psi\), and hence \(E\)
	and the gap function below, are determined by \(\Ftwo\).

\Cref{ass:Korp:gen:g,ass:Korp:gen:phi} imply \cref{ass:AnF:mono}, since \(\partial g\) is maximally monotone and \(\Ftwoval{\cdot}{x}\), as the gradient of the convex differentiable function \(-\Psi(x,\cdot)\), is continuous and monotone.
Hence, of \cref{ass:AnF}, only \cref{ass:AnF:diag} adds to \cref{ass:Korp:gen}.
\Cref{ass:Korp:gen:Lc} strengthens the coupling bound of \cref{ass:F:2}, which is its special case \(w=y'\), by requiring it uniformly in the first argument.
\arxref{sec:appendix:backtracking:Korp} extends \eqref{eq:Korp:intro} by a backtracking linesearch on the stepsize to the case where this bound holds only locally.

By definition of \(E\),
\begin{equation}\label{eq:Korp:E:id}
	E(x,y)=\langle\Fval{x}-\Fval{y},x-y\rangle-\bigl(\langle\Fval{x},x-y\rangle-\Psi(x,y)\bigr),
\end{equation}
where the term in parentheses is nonnegative, since \(\Psi(x,\cdot)\) is concave with \(\Psi(x,x)=0\) and gradient \(-\Fval{x}\) at \(x\).
So \cref{ass:Korp:gen:E} asks that the first term, which is nonnegative when \(\Fdiag\) is monotone, dominate this term, which measures the curvature of \(\Psi(x,\cdot)\).
In the explicit case, \(\Psi(x,\cdot)\) is affine, so this term vanishes and
	\cref{ass:Korp:gen:E} reduces to monotonicity of \(\Fdiag\) on \(\dom g\).
Beyond this case, \cref{prop:Korp:E:gen} gives sufficient conditions (see also \cref{prop:Korp:E} and the discussion after it for GNEPs).
\begin{remark}\label{rem:Korp:potential}
	\Cref{ass:Korp:gen:phi} requires \(\Ftwoval{\cdot}{x}\) to be a gradient, so a gradient part of \(\Fdiag\) may be treated implicitly, but a non-gradient part must be treated explicitly.
	GNEPs satisfy this requirement, since \(\Ftwoval{\cdot}{x}\) is the gradient of \(y\mapsto\sum_{i\in[N]}f_i(y_i,\without{x}{i})\).
	Another example is \(\Fdiag=\nabla\varphi+G\) with \(\varphi\) convex and differentiable and \(G\) monotone.
	The choice \(\Ftwoval{y}{x}=\nabla\varphi(y)+G(x)\) treats \(\nabla\varphi\) implicitly and satisfies \cref{ass:Korp:gen:phi} with \(\Psi(x,y)=\varphi(x)-\varphi(y)+\langle G(x),x-y\rangle\).
	The coupling bound then involves only \(G\), so the stepsize does not depend on the curvature of \(\varphi\).
	\Cref{ass:Korp:gen:phi} excludes the fully implicit choice \(\Ftwoval{y}{x}=\Fval{y}\) when \(\Fdiag\) is not a gradient.
	This case needs no separate analysis, since with this choice both methods reduce to the proximal point method \(\xk*=J_{\gamma T}(\xk)\), whose convergence is classical.
\end{remark}

	\subsubsection{The regularized gap function}\label{sec:Korp:V}

For \(\gamma>0\), the regularized gap function is
\begin{equation}\label{eq:Korp:V}
	V_\gamma(x)\coloneqq\sup_{y\in\R^n}\set{\Psi(x,y)+g(x)-g(y)-\tfrac1{2\gamma}\|x-y\|^2},
	\qquad
	x\in\dom g.
\end{equation}
As the next remark shows, \eqref{eq:Korp:V} extends known gap functions.
\begin{remark}[known gap functions]\label{rem:Korp:V:instances}
	\begin{enumerate}
		\item (GNEPs) For \eqref{eq:Rosen_intro}, \(\Psi\) is the Nikaido-Isoda function
			\(\Psi(x,y)=\sum_{i\in[N]}\bigl(f_i(x)-f_i(y_i,\without{x}{i})\bigr)\) and
			\(g=\indicator_X\).
		Each \(f_i\) is convex and differentiable in its own variable (see \cref{ass:main:GNEP:cvx}), so \(\Psi(x,\cdot)\) is concave with gradient \(-\Ftwoval{\cdot}{x}\) for \(\Ftwo\) as in \eqref{eq:F:xy}.
		Since also \(\Psi(x,x)=0\), \cref{ass:Korp:gen:phi} holds.
		With this \(\Psi\) and \(g\), \eqref{eq:Korp:V} is the regularized gap function \eqref{eq:Vgamma} of
			\cite{vonheusinger2009optimization}, and \eqref{eq:Korp:intro} is \cref{Alg:Korp}.
		\item\label{rem:Korp:V:instances:explicit} (Explicit case)
		If \(\Ftwoval{y}{x}=\Fval{x}\), then \eqref{eq:Korp:intro} is Korpelevich's method \(\bxk=\prox_{\gamma g}(\xk-\gamma\Fval{\xk})\), \(\xk*=\prox_{\gamma g}(\xk-\gamma\Fval{\bxk})\).
		In this case, \(\Psi(x,y)=\langle\Fval{x},x-y\rangle\), so for \(g=\indicator_X\), \eqref{eq:Korp:V} is the regularized gap function \(V_\gamma(x)=\max_{y\in X}\set{\langle\Fval{x},x-y\rangle-\tfrac1{2\gamma}\|x-y\|^2}\) of \cite{fukushima1992equivalent}.
	\end{enumerate}
\end{remark}

Our analysis of \eqref{eq:Korp:intro} rests on the function
\begin{equation}\label{eq:Korp:h}
	h_x\coloneqq g-\Psi(x,\cdot),
	\qquad
	x\in\R^n.
\end{equation}
Since \(g\) is proper, lower semicontinuous, and convex, and \(\Psi(x,\cdot)\) is concave and differentiable, \(h_x\) is proper, lower semicontinuous, and
	convex for every \(x\in\R^n\), \(\Ttwoval{x}=\partial h_x\), and
	\(J_{\gamma\Ttwoval{x}}=\prox_{\gamma h_x}\).
Since \(h_x(x)=g(x)\), \eqref{eq:Korp:V} reads
\begin{equation}\label{eq:Korp:V:max}
	V_\gamma(x)=\sup_{y\in\R^n}\set{h_x(x)-h_x(y)-\tfrac1{2\gamma}\|x-y\|^2}=h_x(x)-h_x(\bar x)-\tfrac1{2\gamma}\|x-\bar x\|^2,
	\qquad
	x\in\dom g,
\end{equation}
where \(\bar x\coloneqq J_{\gamma\Ttwoval{x}}(x)=\prox_{\gamma h_x}(x)\) is the unique maximizer.
The subgradient inequality of \(h_x\) shows that \(V_\gamma\) is a merit function for \eqref{eq:VI} on \(\dom g\) as we show next.

\begin{lemma}\label{lem:Korp:V}
	Suppose that \cref{ass:Korp:gen:g,ass:Korp:gen:phi} hold, and let \(\gamma>0\), \(x\in\dom g\),
		and \(\bar x=J_{\gamma\Ttwoval{x}}(x)\).
	\begin{enumerate}
		\item\label{lem:Korp:V:lb}\label{lem:Korp:V:ub} \(V_\gamma(x)\geq\tfrac1{2\gamma}\|x-\bar
			x\|^2\), and \(V_\gamma(x)\leq\tfrac\gamma2\|\zeta\|^2\) for every
			\(\zeta\in\Fval{x}+\partial g(x)\).
		\item\label{lem:Korp:V:zero} \(V_\gamma(x)=0\) if and only if \(x\in\S^\star\).
	\end{enumerate}
\end{lemma}
\begin{proof}
	\ref{lem:Korp:V:lb}:
	Since \(\tfrac1\gamma(x-\bar x)\in\partial h_x(\bar x)\), \(h_x(x)-h_x(\bar
		x)\geq\tfrac1\gamma\|x-\bar x\|^2\), and the lower bound follows from \eqref{eq:Korp:V:max}.
	For the upper bound, since \(\zeta\in\partial h_x(x)\),
		\(h_x(x)-h_x(y)\leq\langle\zeta,x-y\rangle\) for every \(y\), and
		\(\langle\zeta,x-y\rangle-\tfrac1{2\gamma}\|x-y\|^2\leq\tfrac\gamma2\|\zeta\|^2\).

	\ref{lem:Korp:V:zero}:
	By \eqref{eq:Korp:V:max} and \ref{lem:Korp:V:lb}, \(V_\gamma(x)=0\) if and only if \(x=\bar x\),
		that is, \(0\in\partial h_x(x)=\Fval{x}+\partial g(x)\).
\end{proof}
\begin{remark}[connection to proximal envelopes]\label{rem:Korp:V:envelope}
	By \eqref{eq:Korp:V:max}, \(V_\gamma(x)\) is the value of \(h_x\) at \(x\) minus the value of its Moreau envelope at \(x\).
	This is not a classical Moreau envelope, however, since the function \(h_x\) itself changes with \(x\).
	Consider the minimization of \(\varphi+g\) with \(\varphi\) convex and differentiable, that is, \eqref{eq:VI} with \(A=\partial g\) and \(\Fdiag=\nabla\varphi\).
	\begin{enumerate}
		\item (Fully implicit case) If \(\Ftwoval{y}{x}=\nabla\varphi(y)\), then \(\Psi(x,y)=\varphi(x)-\varphi(y)\), so \(h_x=\varphi+g-\varphi(x)\) depends on \(x\) only through a constant.
		Hence \(\bar x\) is the proximal point step, and \(V_\gamma(x)\) is the gap between \(\varphi+g\) and its Moreau envelope.
		\item (Explicit case) If \(\Ftwoval{y}{x}=\nabla\varphi(x)\), then \(\Psi(x,y)=\langle\nabla\varphi(x),x-y\rangle\), so \(h_x(y)=g(y)+\langle\nabla\varphi(x),y-x\rangle\).
		Hence \(\bar x\) is the proximal gradient step, and \(V_\gamma(x)\) is the gap between \(\varphi+g\) and its forward-backward envelope \cite{themelis2018forward,stella2017simple}.
	\end{enumerate}
	For GNEPs, \eqref{eq:Vgamma} reads
	\[
		V_\gamma(x)=\sum_{i\in[N]}f_i(x)-\min_{y\in X}\set{\sum_{i\in[N]}f_i(y_i,\without{x}{i})+\tfrac1{2\gamma}\|x-y\|^2},
	\]
	where the role of the envelope is played by the Moreau envelope of the players' total cost with the rivals' variables fixed at \(x\).
\end{remark}

	\subsubsection{Fej\'er monotonicity}\label{sec:Korp:Fejer}

For \(\gamma>0\) and \(y\in\R^n\), let
\begin{equation}\label{eq:Korp:K}
	\bar y\coloneqq J_{\gamma\Ttwoval{y}}(y),
	\qquad
	\mathcal K_\gamma(y)\coloneqq J_{\gamma\Ttwoval{\bar y}}(y),
\end{equation}
which are well defined by \cref{lem:DD:wp}.
Then \eqref{eq:Korp:intro} is the fixed-point iteration \(\xk*=\mathcal K_\gamma(\xk)\), with
	\(\bxk\) the intermediate point \(\bar y\) at \(y=\xk\).
For GNEPs, \(J_{\gamma\Ttwoval{z}}(y)=p_\gamma(y,z)\), so \(\mathcal K_\gamma\) is the map of
	\cref{sec:Korp:fast}.
The next lemma is the counterpart for \eqref{eq:Korp:intro} of the Fej\'er inequality of the forward correction (see \cref{thm:main:Fejer}).
It holds without the linearization condition, up to the additional term \(E(\bxk,x^\star)\).
\begin{lemma}\label{prop:Korp:Fejer}\label{prop:Korp:Fejer:ineq}\label{lem:Korp:K:Fejer}
	Suppose that \cref{ass:Korp:gen:g,ass:Korp:gen:phi,ass:Korp:gen:Lc} hold, and consider one step
		of \eqref{eq:Korp:intro} from \(\xk\) with stepsize \(\gamma>0\).
	Then, for every \(x^\star\in\S^\star\),
	\begin{equation}\label{eq:Korp:Fejer}
		\|\xk*-x^\star\|^2
		\leq
		\|\xk-x^\star\|^2-(1-\gamma^2L^2)\|\xk-\bxk\|^2-2\gamma E(\bxk,x^\star).
	\end{equation}
\end{lemma}
\begin{proof}
	By \eqref{eq:Korp:K}, \(\bxk=\prox_{\gamma h_{\xk}}(\xk)\) and \(\xk*=\prox_{\gamma
		h_{\bxk}}(\xk)\).
	Hence \(\tfrac1\gamma(\xk-\bxk)\in\partial h_{\xk}(\bxk)\) and
		\(\tfrac1\gamma(\xk-\xk*)\in\partial h_{\bxk}(\xk*)\), so the subgradient inequalities
		at \(\xk*\) and at \(x^\star\), respectively, give
	\begin{equation}\label{eq:Korp:sub}
		\langle \xk-\bxk,\xk*-\bxk\rangle\leq\gamma\bigl(h_{\xk}(\xk*)-h_{\xk}(\bxk)\bigr),
		\quad
		\langle \xk-\xk*,x^\star-\xk*\rangle\leq\gamma\bigl(h_{\bxk}(x^\star)-h_{\bxk}(\xk*)\bigr).
	\end{equation}
	Hence
	\begin{align*}
		\langle \xk-\xk*,\bxk-x^\star\rangle
		&=
		\langle \xk-\xk*,\xk*-x^\star\rangle-\langle \xk-\bxk,\xk*-\bxk\rangle+\|\xk*-\bxk\|^2
		\\
		&\geq
		\|\xk*-\bxk\|^2+\gamma\bigl(h_{\xk}(\bxk)-h_{\xk}(\xk*)+h_{\bxk}(\xk*)-h_{\bxk}(x^\star)\bigr),
	\end{align*}
	where the inequality follows by adding the two subgradient inequalities above.
	By \eqref{eq:Korp:h}, the values of \(g\) at \(\xk*\) cancel in the bracket, and
		\(-\Fval{x^\star}\in\partial g(x^\star)\) since \(x^\star\in\S^\star\), so
	\[
		h_{\xk}(\bxk)-h_{\xk}(\xk*)+h_{\bxk}(\xk*)-h_{\bxk}(x^\star)
		=
		g(\bxk)-g(x^\star)+\Psi(\bxk,x^\star)-\Delta_k
		\geq
		E(\bxk,x^\star)-\Delta_k,
	\]
	where \(\Delta_k\coloneqq\Psi(\xk,\bxk)-\Psi(\xk,\xk*)+\Psi(\bxk,\xk*)\), and the inequality follows from the subgradient inequality of \(g\) at \(x^\star\) and the definition of \(E\).
	Expanding \(\|\xk*-x^\star\|^2\) and \(\|\xk-x^\star\|^2\) around \(\bxk\) and inserting the last two bounds gives
	\begin{align}
		\|\xk*-x^\star\|^2
		={}&
		\|\xk-x^\star\|^2-\|\xk-\bxk\|^2+\|\xk*-\bxk\|^2-2\langle \xk-\xk*,\bxk-x^\star\rangle
		\nonumber
		\\
		\leq{}&
		\|\xk-x^\star\|^2-\|\xk-\bxk\|^2-\|\xk*-\bxk\|^2+2\gamma\Delta_k-2\gamma E(\bxk,x^\star).
		\label{eq:Korp:dist}
	\end{align}
	Since \(\Psi(\bxk,\bxk)=0\), \(\Delta_k\) is the increment from \(\xk*\) to \(\bxk\) of the differentiable function \(w\mapsto\Psi(\xk,w)-\Psi(\bxk,w)\), whose gradient at \(w\) is \(\Ftwoval{w}{\bxk}-\Ftwoval{w}{\xk}\).
	By the mean value theorem, there exists \(\xi^k\) on the segment between these two points such that
	\begin{align*}
		\Delta_k
		={}&
		\langle\Ftwoval{\xi^k}{\bxk}-\Ftwoval{\xi^k}{\xk},\bxk-\xk*\rangle
		\\
		\leq{}&
		L\|\xk-\bxk\|\|\xk*-\bxk\|
		\leq{}
		\tfrac1{2\gamma}\|\xk*-\bxk\|^2+\tfrac{\gamma L^2}2\|\xk-\bxk\|^2,
	\end{align*}
	where the inequalities follow from \cref{ass:Korp:gen:Lc} and Young's inequality.
	Substituting this bound into \eqref{eq:Korp:dist} cancels the term \(\|\xk*-\bxk\|^2\) and
		gives \eqref{eq:Korp:Fejer}.
\end{proof}

In the explicit case \(\Ftwoval{y}{x}=\Fval{x}\), \(E(\bxk,x^\star)\geq0\) by monotonicity of
	\(\Fdiag\), so \eqref{eq:Korp:Fejer} without this term is the Fej\'er inequality of
	Korpelevich's method \cite{korpelevich1976extragradient}.

\begin{theorem}\label{thm:Korp:conv}
	Suppose that \cref{ass:Korp:gen} holds, and consider the iterates of \eqref{eq:Korp:intro} with a constant stepsize \(\gamma>0\).
	Then \cref{thm:main:Fejer} holds, and if \(\gamma\in(0,1/L)\), then the remaining claims of \cref{thm:main} hold with \(\gamma^{-1}(\xk-\bxk)\) in place of \(\Resval\) and \(1/(1-\gamma^2L^2)\) in place of \(\theta_\gamma\).
\end{theorem}

	\subsubsection{The descent inequality and a last-iterate rate}\label{sec:Korp:rate}

The next lemma shows that one step of \eqref{eq:Korp:intro} from any point \(y\) makes \(V_\gamma\)
	small when the residual \(\|y-\bar y\|\) or the distance from \(y\) to \(\S^\star\) is small,
	and that this step is Lipschitz continuous in \(y\).
\begin{lemma}\label{lem:Korp:K}
	Suppose that \cref{ass:Korp:gen:g,ass:Korp:gen:phi,ass:Korp:gen:Lc} hold, and let
		\(\gamma>0\), \(y\in\R^n\), and \(\bar y\) and \(\mathcal K_\gamma(y)\) be as in
		\eqref{eq:Korp:K}.
	\begin{enumerate}
		\item\label{lem:Korp:K:global} \(\|\mathcal K_\gamma(y)-\bar y\|\leq\gamma L\|y-\bar y\|\)
			and \(V_\gamma(\mathcal K_\gamma(y))\leq c_\gamma\|y-\bar y\|^2\) with
			\(c_\gamma\coloneqq\tfrac{(1+\gamma L+\gamma^2L^2)^2}{2\gamma}\).
		\item\label{lem:Korp:K:dist} \(V_\gamma(\mathcal K_\gamma(y))\leq c_\gamma(2+\gamma
			L)^2\|y-x^\star\|^2\) for every \(x^\star\in\S^\star\).
		\item\label{lem:Korp:K:Lip} \(\|\mathcal K_\gamma(y)-\mathcal K_\gamma(y')\|\leq(1+\gamma
			L+\gamma^2L^2)\|y-y'\|\) for every \(y'\in\R^n\).
	\end{enumerate}
\end{lemma}
The next theorem shows that \(V_\gamma\) decreases along \eqref{eq:Korp:intro}.
Combined with \cref{lem:Korp:K:global} and the Fej\'er inequality \eqref{eq:Korp:Fejer}, this
	descent gives a last-iterate rate.
\begin{theorem}\label{thm:Korp:descent}
	Suppose that \cref{ass:Korp:gen} holds, and let \(\seq{\xk,\bxk}\) be generated by
		\eqref{eq:Korp:intro} with \(x^0\in\dom g\) and \(\gamma\in(0,1/L)\).
	Then, for every \(k\in\N\)\ and \(c_\gamma\) as in \cref{lem:Korp:K:global}, the following hold.
	\begin{enumerate}
		\item\label{thm:Korp:descent:ineq} \(V_\gamma(\xk*)\leq
			V_\gamma(\xk)-\tfrac{1-\gamma^2L^2}{2\gamma}\|\xk*-\bxk\|^2\).
		\item\label{thm:Korp:rate} \(\tfrac1{2\gamma}\|\xk-\bxk\|^2\leq
			V_\gamma(\xk)\leq\frac{c_\gamma}{1-\gamma^2L^2}\,\frac{\dist(x^0,\S^\star)^2}{k}\) if \(k\geq1\), and \(V_\gamma(\xk)=o(1/k)\).%
	\end{enumerate}
\end{theorem}
\begin{proof}
	\ref{thm:Korp:descent:ineq}:
	Since \(x^0\in\dom g\) and \(\xk\in\dom\partial g\) for \(k\geq1\), \(V_\gamma\) is defined at all iterates.
	Let \(\zeta\coloneqq\tfrac1\gamma(\xk-\xk*)+\Fval{\xk*}-\Ftwoval{\xk*}{\bxk}\).
	By \eqref{eq:Korp:intro}, \(\zeta-\Fval{\xk*}\in\partial g(\xk*)\), so \cref{lem:Korp:V:ub} and the subgradient inequality of \(g\) give
	\begin{equation}\label{eq:Korp:descent:zeta}
		V_\gamma(\xk*)\leq\tfrac\gamma2\|\zeta\|^2,
		\qquad
		g(\xk)-g(\xk*)\geq\langle\zeta-\Fval{\xk*},\xk-\xk*\rangle.
	\end{equation}
	By \eqref{eq:Korp:V:max} and the first inequality in \eqref{eq:Korp:sub},
	\begin{align*}
		V_\gamma(\xk)
		&=
		h_{\xk}(\xk)-h_{\xk}(\bxk)-\tfrac1{2\gamma}\|\xk-\bxk\|^2
		\\
		&\geq
		h_{\xk}(\xk)-h_{\xk}(\xk*)+\tfrac1\gamma\langle\xk-\bxk,\xk*-\bxk\rangle-\tfrac1{2\gamma}\|\xk-\bxk\|^2
		\\
		&=
		g(\xk)-g(\xk*)+\Psi(\xk,\xk*)+\tfrac1{2\gamma}\|\xk*-\bxk\|^2-\tfrac1{2\gamma}\|\xk-\xk*\|^2
		\\
		&\geq
		E(\xk,\xk*)+\langle\zeta,\xk-\xk*\rangle+\tfrac1{2\gamma}\|\xk*-\bxk\|^2-\tfrac1{2\gamma}\|\xk-\xk*\|^2,
	\end{align*}
	where the second equality follows from \eqref{eq:Korp:h}, and the last inequality follows from the second inequality in \eqref{eq:Korp:descent:zeta} and the definition of \(E\).
	Combining this with the first inequality in \eqref{eq:Korp:descent:zeta} gives
	\begin{align}
		V_\gamma(\xk*)
		&\leq
		V_\gamma(\xk)+\tfrac\gamma2\|\zeta\|^2-\langle\zeta,\xk-\xk*\rangle+\tfrac1{2\gamma}\|\xk-\xk*\|^2-\tfrac1{2\gamma}\|\xk*-\bxk\|^2-E(\xk,\xk*)
		\nonumber
		\\
		&=
		V_\gamma(\xk)+\tfrac\gamma2\|\Ftwoval{\xk*}{\bxk}-\Ftwoval{\xk*}{\xk*}\|^2-\tfrac1{2\gamma}\|\xk*-\bxk\|^2-E(\xk,\xk*).
		\label{eq:Korp:descent:gen}
	\end{align}
	The equality follows by completing the square and the definition of \(\zeta\).
	Since \(E(\xk,\xk*)\geq0\) by \cref{ass:Korp:gen:E} and \(\|\Ftwoval{\xk*}{\bxk}-\Ftwoval{\xk*}{\xk*}\|\leq L\|\xk*-\bxk\|\) by \cref{ass:Korp:gen:Lc}, \eqref{eq:Korp:descent:gen} gives the claim.

	\ref{thm:Korp:rate}:
	By \cref{lem:Korp:K:global} with \(y=\xk\), \(V_\gamma(\xk*)\leq c_\gamma\|\xk-\bxk\|^2\).
	Since \(E(\bxk,x^\star)\geq0\) by \cref{ass:Korp:gen:E}, \eqref{eq:Korp:Fejer} then gives, for
		every \(x^\star\in\S^\star\),%
	\begin{equation}\label{eq:Korp:Fejer:V}
		\|\xk*-x^\star\|^2
		\leq
		\|\xk-x^\star\|^2-\tfrac{1-\gamma^2L^2}{c_\gamma}V_\gamma(\xk*).
	\end{equation}
	Since \(\seq{V_\gamma(\xk)}\) is nonincreasing by \ref{thm:Korp:descent:ineq}, telescoping \eqref{eq:Korp:Fejer:V} gives the upper bound and \(V_\gamma(\xk)=o(1/k)\), and the lower bound is \cref{lem:Korp:V:lb}.
\end{proof}

\begin{remark}[the explicit case]\label{rem:Korp:explicit}
	In the explicit case \(\Ftwoval{y}{x}=\Fval{x}\), \eqref{eq:Korp:intro} is Korpelevich's
		method for \(0\in\Fval{x}+\partial g(x)\), and \cref{ass:Korp:gen:E} is monotonicity of
		\(\Fdiag\) on \(\dom g\).
	For this method with general \(g\), \cite{upadhyaya2026lyapunov} identified a Lyapunov function
		\(\mathcal V\) that decreases at the rate \(o(1/k)\)
		\cite[Thm.~2.2, Cor.~2.5]{upadhyaya2026lyapunov}.
	\Cref{thm:Korp:descent} shows that \(V_\gamma\), which in this case is the function of \cref{rem:Korp:V:instances:explicit}, is an alternative to \(\mathcal V\) that decreases along this method at the same rate.
	The two functions are equivalent up to constants and a shift by one iteration (see
		\arxref{prop:gap:compare}).
	For \(g=0\), \(V_\gamma=\tfrac\gamma2\|\Fdiag\|^2\), so \(\|\Fdiag\|\) decreases along
		Korpelevich's method and \(\|\Fval{\xk}\|^2=o(1/k)\). This monotonicity was shown
		in \cite[Lem.~3.2]{gorbunov2022extragradient} for \(\gamma\leq1/(\sqrt2L)\) with the rate
		\(O(1/k)\) \cite[Thm.~3.3]{gorbunov2022extragradient}, and then in
		\cite[Thm.~1]{cai2022tight} for \(\gamma\in(0,1/L)\).
\end{remark}

	\subsection{Convergence of the linesearch with fast directions}\label{sec:Korp:LS}

\Cref{Alg:Korp:LS:K} does not depend on the GNEP structure, so we analyze it with \(\dom g\) in place of \(X\), \(J_{\gamma\Ttwoval{z}}(y)\) in place of \(p_\gamma(y,z)\), and the regularized gap function \eqref{eq:Korp:V} in place of \eqref{eq:NI:Vgamma}, and with \(\nu\in(0,1)\) and \(\gamma\in(0,\nu/L]\) as in its initialization.
Under \cref{ass:Korp:gen}, we prove global convergence and eventual acceptance of superlinear directions.

Both tests of \cref{Alg:Korp:LS:K} ensure that \(\seq{V_\gamma(\xk)}\) is nonincreasing.
The nominal step also satisfies the Fej\'er inequality of \cref{prop:Korp:Fejer}, but a step along a direction need not, so the next theorem requires the directions to be summable.%

\begin{theorem}\label{thm:Korp:LSK}\label{thm:Korp:LSK:global}
	Suppose that \cref{ass:Korp:gen} holds, let \(\seq{\xk}\) be generated by \cref{Alg:Korp:LS:K},
		and suppose that \(\seq{\|d^k\|}\) is bounded and
		\(\sum_{k\in\N}\tau_k\|d^k\|<\infty\) (in particular, if \(\sum_{k\in\N}\|d^k\|<\infty\)).
	Then \(\seq{V_\gamma(\xk)}\) is nonincreasing, and \(\seq{\xk}\) and \(\seq{\bxk}\) converge to
		some \(x^\star\in\S^\star\).
\end{theorem}

Since the test of \cref{Alg:Korp:LS:K} measures progress by \(V_\gamma\), the condition for a superlinear rate is that the candidates decrease \(V_\gamma\) superlinearly, that is, \(V_\gamma(\hat y^k)/V_\gamma(\xk)\to0\).
Under this condition, \cref{thm:Korp:LSK:ratio} shows that every candidate is eventually accepted and that the directions are summable, so the convergence of \(\seq{\xk}\) follows from \cref{thm:Korp:LSK}.
Classical superlinear directions assume convergence but imply both the ratio condition and a Q-superlinear rate as we see next.
\begin{theorem}\label{thm:Korp:LSK:fast}
	Suppose that \cref{ass:Korp:gen} holds, let \(\seq{\xk}\) be generated by \cref{Alg:Korp:LS:K},
		and suppose that \(\xk\notin\S^\star\) for all \(k\) and that
		\(\|d^k\|\leq c_d\|\xk-\bxk\|\) for some \(c_d>0\) and all sufficiently large \(k\).
	\begin{enumerate}
		\item\label{thm:Korp:LSK:ratio} If \(V_\gamma(\hat y^k)/V_\gamma(\xk)\to0\), then
			\(\xk*=\hat y^k\) for all sufficiently large \(k\), \(\seq{V_\gamma(\xk)}\) converges to
			zero Q-superlinearly, \(\sum_{k\in\N}\|d^k\|<\infty\), and \(\seq{\xk}\) converges
			R-superlinearly to some \(x^\star\in\S^\star\).
		\item\label{thm:Korp:LSK:superlinear} If \(\xk\to x^\star\in\S^\star\) with
			\(\|\xk+d^k-x^\star\|=o(\|\xk-x^\star\|)\), then the conclusions of
			\ref{thm:Korp:LSK:ratio} hold, and \(\seq{\xk}\) converges to \(x^\star\)
			Q-superlinearly.
	\end{enumerate}
\end{theorem}

\section{Numerical simulations}\label{sec:numerics}

We compare our methods with existing methods on quadratic games with affine and quadratic coupling
	constraints and on Cournot games with shared emission constraints.\footnote{The code is
	available at \url{https://github.com/pylat/correcting-best-responses}.}
In all experiments \(\Fdiag\) is affine, hence Lipschitz continuous, so the methods we compare with can be run with their standard stepsize rules.
Our methods require only the coupling bound of \cref{eq:GNEP:Lipschitz}, which can hold when \(\Fdiag\) is not Lipschitz continuous (see \cref{ex:GNEP:L}).
\ifarxiv Additional simulations and details of the experiments are in \cref{sec:supp:numerics,sec:supp:lifted}.\else Additional simulations and details of the experiments are in the extended version \cite{latafat2026correcting}.\fi
	\subsection{Setup}\label{sec:sim:methods}

\Cref{tab:methods} lists the methods.
Our methods use a stepsize limited by the coupling constant \(L\) of \cref{eq:GNEP:Lipschitz}, and \FastBRR{} uses type-II Anderson directions of memory \(10\) \cite{walker2011anderson}.
Tseng's method is the explicit case \(\Ftwoval{y}{x}=\Fval{x}\) of \refBRF*, so its stepsize is limited by the Lipschitz constant \(L_F\) of \(\Fdiag\) instead.
It and the two linesearch-free adaptive methods aGRAAL and adaFRB\(_1\) are applied to \eqref{eq:IP}.
The relaxation method \eqref{eq:relaxation} does not reach the target accuracy on any quadratic game with affine coupling constraints (see \cref{fig:sims:traces,fig:sims:bilinear}), so we do not run it on the other games.
\arxref{sec:supp:settings} gives the parameters of all methods.
\begin{table}[t]
	\centering
	\caption{Methods in the experiments, their stepsizes, and the program over \(X\) that they solve. In these experiments a subproblem and a projection have comparable cost, since they differ only in the Hessian of the objective.}
	\label{tab:methods}
	\small
	\begin{tabular}{lll}
		\toprule
		Method & Stepsize & Program over \(X\) \\
		\midrule
		\BRF{} (\cref{Alg:Rosen}) & \(0.99/L\) & subproblem \\
		\BRR{} (\cref{Alg:Korp}) & \(0.99/L\) & subproblem \\
		\FastBRR{} (\cref{Alg:Korp:LS:K}) & \(0.99/L\) & subproblem \\
		relaxation \cite[Alg.~4.1]{vonheusinger2009relaxation} & rule of \cite[Rem.~4.1]{vonheusinger2009relaxation} & subproblem \\
		Tseng \cite{tseng2000modified} & \(0.99/L_F\) & projection \\
		aGRAAL \cite{malitsky2020golden,alacaoglu2022beyond} & adaptive, from local estimates of \(L_F\) & projection \\
		adaFRB\(_1\) \cite{ou2026adaptive} & adaptive, from local estimates of \(L_F\) & projection \\
		\bottomrule
	\end{tabular}
\end{table}

We measure cost by the number of programs over \(X\).
In all our experiments each \(f_i\) is quadratic in \(x_i\), so a subproblem and a projection are strongly convex programs with the same variables and constraints, and they differ only in the Hessian of the objective.
We solve both by the dual active-set method of \cite{goldfarb1983numerically} for affine constraints and by Clarabel \cite{goulart2024clarabel} for quadratic constraints, so they have comparable cost.
Evaluations of \(\Fdiag\) and \(\Ftwo\) are matrix-vector products and are not counted.
Additional simulations in \arxref{sec:supp:lifted} compare our methods with a method based on a primal-dual lifting of \eqref{eq:IP}, whose iterations need only simple projections instead of programs over \(X\).

Progress is measured by the natural residual
\[
	r(x)\coloneqq\|x-\proj_X(x-\Fval{x})\|,
\]
evaluated at \(\bxk\) for \refBRF* and Tseng's method and at \(\xk\) for the other methods.
Its evaluation is not counted.
All runs stop once \(r\leq10^{-10}\) or a maximum number of iterations is reached.
	\subsection{Quadratic games with affine and quadratic
		constraints}\label{sec:sim:lq}\label{sec:sim:stepsize}\label{sec:sim:qc}

Player \(i\in[N]\) minimizes
\[
	f_i(x)=\tfrac12\langle Q_ix_i,x_i\rangle+\sum_{j\neq i}\langle C_{ij}x_j,x_i\rangle+\langle
		q_i,x_i\rangle
	\quad\text{over}\quad
	X=\set{x\in\R^n}[{c_j(x)\leq0,\ j\in[m],\ 0\leq x\leq u}],
\]
so that \(\Fval{x}=Mx+q\), where \(M\) has diagonal blocks \(Q_i\succeq0\) and off-diagonal blocks
	\(C_{ij}\).
These games are those of \cref{ex:GNEP:L} with quadratic \(\varphi_i\), so the coupling constant of \cref{eq:GNEP:Lipschitz} and the Lipschitz constant of \(\Fdiag\) are
\[
	L=\|C\|
	\qquad\text{and}\qquad
	L_F=\|M\|\geq\max_i\|Q_i\|.
\]%
We take \(N=10\) players with \(10\) variables each and a skew-symmetric \(C\) with \(\|C\|=1\).
As discussed after \cref{prop:Korp:E}, the linearization condition holds for every game of this class with skew-symmetric \(C\), whatever the players' own costs.
For each setting we generate \(10\) instances and start from \(x^0=0\).

\begin{figure}[tbp]
	\centering
	\includegraphics[width=\linewidth]{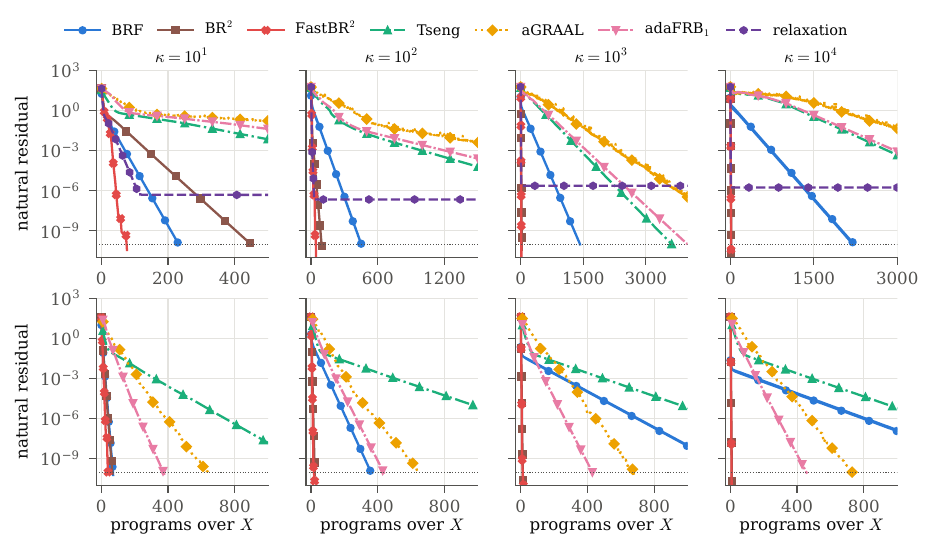}
	\caption{Natural residual against programs over \(X\) for the first instance of the quadratic
		games with affine (top) and quadratic (bottom) coupling constraints, for \(m=5\) and the
		values of \(\kappa\) above each column. Traces that continue beyond a panel are truncated.}
	\label{fig:sims:traces}
\end{figure}

\begin{figure}[tbp]
	\centering
	\includegraphics[width=\linewidth]{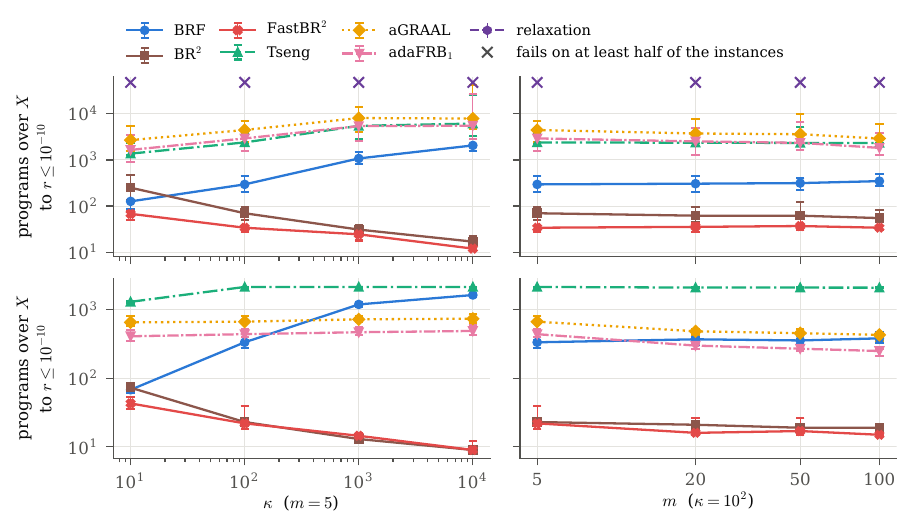}
	\caption{Programs over \(X\) to reach \(r\leq10^{-10}\) for quadratic games with affine (top)
		and quadratic (bottom) coupling constraints, against \(\kappa\) for \(m=5\) (left) and
		against \(m\) for \(\kappa=10^2\) (right). Median over the \(10\) instances, a failed run
		counting as infinite, and range over the instances that reach the accuracy, with crosses
		marking an infinite median.}
	\label{fig:sims:costs}
\end{figure}

\paragraph{Affine coupling constraints}
Here \(c_j(x)=\langle H_j,x\rangle-h_j\).
To make the players' own costs ill-conditioned while the coupling stays weak, we take \(Q_i\) with \(2\) zero eigenvalues and the remaining \(8\) log-spaced over \([1,\kappa]\), so that \(\Fdiag\) is monotone and \(L_F\geq\kappa\) while \(L=1\).
The remaining data are given in \arxref{sec:supp:lq}.
Our methods are the cheapest, and the cost of \BRR{} and \FastBRR{} does not grow with \(\kappa\) or with the number \(m\) of constraints (see the top rows of \cref{fig:sims:traces,fig:sims:costs}).
The cost of Tseng's method, aGRAAL, and adaFRB\(_1\), in contrast, grows with \(\kappa\).
The relaxation method stalls on all instances.

\begin{figure}[tbp]
	\centering
	\includegraphics[width=\linewidth]{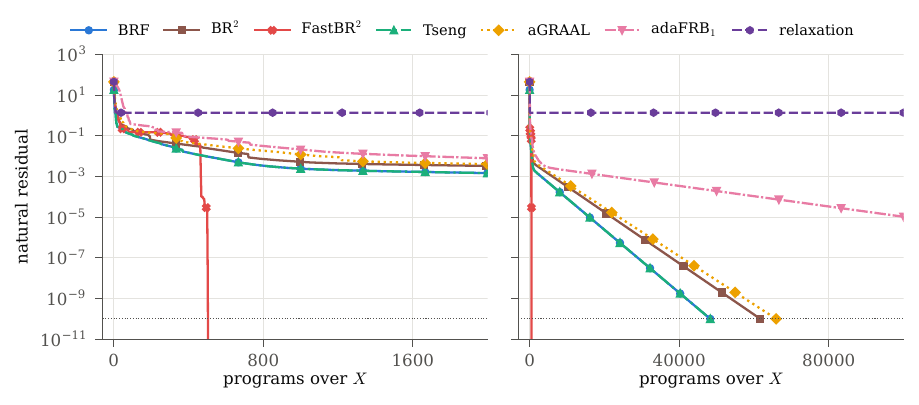}
	\caption{Bilinear games, \(Q_i=0\) with affine coupling constraints, \(\kappa=10\), and \(m=5\).
		Natural residual against programs over \(X\) for the first instance, on two ranges of the
		cost. \BRF{} and Tseng's method coincide.}
	\label{fig:sims:bilinear}
\end{figure}

\paragraph{Bilinear games}
Setting \(Q_i=0\) for all \(i\in[N]\), with \(\kappa=10\) and \(m=5\), makes \(\Fdiag\) affine with skew-symmetric linear part and \(L_F=L\), so \BRF{} coincides with Tseng's method.
The relaxation method again stalls far from the v-GNE on every instance (see \cref{fig:sims:bilinear}).
\FastBRR{} typically reaches the accuracy with a small fraction of the programs that the other methods need, whereas \BRF{}, \BRR{}, aGRAAL, and adaFRB\(_1\) converge slowly and reach the maximum number of iterations on some instances.

\paragraph{Quadratic coupling constraints}
We next replace the affine constraints by \(c_j(x)=\tfrac12\langle P_jx,x\rangle+\langle
	a_j,x\rangle-b_j\) with \(P_j\succeq0\).
The advantage of \BRR{} and \FastBRR{} persists (see the bottom rows of \cref{fig:sims:traces,fig:sims:costs}). As for affine constraints, their cost does not grow with \(\kappa\) or \(m\), whereas that of \BRF{} grows with \(\kappa\).

	\subsection{Cournot-Nash equilibrium
		problem}\label{sec:sim:cournot}\label{sec:sim:cournot:linear:main}

Firm \(i\in[N]\) chooses its output \(x_i\) and minimizes the loss
\[
	f_i(x)=a_ix_i^2+b_ix_i-x_i(\pi_i-d_is)
	\quad\text{over}\quad
	X=\set{x\in\R^N}[{Hx\leq h,\ 0\leq x\leq x^{\max}}],
\]
where \(s=\sum_{j\in[N]}x_j\) is the total output and the first two terms of \(f_i\) are the production cost.
The \(m=3\) shared emission constraints \(Hx\leq h\) are those of the river basin pollution game of \cite{krawczyk2000relaxation}, with \(h\) chosen so that they cut off the equilibrium over the box (see \arxref{sec:supp:cournot}).
The coupling constant is \(L=\|\diag(d)(\mathbf 1\mathbf 1^\top-I)\|\), and every subproblem minimizes a separable quadratic over \(X\), so it is a weighted projection onto \(X\).

\begin{figure}[tbp]
	\centering
	\includegraphics[width=\linewidth,trim=0 7 0 7,clip]{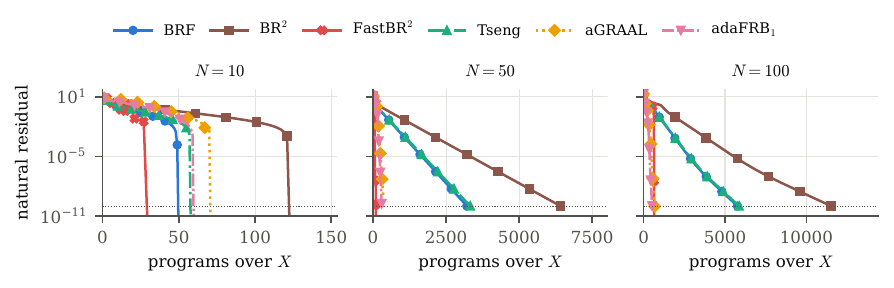}\\
	\includegraphics[width=\linewidth,trim=0 7 0 7,clip]{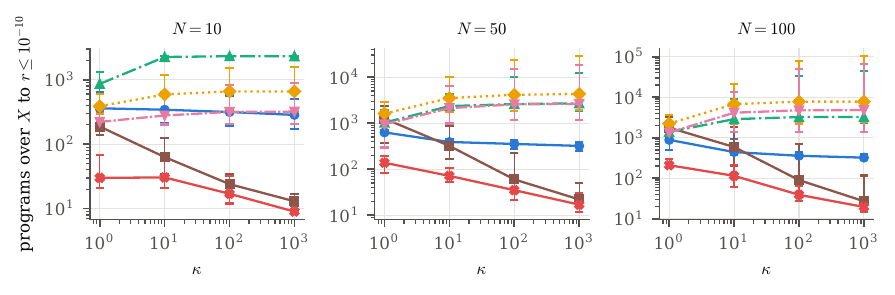}
	\caption[Cournot-Nash equilibrium problem]{Cournot-Nash equilibrium problem. Top, data of
		\cite{Bigi_Passacantando_2017}, natural residual \(r\) against programs over \(X\) for the
		first instance. Bottom, production costs of curvature increasing with \(\kappa\), programs
		over \(X\) to reach \(r\leq10^{-10}\), median and range over the \(10\) instances.}
	\label{fig:cournot}
\end{figure}

We first take the data of \cite{Bigi_Passacantando_2017}, in which \(a_i<0\), so that the players' own curvature is weak relative to the coupling and \(L_F\) is close to \(L\).
For these data \(\Fdiag\) fails to be monotone for the larger values of \(N\in\set{10,50,100}\).
All methods nevertheless converge on all instances (see the top row of \cref{fig:cournot} for the first instance and \arxref{sec:supp:cournot} for the cost over all instances).

To separate \(L_F\) from \(L\), we next take convex production costs with \(a_i=\kappa Lu_i/2\), where \(u_i\sim\mathcal U(0,1)\) and \(\kappa\in\set{1,10,100,1000}\), so that \(\Fdiag\) is strongly monotone and \(L_F/L\) grows like \(\kappa\) (see \arxref{sec:supp:cournot}).
\FastBRR{} is then typically the cheapest method (see the bottom row of \cref{fig:cournot}).

\section{Conclusion}\label{sec:conclusion}

Viewing the regularized best response as a decision-dependent proximal point step, we
	showed that a forward correction makes it converge to a variational solution under
	monotonicity of the pseudo-gradient and a Lipschitz bound on the coupling.
A second best response with the same proximal center gives \BRR{}, along which the regularized gap
	function decreases at the last-iterate rate \(o(1/k)\) under a linearization condition on the
	Nikaido-Isoda function.
Since this gap function is computable, a linesearch on it globalizes fast directions such as
	Anderson acceleration in \FastBRR{}, with convergence guaranteed under simple safeguards on the
	directions.
It remains open whether \BRR{} converges under mere monotonicity without the linearization
	condition.
A second question is whether the methods extend to generalized Nash equilibrium problems beyond
	shared constraints.
A third is whether the corrected decision-dependent resolvent admits an anchored acceleration, as
	the proximal point method does \cite{kim2021accelerated}.
It would also be interesting to explore whether monotonicity of \(\Fdiag\) can be relaxed to a
	structured class of nonmonotone pseudo-gradients.

\appendix
	\section{Omitted proofs and a general sufficient condition}\label{sec:appendix:proofs}
	\subsection{Convergence analysis}\label{sec:appendix:proofs:conv}

\begin{proof}[Proof of \Cref{lem:DD:fixed}]
	\ref{lem:DD:wp}:
	By \cref{ass:AnF}, \(\Ftwoval{\cdot}{z}\) is monotone, continuous, and has full domain, hence
		maximally monotone \cite[Ex.~12.7]{rockafellar2009variational}, and so is
		\(\Ttwoval{z}=A+\Ftwoval{\cdot}{z}\) by \cite[Cor.~25.5]{bauschke2017convex}.
	Hence \(J_{\gamma\Ttwoval{z}}\) is single-valued with full domain by Minty's theorem
		\cite[Thm.~21.1]{bauschke2017convex}.

	\ref{lem:DD:fixed:char}:
	By definition, \(z=J_{\gamma\Ttwoval{z}}(x)\) if and only if
		\(x-z\in\gamma\bigl(A(z)+\Ftwoval{z}{z}\bigr)=\gamma T(z)\), that is, \(z\in J_{\gamma
		T}(x)\).
	With \(x=z=y\), this reads \(0\in T(y)\).

	\ref{lem:resolvent:fne}:
	By definition, \(\tfrac1\gamma(x-p)-\Ftwoval{p}{z}\in A(p)\) and
		\(\tfrac1\gamma(x'-p')-\Ftwoval{p'}{z'}\in A(p')\), so monotonicity of \(A\) gives
	\[
		\|p-p'\|^2\leq\langle
			x-x',p-p'\rangle-\gamma\langle\Ftwoval{p}{z}-\Ftwoval{p'}{z'},p-p'\rangle.
	\]
	Since \(\Ftwoval{\cdot}{z}\) is monotone,
		\(\langle\Ftwoval{p}{z}-\Ftwoval{p'}{z},p-p'\rangle\geq0\), so the right-hand side is at
		most \(\langle x-x'-\gamma(\Ftwoval{p'}{z}-\Ftwoval{p'}{z'}),p-p'\rangle\), and the
		Cauchy-Schwarz inequality gives the claim.

	\ref{lem:DD:fixed:contr} and \ref{lem:DD:picard}:
	The first follows from \ref{lem:resolvent:fne} and the Lipschitz bound. The first claim of \ref{lem:DD:picard} is \ref{lem:DD:fixed:contr} with \(x'=x\), and the second is \ref{lem:DD:fixed:contr} with \(z=x\) and \(z'=x'\).
\end{proof}

\begin{proof}[Proof of \Cref{thm:main}]
	\ref{thm:main:Fejer}:
	By \eqref{eq:proj:move}, the term \(\gamma^2\|\Ftwoval{\bxk}{\xk}-\Ftwoval{\bxk}{\bxk}\|^2\) in \cref{lem:resolvent:K} equals \(\|\xk*-\bxk\|^2\), and the first bound in \cref{lem:resolvent:L} bounds it by \(\gamma^2L^2\|\xk-\bxk\|^2\), which is the claim.

	\ref{thm:main:bounded}:
	By \ref{thm:main:Fejer} and \(\gamma L<1\), \(\seq{\xk}\) is Fej\'er monotone with respect to \(\S^\star\), and telescoping gives \((1-\gamma^2L^2)\sum_{k\in\N}\|\xk-\bxk\|^2\leq\|x^0-x^\star\|^2\) for every \(x^\star\in\S^\star\), hence the bound on the sum.

	\ref{thm:main:rate}:
	By \cref{lem:resolvent:L}, \(\gamma^2\|\Resval\|^2\leq(1+\gamma L)^2\|\xk-\bxk\|^2\). Since \((1+\gamma L)^2/(1-\gamma^2L^2)=\theta_\gamma\), the bound in
		\ref{thm:main:bounded} gives
	\[
		\theta_\gamma^{-1}\gamma^2\sum_{k\in\N}\|\Resval\|^2
		\leq
		\dist(x^0,\S^\star)^2.
	\]
	Bounding the minimum over \(k<K\) gives the claim, and summability gives
		\(\Resval\to0\).

	\ref{thm:main:sequential}:
	By \ref{thm:main:bounded}, \(\seq{\xk}\) is bounded, and since \(\xk-\bxk\to0\), so is \(\seq{\bxk}\).
	Since \(T\) is maximally monotone, its graph is closed, so \(\Resval\in T(\bxk)\) and \(\Resval\to0\) imply that every cluster point of \(\seq{\bxk}\) lies in \(\S^\star\).
	Since \(\xk-\bxk\to0\), the cluster points of \(\seq{\xk}\) are those of \(\seq{\bxk}\), so \(\seq{\xk}\) converges to a point of \(\S^\star\) by \cite[Thm.~5.5]{bauschke2017convex}, and so does \(\seq{\bxk}\).
\end{proof}

\begin{proof}[Proof of \Cref{thm:Korp:conv}]
	Since \(\bxk\in\dom\partial g\) and \(\S^\star\subseteq\dom\partial g\), \cref{ass:Korp:gen:E}
		gives \(E(\bxk,x^\star)\geq0\), so \eqref{eq:Korp:Fejer} implies that the Fej\'er inequality of \cref{thm:main:Fejer} holds for every
		\(\gamma>0\).
	For \(\gamma\in(0,1/L)\), the proof of \cref{thm:main:bounded} then applies, and its
		bound on the sum gives the rate of \cref{thm:main:rate} with \(\gamma^{-1}(\xk-\bxk)\) in place of
		\(\Resval\) and \(1/(1-\gamma^2L^2)\) in place of \(\theta_\gamma\).
	For the convergence of the sequences, the map \(y\mapsto J_{\gamma\Ttwoval{y}}(y)\), which sends
		\(\xk\) to \(\bxk\), is continuous with fixed-point set \(\S^\star\) by
		\cref{lem:DD:picard,lem:DD:fixed:char}, so \(\xk-\bxk\to0\) implies that every cluster point
		of \(\seq{\xk}\) lies in \(\S^\star\).
	Hence \(\seq{\xk}\) converges to a point of \(\S^\star\) by \cite[Thm.~5.5]{bauschke2017convex},
		and so does \(\seq{\bxk}\).
\end{proof}

\begin{proof}[Proof of \Cref{lem:Korp:K}]
	\ref{lem:Korp:K:global}:
	Since \(\mathcal K_\gamma(y)\) and \(\bar y\) are the resolvents of \(\gamma\Ttwoval{\bar y}\) and
		\(\gamma\Ttwoval{y}\) at \(y\), \cref{lem:DD:fixed:contr} gives \(\|\mathcal K_\gamma(y)-\bar
		y\|\leq\gamma L\|y-\bar y\|\), which is the first bound.
	For the second, \(\mathcal K_\gamma(y)\) is the proximal point of \(h_{\bar y}\) at \(y\), so
		\(\tfrac1\gamma\bigl(y-\mathcal K_\gamma(y)\bigr)-\Ftwoval{\mathcal K_\gamma(y)}{\bar y}\in\partial g(\mathcal K_\gamma(y))\).
	Adding \(\Fval{\mathcal K_\gamma(y)}\) shows that
	\[
		\zeta=\tfrac1\gamma\bigl(y-\mathcal K_\gamma(y)\bigr)+\Fval{\mathcal
			K_\gamma(y)}-\Ftwoval{\mathcal K_\gamma(y)}{\bar y}
			\in
		\Fval{\mathcal K_\gamma(y)}+\partial g(\mathcal K_\gamma(y)).
	\]
	Hence \cref{lem:Korp:V:ub} gives \(2\gamma V_\gamma(\mathcal K_\gamma(y))\leq\gamma^2\|\zeta\|^2\).
	Since \(\Fval{\mathcal K_\gamma(y)}=\Ftwoval{\mathcal K_\gamma(y)}{\mathcal K_\gamma(y)}\) by \cref{ass:AnF:diag}, the triangle inequality bounds \(\gamma\|\zeta\|\), which gives
	\begin{equation}\label{eq:Korp:K:V}
		2\gamma V_\gamma(\mathcal K_\gamma(y))
		\leq
		\gamma^2\|\zeta\|^2
		\leq
		\bigl(\|y-\bar y\|+\|\mathcal K_\gamma(y)-\bar y\|+\gamma\|\Ftwoval{\mathcal
			K_\gamma(y)}{\bar y}-\Ftwoval{\mathcal K_\gamma(y)}{\mathcal K_\gamma(y)}\|\bigr)^2.
	\end{equation}
	By \cref{ass:Korp:gen:Lc}, the last term in \eqref{eq:Korp:K:V} is at most \(\gamma L\|\mathcal
		K_\gamma(y)-\bar y\|\), so the first bound gives \(2\gamma V_\gamma(\mathcal
		K_\gamma(y))\leq(1+\gamma L+\gamma^2L^2)^2\|y-\bar y\|^2\), which is the bound on
		\(V_\gamma(\mathcal K_\gamma(y))\).

	\ref{lem:Korp:K:dist}:
	By \cref{lem:DD:fixed:char,lem:DD:picard}, \(x^\star\) is a fixed point of the \((1+\gamma
		L)\)-Lipschitz map \(y\mapsto\bar y\), so \(\|\bar y-x^\star\|\leq(1+\gamma
		L)\|y-x^\star\|\).
	Hence \(\|y-\bar y\|\leq(2+\gamma L)\|y-x^\star\|\), and \ref{lem:Korp:K:global} gives the
		claim.

	\ref{lem:Korp:K:Lip}:
	Let \(\bar y'=J_{\gamma\Ttwoval{y'}}(y')\), so that \(\mathcal
		K_\gamma(y')=J_{\gamma\Ttwoval{\bar y'}}(y')\).
	\Cref{lem:DD:fixed:contr} gives \(\|\bar y-\bar y'\|\leq(1+\gamma L)\|y-y'\|\) and \(\|\mathcal K_\gamma(y)-\mathcal K_\gamma(y')\|\leq\|y-y'\|+\gamma L\|\bar y-\bar y'\|\), and combining the two gives the claim.
\end{proof}

\begin{proof}[Proof of \Cref{thm:Korp:LSK}]
	We first show that \(\seq{\|\xk-x^\star\|}\) converges for every \(x^\star\in\S^\star\), then that \(\xk-\bxk\to0\), and finally that \(\seq{\xk}\) converges to a point of \(\S^\star\).

	Let \(x^\star\in\S^\star\), and denote \(w^k = \mathcal K_\gamma(\xk)\) also at iterations where the candidate \(\hat y^k\) is accepted.
	Since \(w^k\) and \(\hat y^k\) are proximal points, they lie in \(\dom\partial g\subseteq\dom g\), so, by convexity of \(\dom g\) and \(x^0\in\dom g\), all iterates \(\xk\) lie in \(\dom g\), where \(V_\gamma\) is defined.
	Since \(\bxk\) and \(J_{\gamma\Ttwoval{\xk+d^k}}(\xk+d^k)\) lie in \(\dom g\), where \(E(\cdot,x^\star)\geq0\), and since \(\gamma L\leq\nu<1\), \cref{prop:Korp:Fejer} at \(\xk\) and at \(\xk+d^k\) gives
	\begin{equation}\label{eq:Korp:LS:start}
	\begin{aligned}
		\|w^k-x^\star\|^2
		&\leq
		\|\xk-x^\star\|^2-(1-\gamma^2L^2)\|\xk-\bxk\|^2,
		\\
		\|\hat y^k-x^\star\|
		&\leq
		\|\xk+d^k-x^\star\|
		\leq
		\|\xk-x^\star\|+\|d^k\|.
	\end{aligned}
	\end{equation}
	Since \(\xk*-x^\star=\tau_k(\hat y^k-x^\star)+(1-\tau_k)(w^k-x^\star)\) with \(\tau_k\in[0,1]\),
		convexity of the norm and \eqref{eq:Korp:LS:start} give
		\(\|\xk*-x^\star\|\leq\|\xk-x^\star\|+\tau_k\|d^k\|\).
	Since \(\sum_{k\in\N}\tau_k\|d^k\|<\infty\), \(\seq{\|\xk-x^\star\|}\) converges
		\cite[Lem.~5.31]{bauschke2017convex}, so \(\seq{\xk}\) is bounded.
	Similarly, convexity of \(\|\cdot\|^2\) and \eqref{eq:Korp:LS:start} give
	\begin{align}
		\|\xk*-x^\star\|^2
		&\leq
		\tau_k\bigl(\|\xk-x^\star\|+\|d^k\|\bigr)^2+(1-\tau_k)\bigl(\|\xk-x^\star\|^2-(1-\gamma^2L^2)\|\xk-\bxk\|^2\bigr)
		\nonumber
		\\
		&=
		\|\xk-x^\star\|^2+\tau_k\|d^k\|\bigl(2\|\xk-x^\star\|+\|d^k\|\bigr)-(1-\tau_k)(1-\gamma^2L^2)\|\xk-\bxk\|^2.
		\label{eq:Korp:LS:qF}
	\end{align}
	The middle term is summable, since \(\seq{\|\xk-x^\star\|}\) and \(\seq{\|d^k\|}\) are bounded,
		so telescoping gives \(\sum_{k\in\N}(1-\tau_k)\|\xk-\bxk\|^2<\infty\).

	We now show that \(\xk-\bxk\to0\).
	Both tests of \cref{Alg:Korp:LS:K} give \(V_\gamma(\xk*)\leq V_\gamma(\xk)\), so
		\(\seq{V_\gamma(\xk)}\) is nonincreasing.
	If the candidate is accepted at infinitely many iterations, then \(V_\gamma(\xk*)\leq\omega
		V_\gamma(\xk)\) infinitely often. Since \(\seq{V_\gamma(\xk)}\) is also nonnegative, it converges to zero, hence \(\xk-\bxk\to0\) by \cref{lem:Korp:V:lb}.
	Otherwise \(\tau_k\leq\bar\eta<1\) for all large \(k\), so
		\(\sum_{k\in\N}\|\xk-\bxk\|^2<\infty\) by the summability above.

	Let \(\hat x\) be a cluster point of \(\seq{\xk}\).
	Since \(y\mapsto J_{\gamma\Ttwoval{y}}(y)\) is continuous by \cref{lem:DD:picard} and
		\(\xk-\bxk\to0\), \(\hat x=J_{\gamma\Ttwoval{\hat x}}(\hat x)\), so \(\hat x\in\S^\star\) by
		\cref{lem:DD:fixed:char}.
	By the first step with \(x^\star=\hat x\), \(\seq{\|\xk-\hat x\|}\) converges, and
		its limit is zero along a subsequence, so \(\xk\to\hat x\), and \(\bxk\to\hat x\) since
		\(\xk-\bxk\to0\).
\end{proof}

\begin{proof}[Proof of \Cref{thm:Korp:LSK:fast}]
	\ref{thm:Korp:LSK:ratio}:
	Since \(V_\gamma(\hat y^k)/V_\gamma(\xk)\to0\), the candidate passes the test of \cref{Alg:Korp:LS:K} and
		\(\xk*=\hat y^k\) for all sufficiently large \(k\).
	Hence \(V_\gamma(\xk*)/V_\gamma(\xk)\to0\), which is Q-superlinear convergence of
		\(\seq{V_\gamma(\xk)}\) to zero.
	By \cref{lem:Korp:V:lb} and the assumption \(\|d^k\|\leq c_d\|\xk-\bxk\|\), both \(\|\xk-\bxk\|\) and \(\|d^k\|\)
		converge to zero R-superlinearly, and in particular \(\sum_{k\in\N}\|d^k\|<\infty\).
	Hence \cref{thm:Korp:LSK:global} gives \(\xk\to x^\star\in\S^\star\).
	For the rate, we bound the step length \(\|\xk*-\xk\|\) through the nominal step \(\mathcal
		K_\gamma(\xk)\).
	For all sufficiently large \(k\), \(\xk*=\mathcal K_\gamma(\xk+d^k)\) and \(\|d^k\|\leq
		c_d\|\xk-\bxk\|\), so
	\begin{align*}
		\|\xk*-\xk\|
		&\leq
		\|\mathcal K_\gamma(\xk+d^k)-\mathcal K_\gamma(\xk)\|+\|\mathcal
			K_\gamma(\xk)-\bxk\|+\|\bxk-\xk\|
		\\
		&\leq
		(1+\gamma L+\gamma^2L^2)\|d^k\|+(1+\gamma L)\|\xk-\bxk\|
		\leq
		C\sqrt{V_\gamma(\xk)},
	\end{align*}
	where \(C=\sqrt{2\gamma}\bigl(1+\gamma L+c_d(1+\gamma L+\gamma^2L^2)\bigr)\).
	Here the second inequality uses \cref{lem:Korp:K:Lip,lem:Korp:K:global}, and the third uses
		\(\|d^k\|\leq c_d\|\xk-\bxk\|\) and \cref{lem:Korp:V:lb}.
	Hence \(\seq{\|\xk*-\xk\|}\) converges to zero R-superlinearly, since \(\seq{\sqrt{V_\gamma(\xk)}}\)
		converges Q-superlinearly.
	For the same reason, \(\sum_{j\geq k}\sqrt{V_\gamma(x^j)}\leq2\sqrt{V_\gamma(\xk)}\) for all
		sufficiently large \(k\), so
		\(\|\xk-x^\star\|\leq\sum_{j\geq k}\|x^{j+1}-x^j\|\leq2C\sqrt{V_\gamma(\xk)}\), and \(\seq{\xk}\)
		converges R-superlinearly as well.

	\ref{thm:Korp:LSK:superlinear}:
	We first show that \(V_\gamma(\hat y^k)/V_\gamma(\xk)\to0\).
	For the numerator, \cref{lem:Korp:K:dist} with \(y=\xk+d^k\) gives
	\[
		V_\gamma(\hat y^k)\leq c_\gamma(2+\gamma L)^2\|\xk+d^k-x^\star\|^2.
	\]
	For the denominator, the triangle inequality gives \(\bigl|\|d^k\|-\|\xk-x^\star\|\bigr|\leq\|\xk+d^k-x^\star\|=o(\|\xk-x^\star\|)\), so \(\|d^k\|\geq\tfrac12\|\xk-x^\star\|\) for all sufficiently large \(k\).
	Hence \cref{lem:Korp:V:lb} and \(\|d^k\|\leq c_d\|\xk-\bxk\|\) give
	\[
		V_\gamma(\xk)
		\geq
		\frac{\|\xk-\bxk\|^2}{2\gamma}
		\geq
		\frac{\|d^k\|^2}{2\gamma c_d^2}
		\geq
		\frac{\|\xk-x^\star\|^2}{8\gamma c_d^2},
	\]
	which is positive because \(\xk\notin\S^\star\).
	Hence, for all sufficiently large \(k\),
	\[
		\frac{V_\gamma(\hat y^k)}{V_\gamma(\xk)}
		\leq
		8\gamma c_d^2c_\gamma(2+\gamma L)^2\,\frac{\|\xk+d^k-x^\star\|^2}{\|\xk-x^\star\|^2},
	\]
	and the right-hand side tends to zero by assumption.
	Therefore \ref{thm:Korp:LSK:ratio} applies.
	Since \(\xk*=\hat y^k\) for all sufficiently large \(k\), \eqref{eq:Korp:LS:start} gives
		\(\|\xk*-x^\star\|\leq\|\xk+d^k-x^\star\|=o(\|\xk-x^\star\|)\), which is Q-superlinear
		convergence of \(\seq{\xk}\).
\end{proof}

The following proposition extends the sufficient conditions of \cref{prop:Korp:E} to a general
	\(\Ftwo\), and its last item adds one based on strong monotonicity.
\begin{proposition}\label{prop:Korp:E:gen}
	Suppose that \cref{ass:Korp:gen:g,ass:Korp:gen:phi} hold.
	Each of the following conditions implies \(E(x,y)\geq0\) for all \(x,y\in\dom g\).
	\begin{enumerate}
		\item\label{prop:Korp:E:gen:coupling}
			\(\langle\Ftwoval{y}{x}-\Ftwoval{y}{y},x-y\rangle\geq0\) for all \(x,y\in\dom g\).
		\item\label{prop:Korp:E:gen:cvx} \(\Ftwoval{y}{\cdot}\) is continuous and \(\Psi(\cdot,y)\)
			is convex on \(\dom g\) for every \(y\in\dom g\).
		\item\label{prop:Korp:E:gen:strong} There exist \(\mu>0\) and \(\ell\leq2\mu\) such that
			\(\langle\Fval{x}-\Fval{y},x-y\rangle\geq\mu\|x-y\|^2\) and
			\(\|\Ftwoval{w}{x}-\Ftwoval{w'}{x}\|\leq\ell\|w-w'\|\) for all \(w,w',x,y\in\dom g\).
	\end{enumerate}
\end{proposition}
\begin{proof}
	\ref{prop:Korp:E:gen:coupling}:
	Since \(\Psi(x,\cdot)\) is concave with gradient \(-\Ftwoval{\cdot}{x}\) and \(\Psi(x,x)=0\), we
		have \(0\leq\Psi(x,y)-\langle\Ftwoval{y}{x},x-y\rangle\), so
		\(E(x,y)\geq\langle\Ftwoval{y}{x}-\Ftwoval{y}{y},x-y\rangle\geq0\).

	\ref{prop:Korp:E:gen:cvx}:
	Fix \(y\in\dom g\).
	Let \(x\in\dom g\), and for \(t\in(0,1]\) let \(z_t=y+t(x-y)\).
	By \cref{ass:Korp:gen:phi}, \(\Psi(z_t,\cdot)\) is concave with gradient
		\(-\Ftwoval{\cdot}{z_t}\) and vanishes at \(z_t\), so its gradient inequality at \(y\) gives
	\[
		0=\Psi(z_t,z_t)\leq\Psi(z_t,y)-\langle\Ftwoval{y}{z_t},z_t-y\rangle.
	\]
	Since \(\Psi(\cdot,y)\) is convex on \(\dom g\) and \(\Psi(y,y)=0\), we have \(\Psi(z_t,y)\leq
		t\Psi(x,y)\).
	Combining the two inequalities and dividing by \(t\) gives
		\(\Psi(x,y)\geq\langle\Ftwoval{y}{z_t},x-y\rangle\).
	Letting \(t\to0\), continuity of \(\Ftwoval{y}{\cdot}\) gives
		\(\Psi(x,y)\geq\langle\Fval{y},x-y\rangle\), that is, \(E(x,y)\geq0\).

	\ref{prop:Korp:E:gen:strong}:
	The gradient \(-\Ftwoval{\cdot}{x}\) of \(\Psi(x,\cdot)\) is \(\ell\)-Lipschitz on \(\dom g\),
		so the descent lemma gives
		\(\langle\Fval{x},x-y\rangle-\Psi(x,y)\leq\tfrac{\ell}2\|y-x\|^2\), and \eqref{eq:Korp:E:id}
		gives \(E(x,y)\geq(\mu-\tfrac{\ell}2)\|x-y\|^2\geq0\).
\end{proof}
	\subsection{Results for GNEPs}\label{sec:appendix:proofs:GNEP}

Throughout this subsection, \(A=N_X\), \(g=\indicator_X\), \(\Ftwo\) is as in \eqref{eq:F:xy:2}, and
	\(\Psi\) is the Nikaido-Isoda function.
\Cref{tab:GNEP:results} shows each result of \cref{sec:problem_setup_and_proposed_algorithm} as an
	instance of one of \cref{sec:convergence_analysis_a_modified_proximal_type_method}, with the
	assumption it requires and the hypotheses that give it.
The next lemma verifies these assumptions.

\begin{table}[!htb]
	\centering
	\small
	\caption{Results of \cref{sec:problem_setup_and_proposed_algorithm} as instances of those of
		\cref{sec:convergence_analysis_a_modified_proximal_type_method}.}
	\label{tab:GNEP:results}
	\begin{tabular}{@{}p{0.13\textwidth}p{0.29\textwidth}p{0.13\textwidth}p{0.33\textwidth}@{}}
		\toprule
		Result & Instance of & Assumption & Holds by\\
		\midrule
		\Cref{thm:main:exact:GNEP} & \Cref{thm:main} & \ref{ass:main} & \ref{ass:main:GNEP}\\
		\Cref{thm:Korp:GNEP} & \Cref{thm:Korp:conv,thm:Korp:descent} & \ref{ass:Korp:gen} &
			\ref{ass:main:GNEP:cvx}, \ref{eq:GNEP:Lipschitz}, \ref{ass:main:GNEP:exist}, and
			\(E\geq0\) on \(X\)\\
		\Cref{thm:Korp:LSK:GNEP} & \Cref{thm:Korp:LSK} & \ref{ass:Korp:gen} & as for
			\cref{thm:Korp:GNEP}\\
		\Cref{thm:Korp:LSK:GNEP:superlinear} & \Cref{thm:Korp:LSK:superlinear} & \ref{ass:Korp:gen}
			& as for \cref{thm:Korp:GNEP}\\
		\bottomrule
	\end{tabular}
\end{table}

\begin{lemma}\label{lem:GNEP:ass}
	Consider the GNEP \eqref{eq:Rosen_intro}, and suppose that each \(f_i(\cdot,\without{x}{i})\) is
		convex and differentiable with \(\nabla_if_i\) continuous, that \(X\) is nonempty, closed, and
		convex, and that a v-GNE exists (see \cref{ass:main:GNEP:cvx,ass:main:GNEP:exist}).
	\begin{enumerate}
		\item\label{lem:GNEP:ass:common} \Cref{ass:AnF} holds, and \(g\) and \(\Psi\) satisfy
			\cref{ass:Korp:gen:g,ass:Korp:gen:phi}.
		\item\label{lem:GNEP:ass:proj} If \(\Fdiag\) is monotone and the coupling bound of
			\cref{eq:GNEP:Lipschitz} holds, then \cref{ass:main} holds.
		\item\label{lem:GNEP:ass:Korp} If the coupling bound of \cref{eq:GNEP:Lipschitz} holds and
			\(E\geq0\) on \(X\), then \cref{ass:Korp:gen} holds.
	\end{enumerate}
\end{lemma}
\begin{proof}
	\ref{lem:GNEP:ass:common}:
	By \cref{ass:main:GNEP:exist}, \(g\) is proper, lower semicontinuous, and convex, so
		\cref{ass:Korp:gen:g} holds and \(A=\partial g\) is maximally monotone.
	By \eqref{eq:F:xy:2}, \(\Ftwoval{x}{x}=\Fval{x}\), which is the diagonal representation
		\cref{ass:AnF:diag}.
	Since \(\Psi(x,y)=\sum_{i\in[N]}\bigl(f_i(x)-f_i(y_i,\without{x}{i})\bigr)\) with \(f_i\) convex
		in \(x_i\) by \cref{ass:main:GNEP:cvx}, \(\Psi(x,x)=0\) and \(\Psi(x,\cdot)\) is concave and
		differentiable with gradient \(-\Ftwoval{\cdot}{x}\), so \cref{ass:Korp:gen:phi} holds.
	Hence \(\Ftwoval{\cdot}{x}\) is monotone and continuous, which together with the maximal
		monotonicity of \(A\) gives \cref{ass:AnF:mono}.

	\ref{lem:GNEP:ass:proj}:
	By \ref{lem:GNEP:ass:common}, it remains to verify that \(T\) is maximally monotone with \(\S^\star\) nonempty and that the coupling bound of \cref{ass:F:2} holds.
	By \cref{ass:main:GNEP:cvx,ass:main:GNEP:monotone}, \(\Fdiag\) is monotone and continuous with
		full domain, hence maximally monotone \cite[Ex.~12.7]{rockafellar2009variational}, and so is
		\(T=\Fdiag+N_X\) \cite[Cor.~25.5]{bauschke2017convex}.
	The zeros of \(T\) are the v-GNEs, so \(\S^\star\) is nonempty.
	The coupling bound \cref{ass:F:2} is \cref{eq:GNEP:Lipschitz} with \(w=y'=z\) and \(y=x\), and
		it also holds directly under the weaker bound stated after \cref{thm:main:exact:GNEP}.

	\ref{lem:GNEP:ass:Korp}:
	By \ref{lem:GNEP:ass:common}, it remains to verify
		\cref{ass:Korp:gen:Lc,ass:Korp:gen:E,ass:Korp:gen:S}.
	The coupling bound \cref{ass:Korp:gen:Lc} is \cref{eq:GNEP:Lipschitz}, and the linearization
		condition \cref{ass:Korp:gen:E} is the hypothesis \(E\geq0\) on \(X=\dom g\).
	The zeros of \(\partial g+\Fdiag\) are the v-GNEs, so \(\S^\star\) is nonempty, as \cref{ass:Korp:gen:S} requires.
\end{proof}

\begin{proof}[Proof of
	\Cref{thm:main:exact:GNEP,thm:Korp:GNEP,thm:Korp:LSK:GNEP,thm:Korp:LSK:GNEP:superlinear}]
	Since \(p_\gamma(x,z)=J_{\gamma\Ttwoval{z}}(x)\), \cref{Alg:Rosen,Alg:Korp} are
		\eqref{eq:Intro:MPPA} and \eqref{eq:Korp:intro}, and \cref{Alg:Korp:LS:K} is the method of \cref{sec:Korp:LS}.
	By \cref{rem:Korp:V:instances}, \(V_\gamma\) in \eqref{eq:Korp:V} coincides on \(X\) with \eqref{eq:Vgamma}.
	Hence, by \cref{lem:GNEP:ass}, each result is an instance of the one listed in its row of
		\cref{tab:GNEP:results}.
\end{proof}

\begin{proof}[Proof of \Cref{prop:Korp:E}]
	By \cref{lem:GNEP:ass:common}, \cref{ass:Korp:gen:g,ass:Korp:gen:phi} hold with \(\dom g=X\), and the \(i\)th
		block of \(\Ftwoval{w}{x}\) is \(\nabla_if_i(w_i,\without{x}{i})\).
	Hence \ref{prop:Korp:E:coupling} is \cref{prop:Korp:E:gen:coupling}.
	Since each \(\nabla_if_i\) is continuous, so is \(\Ftwo\), and \ref{prop:Korp:E:cvx} is
		\cref{prop:Korp:E:gen:cvx}.
	Under the sufficient condition in \ref{prop:Korp:E:cvx}, \(\Psi(\cdot,y)\) is the sum of the
		convex function \(\sum_{i\in[N]}f_i\) and the convex functions
		\(x\mapsto-f_i(y_i,\without{x}{i})\), hence convex.
\end{proof}

	\section{A monotone game violating the linearization
		condition}\label{sec:appendix:counterexamples}

The following game has a monotone pseudo-gradient but violates the linearization condition, and
	both the Fej\'er inequality \eqref{eq:GNEP:Fejer} and the descent of \(V_\gamma\) in
	\cref{thm:Korp:GNEP:descent} fail for \cref{Alg:Korp}.
\begin{example}\label{ex:Korp:E:fejer}
	Consider three players with \(f_1(x)=4x_1^2+3x_1x_2+6x_1x_3\), \(f_2(x)=-3x_1x_2\),
		\(f_3(x)=x_3^2+2x_1x_3\), and \(X=\R^3\), which is the game of \cref{ex:Korp:E:quad} with
		\(Q=\diag(8,0,2)\) and
		\(C=\left(\begin{smallmatrix}0&3&6\\-3&0&0\\2&0&0\end{smallmatrix}\right)\).
	The matrix \(2Q+C+C^\top\) has eigenvalues \(0\), \(0\), and \(20\), so \(\Fdiag\) is monotone,
		but \(Q+C+C^\top\) is indefinite, so the linearization condition fails.
	Since \(Q+C\) is invertible, \(\S^\star=\{0\}\), and \cref{eq:GNEP:Lipschitz} holds with
		\(L=\|C\|=3\sqrt5\).
	Let \(\gamma=\tfrac17\), so that \(\gamma L<1\), and let \(x^1\) be the iterate of \cref{Alg:Korp}
		after one step from \(x^0\).
	\begin{enumerate}
		\item (Fej\'er inequality) For \(x^0=(1,1,-2)\), \(x^1\approx(0.892,1.457,-1.793)\), so
			\(\|x^1-x^\star\|^2\approx6.13\) exceeds \(\|x^0-x^\star\|^2=6\), and
			\eqref{eq:GNEP:Fejer} fails.
		\item (Descent of \(V_\gamma\)) For \(x^0=(1,-6,1)\), \(x^1\approx(1.359,-5.457,0.496)\), so
			\(V_\gamma(x^1)\approx2.164\) exceeds \(V_\gamma(x^0)\approx2.065\), and the descent in
			\cref{thm:Korp:GNEP:descent} fails.
			\qedhere
	\end{enumerate}
\end{example}

	\ifarxiv
	\section{A backtracking linesearch under local coupling
		bounds}\label{sec:appendix:backtracking}\label{sec:appendix:LS:GNEP}

The analysis of \cref{sec:convergence_analysis_a_modified_proximal_type_method} uses global coupling
	bounds in \cref{ass:F:2,ass:Korp:gen:Lc}.
This appendix replaces these bounds by local ones, and therefore replaces the constant stepsizes by
	backtracking linesearches, which require no knowledge of the coupling constants.
\begin{assumption}\label{ass:local}
	Problem \eqref{eq:VI} satisfies one of the following.
	\begin{enumeratass}
		\item\label{ass:local:proj} \Cref{ass:AnF,ass:T} hold, and for every nonempty compact set
			\(\mathcal C\subset\R^n\) there exists \(L_{\mathcal C}\in(0,\infty)\) such that
			\(\|\Ftwoval{z}{x}-\Ftwoval{z}{z}\|\leq L_{\mathcal C}\|x-z\|\) for all \(x,z\in\mathcal
			C\).
		\item\label{ass:local:Korp}
			\Cref{ass:AnF} and \cref{ass:Korp:gen:g,ass:Korp:gen:phi,ass:Korp:gen:E,ass:Korp:gen:S} hold, and for every
			nonempty compact set \(\mathcal C\subset\R^n\) there exists \(L_{\mathcal
			C}\in(0,\infty)\) such that \(\|\Ftwoval{w}{y}-\Ftwoval{w}{y'}\|\leq L_{\mathcal
			C}\|y-y'\|\) for all \(w,y,y'\in\mathcal C\).
	\end{enumeratass}
\end{assumption}
Thus \cref{ass:local:proj} is \cref{ass:main} with a local coupling bound, and \cref{ass:local:Korp}
	is \cref{ass:Korp:gen} with a local coupling bound.
	\subsection{The forward
		correction}\label{sec:appendix:backtracking:proj}\label{sec:appendix:proofs:DDPPM}\label{sec:appendix:LS:GNEP:proj}

For \(\nu\in(0,1)\), the linesearch enforces the test
\begin{equation}\label{eq:linesearch:MPPA}
	\gamk\|\Ftwoval{\bxk}{\xk}-\Ftwoval{\bxk}{\bxk}\|\leq\nu\|\bxk-\xk\|.
\end{equation}
Given \(\eta\in(0,1)\) and initial trials \(\gamma_{k,0}\geq\underline\gamma>0\), it
	takes
\begin{equation}\label{eq:LS:proj:rule}
	\gamk=\max\set{\eta^i\gamma_{k,0}}[i\in\N,\ \eqref{eq:linesearch:MPPA}\text{ holds with
		}\bxk=J_{\eta^i\gamma_{k,0}\Ttwoval{\xk}}(\xk)],
\end{equation}
and then sets \(\xk*=\bxk+\gamk\bigl(\Ftwoval{\bxk}{\xk}-\Ftwoval{\bxk}{\bxk}\bigr)\), which is
	\eqref{eq:Intro:MPPA:2} with stepsize \(\gamk\) by \eqref{eq:proj:move}.
Since \(\xk*\) reuses \(\bxk\), each rejected trial costs one more decision-dependent resolvent.
\begin{lemma}\label{lem:trial:displacement}
	Suppose that \cref{ass:AnF} holds, let \(x\in\R^n\) and \(0<\gamma_1\leq\gamma_2\), and let
		\(p\coloneqq J_{\gamma_1\Ttwoval{x}}(x)\) and \(p'\coloneqq J_{\gamma_2\Ttwoval{x}}(x)\).
	Then
	\begin{equation}\label{eq:trial:displacement}
		\|p-x\|\leq\|p'-x\|\leq\tfrac{\gamma_2}{\gamma_1}\|p-x\|.
	\end{equation}
\end{lemma}
\begin{proof}
	By definition of the resolvents, \(\tfrac1{\gamma_1}(x-p)\in\Ttwoval{x}(p)\) and
		\(\tfrac1{\gamma_2}(x-p')\in\Ttwoval{x}(p')\), so monotonicity of \(\Ttwoval{x}\) gives
	\(
		\langle\tfrac{\gamma_2}{\gamma_1}(x-p)-(x-p'),p-p'\rangle\geq0.
	\)
	Since \(p-p'=(x-p')-(x-p)\), expanding the inner product and using the Cauchy-Schwarz inequality
		gives
	\[
		\bigl(\|x-p'\|-\|x-p\|\bigr)\bigl(\|x-p'\|-\tfrac{\gamma_2}{\gamma_1}\|x-p\|\bigr)\leq0,
	\]
	so \(\|x-p'\|\) lies between \(\|x-p\|\) and \(\tfrac{\gamma_2}{\gamma_1}\|x-p\|\).
\end{proof}
\begin{theorem}\label{thm:main:LS}
	Suppose that \cref{ass:local:proj} holds, and consider \eqref{eq:Intro:MPPA} with stepsizes
		\eqref{eq:LS:proj:rule}, where the residual \(\Resval\) of \eqref{eq:Intro:residual} is taken with
		\(\gamk\) in place of \(\gamma\).
	\begin{enumerate}
		\item\label{thm:main:LS:bounded} Every linesearch terminates, \(\seq{\xk}\) is Fej\'er
			monotone with respect to \(\S^\star\), and
			\(\sum_{k\in\N}\|\xk-\bxk\|^2\leq\dist(x^0,\S^\star)^2/(1-\nu^2)\).
		\item\label{thm:main:gamk} There exists \(\gamma_{\min}>0\) such that
			\(\gamk\geq\gamma_{\min}\) for all \(k\).
		\item\label{thm:main:LS:sequential}\label{thm:main:LS:rate} The sequences \(\seq{\xk}\) and
			\(\seq{\bxk}\) converge to some \(x^\star\in\S^\star\), and \(\min_{0\leq
			k<K}\|\Resval\|^2\leq\tfrac{(1+\nu)\dist(x^0,\S^\star)^2}{(1-\nu)\gamma_{\min}^2K}\) for
			every \(K\geq1\).
	\end{enumerate}
\end{theorem}
\begin{proof}
	\ref{thm:main:LS:bounded}:
	By the left inequality in \eqref{eq:trial:displacement}, all trial points of iteration \(k\) lie
		in the closed ball with center \(\xk\) and radius
		\(\|J_{\gamma_{k,0}\Ttwoval{\xk}}(\xk)-\xk\|\).
	With \(L_k\) the constant of \cref{ass:local:proj} on this ball, a trial passes
		\eqref{eq:linesearch:MPPA} as soon as \(\gamma\leq\nu/L_k\), so the linesearch terminates.
	By \eqref{eq:linesearch:MPPA}, \cref{lem:resolvent:K} with \(\gamk\) in place of \(\gamma\) gives
		\(\|\xk*-x^\star\|^2\leq\|\xk-x^\star\|^2-(1-\nu^2)\|\xk-\bxk\|^2\) for every
		\(x^\star\in\S^\star\), and the rest of \ref{thm:main:LS:bounded} follows as in the proof of
		\cref{thm:main:bounded}.

	\ref{thm:main:gamk}:
	If \(\gamk<\gamma_{k,0}\), the trial \(\gamk/\eta\) was rejected, and by the right inequality in
		\eqref{eq:trial:displacement} its trial point lies within \(\eta^{-1}\|\xk-\bxk\|\) of
		\(\xk\).
	By \ref{thm:main:LS:bounded}, these points and the iterates lie in a compact set \(\mathcal C\).
	With \(L_{\mathcal C}\) the constant of \cref{ass:local:proj} on \(\mathcal C\), the rejection
		requires \(\gamk/\eta>\nu/L_{\mathcal C}\), so \(\gamk\geq\gamma_{\min}\) with
		\(\gamma_{\min}=\min\{\underline\gamma,\eta\nu/L_{\mathcal C}\}\).

	\ref{thm:main:LS:sequential}:
	By \eqref{eq:proj:move} and \eqref{eq:linesearch:MPPA}, \(\gamk\|\Resval\|\leq(1+\nu)\|\xk-\bxk\|\), so the
		proof of \cref{thm:main:rate,thm:main:sequential} applies with \(\nu\) in place of \(\gamma
		L\) and \(\gamma_{\min}\) in place of \(\gamma\).
\end{proof}
The same proof applies to warm starts \(\gamma_{k,0}=t\gamma_{k-1}\) with \(t\geq1\), since then
	\(\gamk\geq\min\{\gamma_{k-1},\eta\nu/L_{\mathcal C}\}\), and induction gives
	\(\gamk\geq\min\{\gamma_0,\eta\nu/L_{\mathcal C}\}\).
	\subsection{The resolvent
		correction}\label{sec:appendix:backtracking:Korp}\label{sec:appendix:proofs:LS}\label{sec:appendix:LS:GNEP:Korp}\label{sec:Korp:adaptive}\label{sec:LS:variant}

For \(\nu\in(0,1)\), the linesearch enforces the two tests
\begin{align}
	\gamma_k\bigl(\Psi(\xk,\bxk)-\Psi(\xk,\xk*)+\Psi(\bxk,\xk*)\bigr)
	&\leq
	\nu\|\xk-\bxk\|\|\xk*-\bxk\|,
	\label{eq:Korp:test:Fejer}
	\\
	\gamma_k\|\Ftwoval{\xk*}{\bxk}-\Ftwoval{\xk*}{\xk*}\|
	&\leq
	\nu\|\xk*-\bxk\|,
	\label{eq:Korp:test:descent}
\end{align}
where \(\bxk\) and \(\xk*\) are computed by \eqref{eq:Korp:intro} with stepsize \(\gamma_k\).
In the explicit case \(\Ftwoval{w}{y}=\Fval{y}\), \eqref{eq:Korp:test:Fejer} follows from the standard test \(\gamma_k\|\Fval{\xk}-\Fval{\bxk}\|\leq\nu\|\xk-\bxk\|\), and \eqref{eq:Korp:test:descent} bounds the variation of \(\Fdiag\) between \(\bxk\) and \(\xk*\) in the same way.
The first test is used for the Fej\'er inequality and the second for the descent of \(V_\gamma\).
Given \(\gamma_{-1}>0\) and \(\eta\in(0,1)\), the linesearch takes
\begin{equation}\label{eq:LS:Korp:rule}
	\gamma_k=\max\set{\eta^i\gamma_{k-1}}[i\in\N,\ \eqref{eq:Korp:test:Fejer}\text{ and
		}\eqref{eq:Korp:test:descent}\text{ hold with stepsize }\eta^i\gamma_{k-1}],
\end{equation}
so the stepsizes are nonincreasing, and each rejected trial costs two more resolvents of the
	parametric operator.
The next lemma shows that a step that passes both tests satisfies the bounds of \cref{sec:conv:Korp}
	with \(\nu\) in place of \(\gamma L\).
\begin{lemma}\label{lem:Korp:tests}
	Suppose that \cref{ass:Korp:gen:g,ass:Korp:gen:phi,ass:Korp:gen:E} hold, and consider one step of
		\eqref{eq:Korp:intro} from \(\xk\in\dom g\) with a stepsize \(\gamma_k>0\) that passes the tests
		\eqref{eq:Korp:test:Fejer} and \eqref{eq:Korp:test:descent}.
	\begin{enumerate}
		\item\label{lem:Korp:tests:Fejer}
			\(\|\xk*-x^\star\|^2\leq\|\xk-x^\star\|^2-(1-\nu^2)\|\xk-\bxk\|^2\) for every
			\(x^\star\in\S^\star\).
		\item\label{lem:Korp:tests:V}
			\(V_{\gamma_k}(\xk*)\leq\tfrac{(1+\nu+\nu^2)^2}{2\gamma_k}\|\xk-\bxk\|^2\).
		\item\label{lem:Korp:tests:descent}
			\(V_{\gamma_k}(\xk*)\leq V_{\gamma_k}(\xk)-\tfrac{1-\nu^2}{2\gamma_k}\|\xk*-\bxk\|^2\).
	\end{enumerate}
\end{lemma}
\begin{proof}
	With \(\Delta_k\) as in the proof of \cref{prop:Korp:Fejer}, the tests
		\eqref{eq:Korp:test:Fejer} and \eqref{eq:Korp:test:descent} read
	\[
		\Delta_k\leq\tfrac\nu{\gamma_k}\|\xk-\bxk\|\|\xk*-\bxk\|
		\quad\text{and}\quad
		\|\Ftwoval{\xk*}{\bxk}-\Ftwoval{\xk*}{\xk*}\|\leq\tfrac\nu{\gamma_k}\|\xk*-\bxk\|.
	\]
	The proofs of \cref{prop:Korp:Fejer,thm:Korp:descent:ineq} use the coupling bound of
		\cref{ass:Korp:gen:Lc} only to obtain these two inequalities with \(L\) in place of
		\(\nu/\gamma_k\).
	Hence both go through with \(\nu\) in place of \(\gamma L\), which gives
		\ref{lem:Korp:tests:Fejer}, since \(E(\bxk,x^\star)\geq0\), and \ref{lem:Korp:tests:descent}.

	The proof of \cref{lem:Korp:K:global} needs in addition that
		\(\|\xk*-\bxk\|\leq\nu\|\xk-\bxk\|\), and then gives \ref{lem:Korp:tests:V}.
	This bound follows from
	\[
		\|\xk*-\bxk\|^2\leq\gamma_k\Delta_k\leq\nu\|\xk-\bxk\|\|\xk*-\bxk\|,
	\]
	where the second inequality is the first test. The first adds the subgradient inequalities of \(h_{\xk}\) at \(\bxk\) and of \(h_{\bxk}\) at \(\xk*\), in which the values of \(g\) cancel and \(\Psi(\bxk,\bxk)=0\).
	\qedhere
\end{proof}

\begin{theorem}\label{thm:Korp:LS}
	Suppose that \cref{ass:local:Korp} holds, and let \(\seq{\xk,\bxk,\gamma_k}\) be generated by
		\eqref{eq:Korp:intro} with \(x^0\in\dom g\) and stepsizes \eqref{eq:LS:Korp:rule}.
	\begin{enumerate}
		\item\label{lem:Korp:backtrack}\label{thm:Korp:LS:gamk} Every linesearch terminates, and there exists
			\(\gamma_{\min}>0\) such that \(\gamma_k\geq\gamma_{\min}\) for all \(k\).
		\item\label{thm:Korp:LS:rate} \(\seq{V_{\gamma_k}(\xk)}\) is nonincreasing, and
		\[
			\tfrac1{2\gamma_k}\|\xk-\bxk\|^2
			\leq
			V_{\gamma_k}(\xk)
			\leq
			\tfrac{(1+\nu+\nu^2)^2}{2\gamma_{\min}(1-\nu^2)}\,\tfrac{\dist(x^0,\S^\star)^2}{k}
			\qquad
			\text{for every }k\geq1.
		\]
		In addition, \(V_{\gamma_k}(\xk)=o(1/k)\), and \(V_{\gamma_{\min}}(\xk)\leq V_{\gamma_k}(\xk)\).
		\item\label{thm:Korp:LS:conv} \(\seq{\xk}\) and \(\seq{\bxk}\) converge to some
			\(x^\star\in\S^\star\).
	\end{enumerate}
\end{theorem}
\begin{proof}
	\ref{thm:Korp:LS:gamk}:
	Fix \(x^\star\in\S^\star\), and let \(B\) be the closed ball around \(x^\star\) with radius
		\(\|x^0-x^\star\|\).
	We show that the iterates stay in \(B\), so that the local coupling bound can be used with one
		constant for all iterations.
	Consider an iteration with \(\xk\in B\cap\dom g\). We first show that its trial points remain in a bounded set that does not depend on \(k\).

	Since \(x^\star=J_{\gamma\Ttwoval{x^\star}}(x^\star)\) for every \(\gamma>0\) by \cref{lem:DD:fixed:char}, \cref{lem:resolvent:fne} bounds the trial points \(\bxk\) and \(\xk*\) computed with a trial stepsize \(\gamma\) by
	\begin{align*}
		\|\bxk-x^\star\|&\leq\|\xk-x^\star\|+\gamma\|\Ftwoval{x^\star}{\xk}-\Ftwoval{x^\star}{x^\star}\|,\\
		\|\xk*-x^\star\|&\leq\|\xk-x^\star\|+\gamma\|\Ftwoval{x^\star}{\bxk}-\Ftwoval{x^\star}{x^\star}\|.
	\end{align*}
	By the local coupling bound of \cref{ass:local:Korp}, \(\Ftwoval{x^\star}{\cdot}\) is bounded on bounded sets.
	Since \(\xk\in B\) and \(\gamma\leq\gamma_{-1}\), the first inequality therefore bounds \(\bxk\), and the second then bounds \(\xk*\), by constants that do not depend on \(k\).
	Let \(\mathcal C\supseteq B\) be a closed ball around \(x^\star\) that contains all these trial points, and let \(L_{\mathcal C}\) be the constant of \cref{ass:local:Korp} on \(\mathcal C\).

	Termination then follows by the standard backtracking argument.
	Both tests hold for every trial stepsize \(\gamma\leq\nu/L_{\mathcal C}\), the second by the coupling bound on \(\mathcal C\), and the first by the mean value argument in the proof of \cref{prop:Korp:Fejer}, which uses the coupling bound only on the segment between \(\bxk\) and \(\xk*\).
	Hence the linesearch terminates with
		\(\gamma_k\geq\min\set{\gamma_{k-1},\eta\nu/L_{\mathcal C}}\).

	The accepted step satisfies \(\|\xk*-x^\star\|\leq\|\xk-x^\star\|\) by
		\cref{lem:Korp:tests:Fejer}, so \(\xk*\in B\), and \(\xk*\in\dom g\) as a proximal point of
		\(h_{\bxk}\).
	Since \(x^0\in B\cap\dom g\), induction shows that every linesearch terminates and that
		\(\gamma_k\geq\min\set{\gamma_{-1},\eta\nu/L_{\mathcal C}}\) for all \(k\), which gives \ref{thm:Korp:LS:gamk} with \(\gamma_{\min}=\min\set{\gamma_{-1},\eta\nu/L_{\mathcal C}}\).

	\ref{thm:Korp:LS:rate}:
	By \ref{thm:Korp:LS:gamk}, both tests hold at every iteration, and \(\seq{\gamma_k}\) is
		nonincreasing and bounded below by \(\gamma_{\min}\).
	\Cref{lem:Korp:tests:Fejer} gives the Fej\'er inequality with
		factor \(1-\nu^2\), so \(\seq{\xk}\) is bounded and
		\(\sum_{k\in\N}\|\xk-\bxk\|^2\leq\dist(x^0,\S^\star)^2/(1-\nu^2)\) as in the proof of
		\cref{thm:main:bounded}.
	Since \(\gamma_{k+1}\leq\gamma_k\) and \(V_\gamma\) is nondecreasing in \(\gamma\), as the objective
		in \eqref{eq:Korp:V} is, \cref{lem:Korp:tests:V,lem:Korp:tests:descent} give
	\[
		V_{\gamma_{k+1}}(\xk*)
		\leq
		V_{\gamma_k}(\xk*)
		\leq
		\min\Bigl\{V_{\gamma_k}(\xk),\tfrac{(1+\nu+\nu^2)^2}{2\gamma_{\min}}\|\xk-\bxk\|^2\Bigr\}.
	\]
	Hence \(\seq{V_{\gamma_k}(\xk)}\) is nonincreasing, and the rate follows as in the proof of
		\cref{thm:Korp:rate}.
	The lower bound is \cref{lem:Korp:V:lb}, and \(V_{\gamma_{\min}}\leq V_{\gamma_k}\) since
		\(\gamma_{\min}\leq\gamma_k\).

	\ref{thm:Korp:LS:conv}:
	Since the stepsizes lie in \(\set{\eta^i\gamma_{-1}}[i\in\N]\), are nonincreasing, and are bounded
		below by \(\gamma_{\min}\), they are equal to some \(\hat\gamma\) for all sufficiently large \(k\).
	The map \(y\mapsto J_{\hat\gamma\Ttwoval{y}}(y)\), which then sends \(\xk\) to \(\bxk\), is
		continuous by \cref{lem:resolvent:fne} and the local coupling bound, and its fixed-point set is
		\(\S^\star\) by \cref{lem:DD:fixed:char}.
	Since \(\xk-\bxk\to0\) by \ref{thm:Korp:LS:rate}, the convergence follows as in the proof of
		\cref{thm:Korp:conv}.
\end{proof}

\raggedbottom
\section{Inexact subproblem solutions}\label{sec:inexact}

This appendix extends the forward correction \eqref{eq:Intro:MPPA} to inexact evaluations of the
	decision-dependent resolvent, under the relative error criterion of
	\cite{solodov1999hybrid,solodov1999bhybrid}, which needs no tolerances prescribed in advance. This criterion allows an error in the resolvent equation and replaces \(A\) by its \(\varepsilon\)-enlargement \cite{burachik1998varepsilon},
	defined by
\[
	\graph A^\varepsilon\coloneqq\set{(x,v)}[\langle
		v-v',x-x'\rangle\geq-\varepsilon\ \forall(x',v')\in\graph A],
\]
which satisfies \(A^0=A\).
The inexact method replaces \eqref{eq:Intro:MPPA:1} by an approximate evaluation.
Given \(x^0\in\R^n\), \(\sigma\in(0,1)\), and stepsizes
	\(\gamk\geq\underline\gamma\) for some \(\underline\gamma>0\), it finds a triplet
	\((\bxk,\bvk,\epsk)\) and an enlargement modulus \(\muk\geq0\) such that
\begin{subequations}\label{eq:alg:MPPA:inexact}
\begin{equation}\label{eq:main:inclusion:inexact}
	\underbracket{\Resval-\epsk}_{\eqqcolon\Resbarval}
	=
	\Ftwoval{\bxk}{\bxk}+\bvk,
	\qquad
	\bvk\in\enlarge{A}{\muk}(\bxk),
\end{equation}
and
\begin{equation}\label{eq:inexact:cond}
	\gamk^2\bigl\|\epsk+\Ftwoval{\bxk}{\xk}-\Ftwoval{\bxk}{\bxk}\bigr\|^2+2\gamk\muk
	\leq
	\sigma^2\|\xk-\bxk\|^2,
\end{equation}
and then sets
\begin{equation}\label{eq:update:inline}
	\xk*=\xk-\gamk\Resbarval.
\end{equation}
\end{subequations}
When \(\Ftwoval{y}{x}=\Fval{y}\), the term \(\Ftwoval{\bxk}{\xk}-\Ftwoval{\bxk}{\bxk}\) in \eqref{eq:inexact:cond} vanishes, and \eqref{eq:alg:MPPA:inexact}
	is the method of \cite{solodov1999bhybrid}.
For \(\epsk=0\) and \(\muk=0\), the test \eqref{eq:inexact:cond} holds with \(\sigma=\gamma L\) by
	\cref{ass:F:2}, so \eqref{eq:alg:MPPA:inexact} with \(\gamk=\gamma\) contains the exact forward
	correction \eqref{eq:Intro:MPPA} with \(\gamma L<1\).
\begin{theorem}\label{thm:inexact}\label{lem:proj:inexact}
    Suppose that \cref{ass:AnF} holds, that \(\Fdiag\) is monotone and continuous, and that \(\S^\star\)
    	is nonempty.
    Consider the iterates of \eqref{eq:alg:MPPA:inexact}, and suppose that \((\bxk,\bvk,\epsk)\) and
    	\(\muk\) satisfying \eqref{eq:main:inclusion:inexact} and \eqref{eq:inexact:cond} are found
    	at every iteration.
    \begin{enumerate}
        \item\label{lem:descent:inexact}\label{lem:inexact:Fejer}
        	\(\|\xk*-x^\star\|^2\leq\|\xk-x^\star\|^2-(1-\sigma^2)\|\xk-\bxk\|^2\) for
        	every \(x^\star\in\S^\star\).
        \item\label{thm:inexact:conv} \(\Resbarval\to0\), \(\|\xk-\bxk\|\to0\), and \(\muk\to0\),
        	and both \(\seq{\xk}\) and \(\seq{\bxk}\) converge to some \(x^\star\in\S^\star\).
        \item\label{thm:inexact:rate} For every \(K\geq1\),
        \[
            \min_{0\leq
            	k<K}\|\Resbarval\|^2\leq\tfrac{(1+\sigma)\dist(x^0,\S^\star)^2}{(1-\sigma)\underline\gamma^2K}.
        \]
    \end{enumerate}
\end{theorem}
\begin{proof}
	The proof rests on the halfspace
	\[
		\D_k\coloneqq\set{w\in\R^n}[\langle\Resbarval,\bxk-w\rangle\geq-\muk],
	\]
	which separates \(\xk\) from \(\S^\star\) unless \(\xk\) is itself a solution.
	It contains \(\S^\star\) because, for every \(x^\star\in\S^\star\),
		\((x^\star,-\Fval{x^\star})\in\graph A\) and \(\bvk=\Resbarval-\Fval{\bxk}\), so the definition
		of the enlargement and monotonicity of \(\Fdiag\) give
		\(\langle\Resbarval,\bxk-x^\star\rangle\geq-\muk\).
	To see that it does not contain \(\xk\), note that by \eqref{eq:Intro:residual} and \eqref{eq:main:inclusion:inexact},
	\[
		\gamk\bigl(\epsk+\Ftwoval{\bxk}{\xk}-\Ftwoval{\bxk}{\bxk}\bigr)=\xk-\bxk-\gamk\Resbarval,
	\]
	so expanding the square in \eqref{eq:inexact:cond} gives
	\begin{equation}\label{eq:inexact:key}
		\langle\Resbarval,\xk-\bxk\rangle-\muk
		\geq
		\tfrac{\gamk}{2}\|\Resbarval\|^2+\tfrac{1-\sigma^2}{2\gamk}\|\xk-\bxk\|^2,
	\end{equation}
	and the left-hand side is the amount by which \(\xk\) violates the inequality defining \(\D_k\).
	Hence \(\xk\in\D_k\) only if \(\Resbarval=0\) and \(\xk=\bxk\), in which case \(\muk=0\) and
		\(\xk\in\S^\star\) by \eqref{eq:main:inclusion:inexact}.

	\ref{lem:inexact:Fejer}:
	If \(\Resbarval=0\), then \(\xk=\bxk\) as shown above, and \(\xk*=\xk\), so the claim holds.
	Otherwise, the projection onto \(\D_k\) moves \(\xk\) along \(-\Resbarval\), so the update
		\eqref{eq:update:inline} is the relaxed projection
	\[
		\xk*=\xk+\lamk\bigl(\proj_{\D_k}(\xk)-\xk\bigr),
		\qquad\text{where }
		\lamk=\frac{\gamk\|\Resbarval\|^2}{\langle\Resbarval,\xk-\bxk\rangle-\muk}
	\]
	is positive by \eqref{eq:inexact:key}.
	Since \(\S^\star\subseteq\D_k\), the standard inequality for relaxed projections gives
	\[
		\|\xk*-x^\star\|^2
		\leq
		\|\xk-x^\star\|^2-\bigl(\tfrac2{\lamk}-1\bigr)\|\xk*-\xk\|^2,
	\]
	and by \eqref{eq:inexact:key},
	\[
		\bigl(\tfrac2{\lamk}-1\bigr)\|\xk*-\xk\|^2
		=
		2\gamk\bigl(\langle\Resbarval,\xk-\bxk\rangle-\muk\bigr)-\gamk^2\|\Resbarval\|^2
		\geq
		(1-\sigma^2)\|\xk-\bxk\|^2.
	\]

	\ref{thm:inexact:conv}:
	By \ref{lem:inexact:Fejer}, \(\seq{\xk}\) is Fej\'er monotone with respect to \(\S^\star\), and
		telescoping gives \(\xk-\bxk\to0\).
	The test \eqref{eq:inexact:cond} gives \(\|\xk-\bxk-\gamk\Resbarval\|\leq\sigma\|\xk-\bxk\|\) and
		\(2\gamk\muk\leq\sigma^2\|\xk-\bxk\|^2\).
	Hence \(\gamk\|\Resbarval\|\leq(1+\sigma)\|\xk-\bxk\|\), and \(\Resbarval\to0\) and \(\muk\to0\)
		because \(\gamk\geq\underline\gamma\).
	Let \(\tilde x\) be a cluster point of \(\seq{\bxk}\).
	Since \(\Fdiag\) is continuous, passing to the limit in the enlargement inequality
		\(\langle\Resbarval-\Fval{\bxk}-v',\bxk-x'\rangle\geq-\muk\) gives \(\langle-\Fval{\tilde
		x}-v',\tilde x-x'\rangle\geq0\) for every \((x',v')\in\graph A\).
	Hence \(\tilde x\in\S^\star\) by maximality of \(A\), and the convergence follows as in the
		proof of \cref{thm:main:sequential}.

	\ref{thm:inexact:rate}:
	With \ref{lem:inexact:Fejer} and \(\gamk\|\Resbarval\|\leq(1+\sigma)\|\xk-\bxk\|\), the rate
		follows as in the proof of \cref{thm:main:rate}, with \(\sigma\) in place of \(\gamma L\) and
		\(\underline\gamma\) in place of \(\gamma\).
\end{proof}

We now write out \eqref{eq:alg:MPPA:inexact} for the GNEP \eqref{eq:Rosen_intro} when the shared
	constraints are convex inequalities,
\begin{equation}\label{eq:X:NLP}
	X=\set{w\in\R^n}[{c_j(w)\leq0,\ j\in[m]}],
\end{equation}
where each \(c_j:\R^n\to\R\) is convex and continuously differentiable.
The subproblem of each iteration is then a convex program, and a primal-dual inner solver, such
	as an interior-point method, generates feasible points \(\bxk\in X\) together with multipliers
	\(\rhok\in\R^m_+\).
\Cref{Alg:Rosen:inexact} stops the inner solver as soon as the test \eqref{eq:Rosen:cond:inexact}
	holds.

\begin{algorithm}[H]
\caption{Inexact \BRF{} (relative error criterion) for finding a v-GNE of \eqref{eq:Rosen_intro}
	with \(X\) as in \eqref{eq:X:NLP}}
\begin{algorithmic}[1]
\Initialize
	\(x^0\in\R^n\), \(\sigma\in(0,1)\), \(\gamma\in(0,\sigma/L)\)
\item[\algfont{Repeat} for \(k=0,1,\ldots\)]

\State\label{state:GNEP:barz:LS:inexact}%
	Find a feasible point \(\bxk\in X\) and multipliers \(\rhok\in\R^m_+\) for the subproblem
     \[
     \minimize_{w\in X} \set{\textstyle\sum_{i\in [N]} f_i(w_i,\without{\xk}{i})+ \tfrac1{2\gamma}
     	\|w-\xk\|^2}
    \]
    such that the test
    \begin{equation}\label{eq:Rosen:cond:inexact}
      \gamma^2\|\Fval{\bxk} + \bvk + \tfrac1{\gamma}(\bxk -
      	\xk)\|^{2}+2\gamma\muk\leq\sigma^{2}\|x^{k}-\bar{x}^{k}\|^{2}
    \end{equation}
    holds, where
    \begin{equation}\label{eq:lamda:X:NLP:inexact}
            \bvk=\sum_{j\in[m]}\rho^k_j\nabla c_j(\bxk),\quad\muk=-\sum_{j\in[m]}\rho^k_jc_j(\bxk).
    \end{equation}
\State\label{state:GNEP:z+:LS:inexact}%
\(
    \xk*
    =
    \xk - \gamma (\bvk + \Fval{\bxk}).
\)
\end{algorithmic}
    \label{Alg:Rosen:inexact}
\end{algorithm}

The test \eqref{eq:Rosen:cond:inexact} measures how far the pair \((\bxk,\rhok)\) is from solving
	the subproblem.
There, \(\muk\) is the complementarity gap of the pair, and the vector inside the norm is its
	stationarity residual \(\Ftwoval{\bxk}{\xk}+\bvk+\tfrac1\gamma(\bxk-\xk)\) plus the coupling
	discrepancy \(\Fval{\bxk}-\Ftwoval{\bxk}{\xk}\).
The test bounds these quantities relative to \(\|\xk-\bxk\|\), so no tolerance has to be chosen.
If the subproblem is solved exactly, then the residual and the gap vanish, and
	\cref{state:GNEP:z+:LS:inexact} is the correction step of \cref{Alg:Rosen}.
When it is solved inexactly, feasibility of \(\bxk\) still places \(\bvk\) in the
	\(\muk\)-subdifferential of \(\indicator_X\) at \(\bxk\).
\begin{fact}\label{lem:multiplier:enlarged:normal}
	Let \(X\) be as in \eqref{eq:X:NLP}, \(\bxk\in X\), and \(\rhok\in\R^m_+\).
	Then \(\bvk\) and \(\muk\) in \eqref{eq:lamda:X:NLP:inexact} satisfy \(\muk\geq0\) and
		\(\langle\bvk,y-\bxk\rangle\leq\muk\) for all \(y\in X\), that is,
		\(\bvk\in\partial_{\muk}\indicator_X(\bxk){}\subseteq\enlarge{N_X}{\muk}(\bxk)\).
\end{fact}
Indeed, for \(y\in X\), convexity of \(c_j\) and \(c_j(y)\leq0\) give \(\langle\nabla
	c_j(\bxk),y-\bxk\rangle\leq-c_j(\bxk)\), and multiplying by \(\rho^k_j\) and summing over \(j\)
	gives the inequality.
The inclusion is a standard property of the enlargement \cite{burachik1998varepsilon}.
Hence \eqref{eq:main:inclusion:inexact} holds with \(A=N_X\) and
	\(\Resbarval=\bvk+\Fval{\bxk}\), so \cref{Alg:Rosen:inexact} implements
	\eqref{eq:alg:MPPA:inexact} for the GNEP.
Since \cref{ass:main:GNEP} implies the hypotheses of \cref{thm:inexact} (see \cref{lem:GNEP:ass}),
	the iterates converge to a v-GNE, and \(\|\bvk+\Fval{\bxk}\|\) vanishes at the rate of
	\cref{thm:inexact:rate}, so it serves as a termination test.

This conclusion requires that the inner solver meets the test \eqref{eq:Rosen:cond:inexact} at
	every iteration, and the stepsize condition \(\gamma L<\sigma\) makes this possible.
Indeed, suppose that the feasible primal-dual iterates of the inner solver converge to a
	primal-dual solution \((\hat x^k,\hat\rho^k)\) of the subproblem.
Then the left-hand side of \eqref{eq:Rosen:cond:inexact} tends to
	\(\gamma^2\|\Fval{\hat x^k}-\Ftwoval{\hat x^k}{\xk}\|^2\leq\gamma^2L^2\|\xk-\hat x^k\|^2\).
This is below the limit \(\sigma^2\|\xk-\hat x^k\|^2\) of the right-hand side unless
	\(\xk=\hat x^k\), in which case \(\xk\) is already a v-GNE.
Hence the test holds after finitely many inner iterations.

\section{Relation to a Lyapunov function for Korpelevich's method}\label{sec:appendix:gap}%

Throughout this appendix we consider the explicit case of \cref{sec:conv:Korp}, in which
	\(\Ftwoval{w}{y}=\Fval{y}\) with \(\Fdiag\) monotone and \(L\)-Lipschitz continuous.
Then \(\Psi(x,y)=\langle\Fval{x},x-y\rangle\), and the regularized gap function \eqref{eq:Korp:V} is
\begin{equation}\label{eq:gap:V:explicit}
	V_\gamma(x)=g(x)-g(\bar x)+\langle\Fval{x},x-\bar x\rangle-\tfrac1{2\gamma}\|x-\bar x\|^2,
	\qquad\text{where }
	\bar x=\prox_{\gamma g}(x-\gamma\Fval{x}).
\end{equation}
The resolvent correction \eqref{eq:Korp:intro} is Korpelevich's method in this case.
One step from \(x\) computes \(\bar x\) and then \(x^+=\prox_{\gamma g}(x-\gamma\Fval{\bar x})\).

The last-iterate analysis of Korpelevich's method in \cite{upadhyaya2026lyapunov} is based on the
	Lyapunov function
\begin{equation}\label{eq:Manu:V}
	\mathcal V(x,\bar x,x^+)
	\coloneqq
	\tfrac2\gamma\langle x-x^+,\Fval{x}-\Fval{\bar x}\rangle+\tfrac1{\gamma^2}\|x^+-\bar
		x\|^2+\tfrac1{\gamma^2}\|x-x^+\|^2.
\end{equation}
To compare the two functions, let \(u=\tfrac1\gamma(x-\bar x)-\Fval{x}\in\partial g(\bar x)\) and
	\(v=\tfrac1\gamma(x-x^+)-\Fval{\bar x}\in\partial g(x^+)\) be the subgradients given by the two
	proximal steps.
Eliminating \(\Fval{x}\) and \(\Fval{\bar x}\) from \eqref{eq:gap:V:explicit} and \eqref{eq:Manu:V}
	gives
\begin{equation}\label{eq:gap:V:Manu}
	\begin{aligned}
		\tfrac2\gamma V_\gamma(x)
		&=\tfrac1{\gamma^2}\|x-\bar x\|^2+\tfrac2\gamma\bigl(g(x)-g(\bar x)-\langle u,x-\bar x\rangle\bigr),
		\\
		\mathcal V(x,\bar x,x^+)
		&=\tfrac1{\gamma^2}\|x-\bar x\|^2+\tfrac2\gamma\langle x-x^+,v-u\rangle.
	\end{aligned}
\end{equation}
Thus both functions are the squared fixed-point residual plus a correction term, which vanishes for
	\(g=0\).
Their descent inequalities agree as well.
\Cref{thm:Korp:descent:ineq} for \(V_\gamma\) has the same decrease term and the same factor
	\(1-\gamma^2L^2\) as \cite[Thm.~2.2]{upadhyaya2026lyapunov} for \(\mathcal V\).
The next proposition shows that the two functions are equivalent up to constants and a shift
	by one iteration.
\begin{proposition}\label{prop:gap:compare}
	In the explicit case above, suppose that \cref{ass:Korp:gen:g} holds, and let
		\(\gamma\in(0,1/L)\) and \(x\in\dom g\).
	Then \(\tfrac2\gamma V_\gamma(x^+)\leq\mathcal V(x,\bar x,x^+)\leq\tfrac2\gamma(1+2\gamma
		L)^2V_\gamma(x)\).
\end{proposition}
\begin{proof}
	With \(v\in\partial g(x^+)\) as above, \cite[Prop.~C.3(i)]{upadhyaya2026lyapunov} gives
		\(\|\Fval{x^+}+v\|^2\leq\mathcal V(x,\bar x,x^+)\), and \cref{lem:Korp:V:ub} with
		\(\zeta=\Fval{x^+}+v\) gives the first inequality.
	By \cref{lem:Korp:K:global}, \(\|x^+-\bar x\|\leq\gamma L\|x-\bar x\|\), so \(\|x-x^+\|\leq(1+\gamma L)\|x-\bar x\|\), and the
		Cauchy-Schwarz inequality gives
	\[
		\gamma^2\mathcal V(x,\bar x,x^+)
		\leq
		\bigl(2\gamma L(1+\gamma L)+\gamma^2L^2+(1+\gamma L)^2\bigr)\|x-\bar x\|^2
		=
		(1+2\gamma L)^2\|x-\bar x\|^2.
	\]
	The lower bound of \cref{lem:Korp:V:lb} then gives the second inequality.
\end{proof}
In \cite[App.~C]{upadhyaya2026lyapunov}, \(\mathcal V\) is shown to bound standard measures of
	optimality from above, namely the natural residual, the tangent residual, and a restricted gap
	function, so that its last-iterate rate holds for these measures as well.
By \cref{prop:gap:compare}, \(V_\gamma\) bounds the same measures up to a constant.

\section{Details of the numerical experiments}\label{sec:supp:numerics}
	\subsection{Methods and parameters}\label{sec:supp:settings}\label{sec:supp:lifting}

The directions of \refFastBRR* are the type-II Anderson directions of \cite{walker2011anderson}{} with
	memory \(10\), which is reset when its linear system is singular.
In all experiments, \refFastBRR* uses \(\chi=0.1\), \(\bar\eta=0.3\), \(\bar l=2\), and
	\(\omega=0.99^2\).
The adaptive method aGRAAL uses \(\phi=(3+\sqrt5)/4\) and the initial stepsize \(1\), and adaFRB\(_1\) uses
	\(\gamma_0=0.01\).
The relaxation method uses \(\gamma=1\) and the linesearch of
	\cite[Rem.~4.1]{vonheusinger2009relaxation} with backtracking factor \(0.5\) and constant
	\(10^{-4}\) in its sufficient decrease test.
Since this test can fail for every trial step, we stop the backtracking once \(t_k<10^{-12}\) and
	take that step.
	\subsection{Quadratic games}\label{sec:supp:lq}

In the quadratic games of \cref{sec:sim:lq}, we take \(Q_i=U_i\diag(\lambda)U_i^\top\) with \(U_i\) a random orthogonal matrix and
	\(\lambda=(0,0,\lambda_3,\dots,\lambda_{10})\) with \(\lambda_3,\dots,\lambda_{10}\) log-spaced over \([1,\kappa]\). The coupling matrix is \(C=(B-B^\top)/\|B-B^\top\|\), where \(B\) is standard Gaussian with zero diagonal blocks, so that \(C\) is skew-symmetric with \(\|C\|=1\).
The entries of \(q\) are \(-\kappa\) times samples of \(\mathcal U(0.5,1.5)\), and \(u=(10,\dots,10)\in\R^n\).
For affine constraints, the \(m\) rows of \(H\) have entries sampled from \(\mathcal U(0,1)\) and
	\(h=0.3Hu\).
For quadratic constraints, \(P_j=W_jW_j^\top/n\) with \(W_j\in\R^{n\times n/2}\) standard Gaussian,
	the entries of \(a_j\) are sampled from \(\mathcal U(0,1)\), and \(b_j\) is chosen so that
	\(c_j(0.3u)=0\).

For affine constraints, the programs over \(X\) are quadratic programs, solved by the implementation of the method of
	\cite{goldfarb1983numerically} in the Python package quadprog.
Its solution is then improved by two steps of iterative refinement of the optimality system on the
	active set it returns, with residuals in extended precision.
This refinement is needed for large \(\kappa\), where the subproblems are ill-conditioned.
For quadratic constraints, they are solved as second-order cone programs by Clarabel with gap and feasibility tolerances
	\(10^{-8}\), and its solution is refined by an active-set Newton method started from the
	constraints with positive multipliers.
The refined point is accepted only if it satisfies the optimality conditions to relative
	accuracy \(10^{-11}\).
In these games, Tseng's method, aGRAAL, and adaFRB\(_1\) evaluate \(r\) only every \(10\)
	iterations, since each evaluation requires a projection. Evaluations of \(r\) are not counted in their cost.

	\subsection{Cournot-Nash equilibrium
		problem}\label{sec:supp:cournot}\label{sec:sim:cournot:linear}\label{sec:supp:cournot:model}\label{sec:appendix:examples}

For the concave production costs, the data are generated as in \cite[Sec.~4.1]{Bigi_Passacantando_2017}, which requires
	\(b_i\geq-2a_ix_i^{\max}\) for every \(i\), so that the production costs are increasing on
	\([0,x_i^{\max}]\).
For large \(N\) this joint condition is rarely met, so we redraw
	\((b_i,x_i^{\max})\) only for the firms that violate it.
Each entry \(H_{ji}\) of the emission matrix is the product of a sample of \(\mathcal U(0,1)\) and a
	sample of \(\mathcal U(0.5,1.5)\) that depends only on the firm \(i\).
We set \(h=0.8\,Hx^{\rm NE}\), with \(x^{\rm NE}\) the equilibrium over the box, and \(x^0=0\).
Here \(\Fval{x}=Mx+b-\pi\) with \(M=2\diag(a)+\diag(d)(\mathbf 1\mathbf 1^\top+I)\).
For the larger values of \(N\), \(\Fdiag\) is not monotone, so the linearization condition fails as
	well.
All methods nevertheless converge on all instances, as reported in \cref{fig:cournot:linear:N}.
\begin{figure}[!ht]
	\centering
	\begin{minipage}[c]{0.6\linewidth}
		\includegraphics[width=\linewidth]{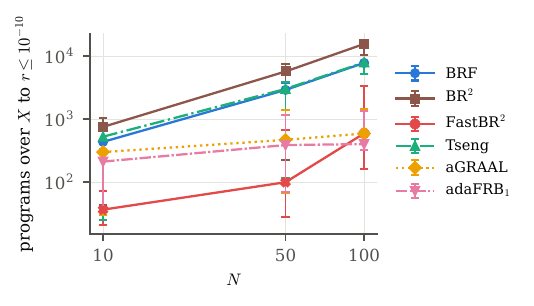}
	\end{minipage}\hfill
	\begin{minipage}[c]{0.36\linewidth}
	\caption{Cournot-Nash equilibrium problem with the data of \cite{Bigi_Passacantando_2017}.
		Programs over \(X\) to reach \(r\leq10^{-10}\) against \(N\), median and range over the
		\(10\) instances.}
	\label{fig:cournot:linear:N}
	\end{minipage}
\end{figure}

For the convex production costs, the data are those above, except for the costs \(a_i=\kappa Lu_i/2\) of \cref{sec:sim:cournot}, and
	\(x^{\rm NE}\) in the definition of \(h\) is the equilibrium over the box for these costs.
Since \(L_F=\|M\|\), we have \(\kappa L\max_iu_i\leq L_F\leq\kappa L\max_iu_i+\|\diag(d)(\mathbf 1\mathbf 1^\top+I)\|\). Neither \(L\) nor the last term depends on \(\kappa\), so \(L_F/L\) grows like \(\kappa\).
The linearization condition holds in all but one of the instances.

Every run is limited to \(2\cdot10^5\) evaluations of \(\Fdiag\).
The projections onto \(X\) are quadratic programs with identity Hessian, solved by quadprog without
	refinement.
The subproblem with rivals frozen at \(z\) minimizes \(\tfrac12\sum_{i\in[N]}q_i(w_i-v_i)^2\) over
	\(X\), with \(q_i=2(a_i+d_i)+1/\gamma\) and \(v\) depending on \(x\) and \(z\).
In the variables \(\sqrt{q_i}w_i\) it is therefore a projection onto a set of the same form as
	\(X\), computed in the same way.

\section{Comparison with a primal-dual lifting}\label{sec:supp:lifted}

In this appendix we compare our methods with the primal-dual lifting approach.
Let \(\mathcal Z\) be a box, let \(c:\R^n\to\R^m\) be a differentiable map with convex components,
	and let \(X=\set{x\in\mathcal Z}[c(x)\leq0]\).
This approach attaches a multiplier \(y\in\R^m_+\) to the shared constraints and replaces
	\eqref{eq:IP} by the inclusion
\begin{equation}\label{eq:KKT:lifted}
	0\in\mathcal G(x,y)+N_{\mathcal Z\times\R^m_+}(x,y),
	\qquad
	\mathcal G(x,y)\coloneqq\bigl(\Fval{x}+\Jac c(x)^\top y,\,-c(x)\bigr),
\end{equation}
in the pair \((x,y)\), where \(\Jac c\) is the Jacobian of \(c\).
The projection onto \(\mathcal Z\times\R^m_+\) is componentwise, so a method applied to
	\eqref{eq:KKT:lifted} solves no program over \(X\), and its iterations cost much less than ours.
In general, however, \(\mathcal G\) is not Lipschitz continuous on \(\mathcal Z\times\R^m_+\) even
	when \(\Fdiag\) and \(\Jac c\) are, because the Lipschitz constant of
	\(x\mapsto\Jac c(x)^\top y\) grows with \(\|y\|\).
For affine constraints \(c(x)=Hx-h\) this difficulty disappears, since
	\(\mathcal G(x,y)=\bigl(\Fval{x}+H^\top y,\,h-Hx\bigr)\) is Lipschitz continuous whenever
	\(\Fdiag\) is, and the lifting is widely used (see, for instance,
	\cite{Pavel20,bianchi2022fast,TatKamr25}).

\begin{figure}[!t]
	\centering
	\includegraphics[width=\linewidth]{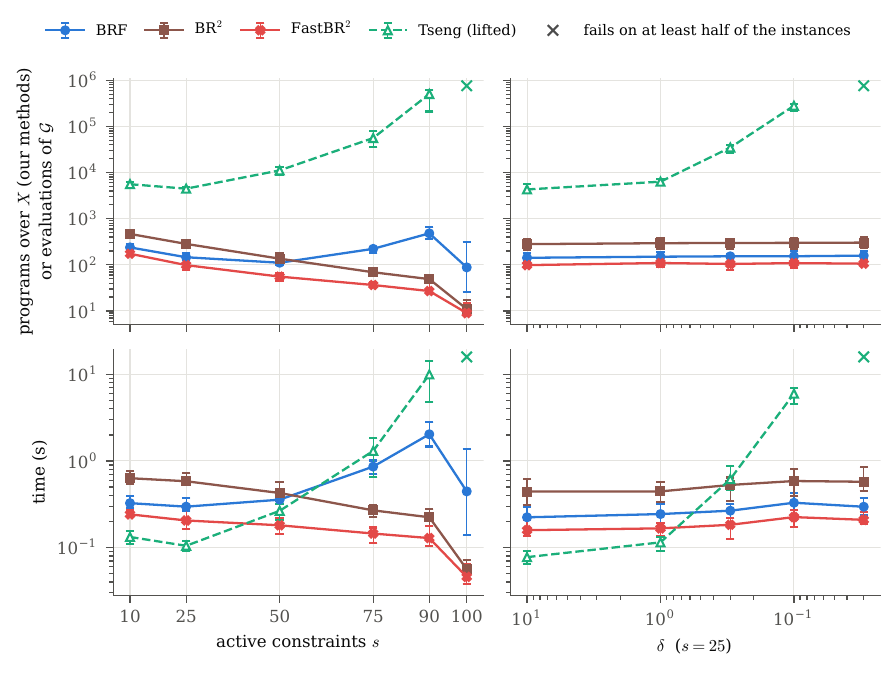}
	\caption{Quadratic games with a prescribed v-GNE at which \(s\) of the \(m=100\) shared constraints are active. Top, cost to reach
		\(r\leq10^{-10}\), in quadratic programs over \(X\) for our methods and evaluations of
		\(\mathcal G\) for lifted Tseng, so the gap between the curves is not a speedup. Bottom,
		time. Median over the \(10\) instances, a failed run counting as infinite, and range over
		the instances that reach the accuracy. Left, Gaussian rows against \(s\). Right, rows
		\(\xi_0+\delta\xi_j\) of the \(s=25\) active constraints, against \(\delta\).}
	\label{fig:lq:planted}
\end{figure}

Even in the affine setting, however, the Lipschitz constant of \(\mathcal G\) is at least \(L_F\)
	and also involves \(H\), whereas the stepsizes of our methods depend only on \(L\), and the
	constraints affect them only through the cost of the subproblems.
We therefore test how the two approaches depend on affine constraints.
We take the quadratic games of \cref{sec:sim:lq} with \(\kappa=10\) and \(m=100\) constraints
	\(Hx\leq h\), with data chosen so that a v-GNE and its active constraints are known.

In the first test, the rows \(H_j\) of \(H\) are normalized Gaussian vectors.
We fix \(x^\star=u/2\) and multipliers \(y^\star_j\sim\mathcal U(1,10)\) for \(j\leq s\) and
	\(y^\star_j=0\) for \(j>s\), and we set \(q=-(Mx^\star+H^\top y^\star)\),
	\(h_j=\langle H_j,x^\star\rangle\) for \(j\leq s\), and \(h_j\) equal to
	\(\langle H_j,x^\star\rangle\) plus a sample of \(\mathcal U(0.1,1)\) for \(j>s\).
Hence \((x^\star,y^\star)\) solves \eqref{eq:KKT:lifted}, and \(x^\star\) is a v-GNE at which exactly
	the first \(s\) shared constraints are active.
This test varies \(s\).
As \(s\) grows toward \(n=100\), the first \(s\) rows of \(H\) become ill-conditioned, so it combines
	a growing number of active constraints with their growing ill-conditioning.

The second test differs only in the first \(s\) rows of \(H\), which are
	\(H_j=(\xi_0+\delta\xi_j)/\|\xi_0+\delta\xi_j\|\) with Gaussian vectors \(\xi_0\) and \(\xi_j\).
It fixes \(s=25\) and varies \(\delta\).
These rows become nearly parallel as \(\delta\) decreases, so this test isolates the
	ill-conditioning.

The lifting is represented by Tseng's method with linesearch applied to \eqref{eq:KKT:lifted},
	which we call lifted Tseng.
Its cost is counted in evaluations of \(\mathcal G\), including those of rejected linesearch trials.
Since these are not comparable with programs over \(X\), we also report the running time, which
	excludes the evaluation of \(r\) for all methods.
The primal part \(x^k\) of its iterate need not lie in \(X\), so \(r(x^k)\) also measures infeasibility.

Each timed run is single-threaded on its own performance core of an Intel Core Ultra 7 155H
	processor.
Our methods are run as in \cref{sec:numerics} and call quadprog from Python, so the times depend on the implementation.
Lifted Tseng uses the linesearch \(\gamma_k\|\mathcal G(\bar z^k)-\mathcal G(z^k)\|\leq0.99\|\bar
	z^k-z^k\|\), where \(z^k=(x^k,y^k)\) and \(\bar z^k\) is the intermediate point of Tseng's
	method, with \(\gamma_0=1\), initial trial \(1.1\gamma_{k-1}\), and factor \(0.5\).
The budget of lifted Tseng is \(10^6\) evaluations of \(\mathcal G\), and \(r\) is evaluated every
	\(10\) iterations, since each evaluation solves a quadratic program.

\Cref{fig:lq:planted} reports the results.
The cost of lifted Tseng grows by orders of magnitude as the active constraints become more
	numerous or more ill-conditioned, and it does not reach the accuracy within the budget in the
	hardest settings, whereas the costs of \BRR{} and \FastBRR{} do not grow.
In time, lifted Tseng is the fastest while the first \(s\) rows of \(H\) are well conditioned, but \FastBRR{} is
	faster once they become ill-conditioned.

	\fi

\raggedbottom


\begin{thebibliography}{10}

\bibitem{ahookhosh2021bregman}
{\sc M.~Ahookhosh, A.~Themelis, and P.~Patrinos}, {\em A {B}regman
  forward-backward linesearch algorithm for nonconvex composite optimization:
  superlinear convergence to nonisolated local minima}, SIAM J. Optim., 31
  (2021), pp.~653--685, \url{https://doi.org/10.1137/19M1264783}.

\bibitem{alacaoglu2022beyond}
{\sc A.~Alacaoglu, A.~B{\"o}hm, and Y.~Malitsky}, {\em Beyond the golden ratio
  for variational inequality algorithms}, J. Mach. Learn. Res., 24 (2023),
  pp.~1--33.

\bibitem{anderson1965iterative}
{\sc D.~G. Anderson}, {\em Iterative procedures for nonlinear integral
  equations}, J. ACM, 12 (1965), pp.~547--560.

\bibitem{bauschke2017convex}
{\sc H.~H. Bauschke and P.~L. Combettes}, {\em Convex analysis and monotone
  operator theory in {H}ilbert spaces}, CMS Books in Mathematics, Springer,
  2017.

\bibitem{bianchi2022fast}
{\sc M.~Bianchi, G.~Belgioioso, and S.~Grammatico}, {\em Fast generalized
  {N}ash equilibrium seeking under partial-decision information}, Automatica,
  136 (2022), p.~110080,
  \url{https://doi.org/10.1016/j.automatica.2021.110080}.

\bibitem{Bigi_Passacantando_2017}
{\sc G.~Bigi and M.~Passacantando}, {\em Differentiated oligopolistic markets
  with concave cost functions via {K}y {F}an inequalities}, Decis. Econ.
  Finance, 40 (2017), pp.~63--79,
  \url{https://doi.org/10.1007/s10203-017-0187-7}.

\bibitem{burachik1998varepsilon}
{\sc R.~S. Burachik, C.~A. Sagastiz{\'a}bal, and B.~F. Svaiter}, {\em
  $\varepsilon$-enlargements of maximal monotone operators: Theory and
  applications}, in Reformulation: nonsmooth, piecewise smooth, semismooth and
  smoothing methods, Springer, 1998, pp.~25--43.

\bibitem{cai2022tight}
{\sc Y.~Cai, A.~Oikonomou, and W.~Zheng}, {\em Tight last-iterate convergence
  of the extragradient and the optimistic gradient descent-ascent algorithm for
  constrained monotone variational inequalities}, 2022.
\newblock arXiv:2204.09228.

\bibitem{dennis1977quasi}
{\sc J.~E. Dennis, Jr. and J.~J. Mor{\'e}}, {\em Quasi-{N}ewton methods,
  motivation and theory}, SIAM Rev., 19 (1977), pp.~46--89.

\bibitem{facchinei2007generalized}
{\sc F.~Facchinei and C.~Kanzow}, {\em Generalized {Nash} equilibrium
  problems}, 4OR, 5 (2007), pp.~173--210.

\bibitem{facchinei2010penalty}
{\sc F.~Facchinei and C.~Kanzow}, {\em Penalty methods for the solution of
  generalized {N}ash equilibrium problems}, SIAM J. Optim., 20 (2010),
  pp.~2228--2253.

\bibitem{facchinei2011partial}
{\sc F.~Facchinei and L.~Lampariello}, {\em Partial penalization for the
  solution of generalized {N}ash equilibrium problems}, J. Global Optim., 50
  (2011), pp.~39--57.

\bibitem{facchinei2003finite}
{\sc F.~Facchinei and J.-S. Pang}, {\em Finite-dimensional variational
  inequalities and complementarity problems}, Springer, 2003.

\bibitem{fang2009two}
{\sc H.-r. Fang and Y.~Saad}, {\em Two classes of multisecant methods for
  nonlinear acceleration}, Numer. Linear Algebra Appl., 16 (2009),
  pp.~197--221, \url{https://doi.org/10.1002/nla.617}.

\bibitem{fukushima1992equivalent}
{\sc M.~Fukushima}, {\em Equivalent differentiable optimization problems and
  descent methods for asymmetric variational inequality problems}, Math.
  Program., 53 (1992), pp.~99--110.

\bibitem{giselsson2021nonlinear}
{\sc P.~Giselsson}, {\em Nonlinear forward-backward splitting with projection
  correction}, SIAM J. Optim., 31 (2021), pp.~2199--2226.

\bibitem{goldfarb1983numerically}
{\sc D.~Goldfarb and A.~Idnani}, {\em A numerically stable dual method for
  solving strictly convex quadratic programs}, Math. Program., 27 (1983),
  pp.~1--33, \url{https://doi.org/10.1007/BF02591962}.

\bibitem{gorbunov2022extragradient}
{\sc E.~Gorbunov, N.~Loizou, and G.~Gidel}, {\em Extragradient method:
  {$O(1/K)$} last-iterate convergence for monotone variational inequalities and
  connections with cocoercivity}, in Proceedings of the 25th International
  Conference on Artificial Intelligence and Statistics, vol.~151 of Proc. Mach.
  Learn. Res., 2022, pp.~366--402.

\bibitem{goulart2024clarabel}
{\sc P.~J. Goulart and Y.~Chen}, {\em Clarabel: {A}n interior-point solver for
  conic programs with quadratic objectives}, Math. Program. Comput., 18 (2026),
  pp.~1279--1361, \url{https://doi.org/10.1007/s12532-026-00320-7}.

\bibitem{gurkan2009approximations}
{\sc G.~G{\"u}rkan and J.-S. Pang}, {\em Approximations of {N}ash equilibria},
  Math. Program., 117 (2009), pp.~223--253.

\bibitem{harker1991generalized}
{\sc P.~T. Harker}, {\em Generalized {N}ash games and quasi-variational
  inequalities}, European J. Oper. Res., 54 (1991), pp.~81--94.

\bibitem{kanzow2016augmented}
{\sc C.~Kanzow and D.~Steck}, {\em Augmented {L}agrangian methods for the
  solution of generalized {N}ash equilibrium problems}, SIAM J. Optim., 26
  (2016), pp.~2034--2058, \url{https://doi.org/10.1137/16M1068256}.

\bibitem{kim2021accelerated}
{\sc D.~Kim}, {\em Accelerated proximal point method for maximally monotone
  operators}, Math. Program., 190 (2021), pp.~57--87.

\bibitem{korpelevich1976extragradient}
{\sc G.~M. Korpelevich}, {\em The extragradient method for finding saddle
  points and other problems}, Ekonom. i Mat. Metody, 12 (1976), pp.~747--756.

\bibitem{krawczyk2000relaxation}
{\sc J.~B. Krawczyk and S.~Uryasev}, {\em Relaxation algorithms to find {N}ash
  equilibria with economic applications}, Environ. Model. Assess., 5 (2000),
  pp.~63--73.

\bibitem{malitsky2020golden}
{\sc Y.~Malitsky}, {\em Golden ratio algorithms for variational inequalities},
  Math. Program., 184 (2020), pp.~383--410.

\bibitem{nikaido1955note}
{\sc H.~Nikaid{\^o} and K.~Isoda}, {\em Note on noncooperative convex games},
  Pacific J. Math., 5 (1955), pp.~807--815.

\bibitem{ou2026adaptive}
{\sc H.~Ou, A.~Themelis, and P.~Latafat}, {\em An adaptive linesearch-free
  method for monotone variational inequalities under local {L}ipschitz
  continuity}, 2026.
\newblock arXiv:2609.15936.

\bibitem{Pavel20}
{\sc L.~Pavel}, {\em Distributed {GNE} seeking under partial-decision
  information over networks via a doubly-augmented operator splitting
  approach}, IEEE Trans. Automat. Control, 65 (2020), pp.~1584--1597,
  \url{https://doi.org/10.1109/TAC.2019.2922953}.

\bibitem{peng1999hybrid}
{\sc J.-M. Peng and M.~Fukushima}, {\em A hybrid {N}ewton method for solving
  the variational inequality problem via the {D}-gap function}, Math. Program.,
  86 (1999), pp.~367--386, \url{https://doi.org/10.1007/s101079900090}.

\bibitem{rockafellar1976monotone}
{\sc R.~T. Rockafellar}, {\em Monotone operators and the proximal point
  algorithm}, SIAM J. Control Optim., 14 (1976), pp.~877--898.

\bibitem{rockafellar2009variational}
{\sc R.~T. Rockafellar and R.~J.-B. Wets}, {\em Variational analysis}, vol.~317
  of Grundlehren der Mathematischen Wissenschaften, Springer, 2009.

\bibitem{rosen1965existence}
{\sc J.~B. Rosen}, {\em Existence and uniqueness of equilibrium points for
  concave {$n$}-person games}, Econometrica, 33 (1965), pp.~520--534,
  \url{https://doi.org/10.2307/1911749}.

\bibitem{solodov1999globally}
{\sc M.~V. Solodov and B.~F. Svaiter}, {\em A globally convergent inexact
  {N}ewton method for systems of monotone equations}, in Reformulation:
  Nonsmooth, Piecewise Smooth, Semismooth and Smoothing Methods, M.~Fukushima
  and L.~Qi, eds., Springer, 1999, pp.~355--369,
  \url{https://doi.org/10.1007/978-1-4757-6388-1_18}.

\bibitem{solodov1999bhybrid}
{\sc M.~V. Solodov and B.~F. Svaiter}, {\em A hybrid approximate
  extragradient-proximal point algorithm using the enlargement of a maximal
  monotone operator}, Set-Valued Anal., 7 (1999), pp.~323--345.

\bibitem{solodov1999hybrid}
{\sc M.~V. Solodov and B.~F. Svaiter}, {\em A hybrid projection-proximal point
  algorithm}, J. Convex Anal., 6 (1999), pp.~59--70.

\bibitem{solodov2000truly}
{\sc M.~V. Solodov and B.~F. Svaiter}, {\em A truly globally convergent
  {N}ewton-type method for the monotone nonlinear complementarity problem},
  SIAM J. Optim., 10 (2000), pp.~605--625,
  \url{https://doi.org/10.1137/S1052623498337546}.

\bibitem{stella2017simple}
{\sc L.~Stella, A.~Themelis, P.~Sopasakis, and P.~Patrinos}, {\em A simple and
  efficient algorithm for nonlinear model predictive control}, in 2017 IEEE
  56th Annual Conference on Decision and Control (CDC), 2017, pp.~1939--1944,
  \url{https://doi.org/10.1109/CDC.2017.8263933}.

\bibitem{TatKamr25}
{\sc T.~Tatarenko and M.~Kamgarpour}, {\em Convergence rate of payoff-based
  generalized {N}ash equilibrium learning}, Eur. J. Control, 86 (2025),
  p.~101372, \url{https://doi.org/10.1016/j.ejcon.2025.101372}.

\bibitem{themelis2019supermann}
{\sc A.~Themelis and P.~Patrinos}, {\em {SuperMann}: A superlinearly convergent
  algorithm for finding fixed points of nonexpansive operators}, IEEE Trans.
  Automat. Control, 64 (2019), pp.~4875--4890,
  \url{https://doi.org/10.1109/TAC.2019.2906393}.

\bibitem{themelis2018forward}
{\sc A.~Themelis, L.~Stella, and P.~Patrinos}, {\em Forward-backward envelope
  for the sum of two nonconvex functions: Further properties and nonmonotone
  linesearch algorithms}, SIAM J. Optim., 28 (2018), pp.~2274--2303,
  \url{https://doi.org/10.1137/16M1080240}.

\bibitem{tseng2000modified}
{\sc P.~Tseng}, {\em A modified forward-backward splitting method for maximal
  monotone mappings}, SIAM J. Control Optim., 38 (2000), pp.~431--446.

\bibitem{upadhyaya2026lyapunov}
{\sc M.~Upadhyaya, P.~Latafat, and P.~Giselsson}, {\em A {L}yapunov analysis of
  {K}orpelevich's extragradient method with fast and flexible extensions},
  Math. Program.,  (2026), pp.~1--43,
  \url{https://doi.org/10.1007/s10107-025-02322-0}.

\bibitem{uryasev1994relaxation}
{\sc S.~Uryasev and R.~Y. Rubinstein}, {\em On relaxation algorithms in
  computation of noncooperative equilibria}, IEEE Trans. Automat. Control, 39
  (1994), pp.~1263--1267.

\bibitem{vonheusinger2009optimization}
{\sc A.~von Heusinger and C.~Kanzow}, {\em Optimization reformulations of the
  generalized {N}ash equilibrium problem using {N}ikaido-{I}soda-type
  functions}, Comput. Optim. Appl., 43 (2009), pp.~353--377.

\bibitem{vonheusinger2009relaxation}
{\sc A.~von Heusinger and C.~Kanzow}, {\em Relaxation methods for generalized
  {N}ash equilibrium problems with inexact linesearch}, J. Optim. Theory Appl.,
  143 (2009), pp.~159--183.

\bibitem{walker2011anderson}
{\sc H.~F. Walker and P.~Ni}, {\em Anderson acceleration for fixed-point
  iterations}, SIAM J. Numer. Anal., 49 (2011), pp.~1715--1735,
  \url{https://doi.org/10.1137/10078356X}.

\bibitem{zhang2020globally}
{\sc J.~Zhang, B.~O'Donoghue, and S.~Boyd}, {\em Globally convergent type-{I}
  {A}nderson acceleration for nonsmooth fixed-point iterations}, SIAM J.
  Optim., 30 (2020), pp.~3170--3197, \url{https://doi.org/10.1137/18M1232772}.

\end{thebibliography}
\end{document}